\documentclass[11pt]{article}

\usepackage[margin=1.1in]{geometry}
\usepackage{amsmath,amssymb,amsthm,mathtools}
\usepackage{mathrsfs}
\usepackage{enumitem}
\usepackage{xcolor}
\usepackage{tikz}
\usepackage{hyperref}
\usepackage[nameinlink,capitalize]{cleveref}
\usepackage{authblk}

\hypersetup{
  colorlinks=true,
  linkcolor=blue!60!black,
  citecolor=blue!60!black,
  urlcolor=blue!60!black
}

\setlist[itemize]{leftmargin=2em}
\setlist[enumerate]{leftmargin=2em,label=(\arabic*),font=\normalfont}

\newtheorem{theorem}{Theorem}[section]
\newtheorem{proposition}[theorem]{Proposition}
\newtheorem{lemma}[theorem]{Lemma}
\newtheorem{corollary}[theorem]{Corollary}

\theoremstyle{definition}
\newtheorem{definition}[theorem]{Definition}
\newtheorem{example}{Example}[section]

\theoremstyle{remark}
\newtheorem{remark}[theorem]{Remark}

\DeclareMathOperator{\Ann}{Ann}
\DeclareMathOperator{\End}{End}
\DeclareMathOperator{\Hom}{Hom}
\DeclareMathOperator{\Aut}{Aut}

\newcommand{\Scal}{\mathcal{C}}

\DeclareMathOperator{\supp}{supp}
\DeclareMathOperator{\Sym}{\mathsf{S}}

\newcommand{\Conf}{\mathcal{P}}
\newcommand{\MConf}{\mathcal{M}}

\newcommand{\SymFock}{\mathcal F_{\mathrm{sym}}}
\newcommand{\Fr}{\operatorname{Fr}}
\newcommand{\compactprod}{\mathop{\textstyle\prod}\nolimits}

\title{Symmetric Chen Modules for the Lie Algebras Underlying Leavitt Path Algebras}
\author[1]{Huynh Pham Minh Nguyen}
\author[1]{Huynh Viet Khanh}
\affil[1]{Department of Mathematics and Informatics, Ho Chi Minh City University of Education, Ho Chi Minh City, Vietnam\\\texttt{nguyenhuynh4132@gmail.com}; \texttt{khanhhv@hcmue.edu.vn}}
\date{}

\begin{document}
\maketitle

\begin{abstract}
Let $A=L_K(E)$, and regard $A$ as a Lie algebra under the commutator bracket $[a,b]=ab-ba$, denoted by $A^-$. For $M=V_{[p]}$ or $M=\mathbf N_w$, we study the symmetric powers $\Sym^rM$ under the induced action of $A^-$. Multisets of cardinality $r$ on $[p]$ or on the set of finite paths ending at $w$, respectively, index a monomial basis of $\Sym^rM$. When $r!\neq0$ in $K$, the algebra $U(A^-)$ acts densely on $\Sym^rM$. We prove simplicity and show that every endomorphism is scalar. For $M,N$ of these two forms and degrees $r,s\geq0$ with $r!\neq0$ and $s!\neq0$ in $K$, we determine $\Hom_{A^-}(\Sym^rM,\Sym^sN)$. In characteristic $\ell>0$, we identify the invariant subalgebra as the $K$-span of $\ell$th powers and construct the Frobenius filtration. For $r,q\geq0$, multiplication by a nonzero invariant of degree $q\ell$ defines an injective $A^-$-homomorphism $\Sym^rM\to\Sym^{r+q\ell}M$. We also prove that these modules are restricted in prime characteristic and that, when $\dim_KM\geq2$, $r\geq2$, and $r!\neq0$ in $K$, the modules $\Sym^rM$ do not arise by restriction from associative $A$-modules. We compute their representation kernels; when $r\neq0$ in $K$, these kernels equal the known annihilators of the corresponding Chen modules. For the Toeplitz graph, the symmetric powers of the sink Chen module are spaces of homogeneous polynomials in variables indexed by $\{-1,0,1,\ldots\}$.
\end{abstract}

\begingroup
\par
\endgroup

%\tableofcontents

\section{Introduction}

Let $E$ be a directed graph, let $K$ be a field, and put $A=L_K(E)$. We write $A^-$ for the Lie algebra with underlying vector space $A$ and bracket $[a,b]=ab-ba$. Leavitt path algebras were introduced in \cite{AbramsArandaPino2005,AraMorenoPardo2007}; see \cite{AbramsAraSiles2017} for their structure and terminology. We study $A^-$-modules obtained by taking symmetric powers of simple associative $A$-modules. The questions are when these powers are simple, when two such modules are isomorphic, and how their structure depends on the characteristic of $K$.

Previous work on Lie structures associated with Leavitt path algebras concerns simplicity of commutator Lie algebras \cite{AbramsFunkNeubauer2011,AbramsMesyan2012}, commutator spaces and Lie ideals \cite{Mesyan2013,HuynhKhanh2026}, and Lie algebras of skew-symmetric elements \cite{AlahmediAlsulami2016,NguyenHuynhKhanh2025}.

Chen constructed the simple $A$-modules $V_{[p]}$ and $\mathbf N_w$ from infinite paths $p$ and sinks $w$, respectively \cite{Chen2015}. Their bases are the tail-equivalence class $[p]$ and the set of finite paths ending at $w$. Both modules have endomorphism algebra $K$. Two modules in these families are isomorphic precisely when they arise from the same tail-equivalence class or the same sink. Our results on simplicity and on $\Hom_{A^-}(\Sym^rM,\Sym^sN)$ concern modules $M,N$ in these two families.

For either choice of $M$, the action of $A^-$ extends to the symmetric algebra $\Sym M=\bigoplus_{r\geq0}\Sym^rM$ by degree-zero derivations, with
$$
a\cdot(m_1\cdots m_r)=\sum_{i=1}^r m_1\cdots(am_i)\cdots m_r,
$$
where $a\in A$, $m_1,\ldots,m_r\in M$, and $r\geq1$. The action on $\Sym^0M=K$ is zero. A monomial of degree $r$ records a multiset of cardinality $r$ on the basis of $M$; the multiplicities occur as coefficients in the induced action.

For a Lie algebra $\mathfrak g$, write $U(\mathfrak g)$ for its universal enveloping algebra and suppress the canonical map $i_{\mathfrak g}:\mathfrak g\to U(\mathfrak g)$ when writing products \cite[Section~2.9]{EtingofRepTheory2011}. Since $M$ is simple and $\End_A(M)=K\operatorname{id}_M$, the density theorem \cite[Theorem~11.16, pp.~179--180]{Lam2001} implies that $A$ acts densely on $M$ in the finite topology. The unitization and local units extend this conclusion to graphs for which $A$ has no identity; see Proposition~\ref{prop:chen-local-matrix}. We prove that $U(A^-)$ acts densely on $\Sym^rM$ whenever $r\geq1$ and $r!\neq0$ in $K$.

Let $r\geq1$ and assume $r!\neq0$ in $K$, equivalently $\operatorname{char}K=0$ or $\operatorname{char}K=\ell>r$. For every finite subset $F$ of the basis of $M$, we construct elements of $U(A^-)$ whose restrictions to $\Sym^r(\operatorname{span}_K(F))$ are all matrix units relative to the monomial basis; see Theorem~\ref{thm:symmetric-finite-density}. It follows that $U(A^-)$ acts densely on $\Sym^rM$, that $\Sym^rM$ is simple, and that $\End_{A^-}(\Sym^rM)=K\operatorname{id}$; see Theorem~\ref{thm:symmetric-cyclicity-simplicity}. For $M,N$ in the two specified families and $r,s\geq1$ with $r!\neq0$ and $s!\neq0$ in $K$, Theorem~\ref{thm:symmetric-hom-classification} establishes
$$
\Hom_{A^-}(\Sym^rM,\Sym^sN)\cong
\begin{cases}
K, & \text{if }M\cong N\text{ and }r=s,\\
0, & \text{otherwise.}
\end{cases}
$$

Assume now that $\operatorname{char}K=\ell>0$. For $q\geq0$, put $\Fr_q(M)=\operatorname{span}_K\{z^\ell:z\in\Sym^qM\}$ and $\Fr(M)=\bigoplus_{q\geq0}\Fr_q(M)$. Every derivation $D$ of $\Sym M$ satisfies $D(z^\ell)=\ell z^{\ell-1}D(z)=0$ for $z\in\Sym M$. In Theorem~\ref{thm:frobenius-invariants}, we prove
$$
(\Sym M)^{A^-}=\Fr(M),
$$
where $(\Sym M)^{A^-}$ is the subalgebra of elements annihilated by every $a\in A^-$. Multiplication by a nonzero element of $\Fr_q(M)$ defines an injective $A^-$-homomorphism $\Sym^rM\to\Sym^{r+q\ell}M$ for every $r\geq0$. For $r,s\geq0$, we also prove that $\Hom_{A^-}(\Sym^rM,\Sym^sM)=0$ whenever $r\not\equiv s\pmod{\ell}$.

The Frobenius subspaces determine a filtration of each $\Sym^rM$ by $A^-$-submodules. Theorem~\ref{thm:frobenius-filtration-graded} identifies its successive quotients as tensor products whose factors of the form $\Fr_q(M)$ have trivial $A^-$-action. If $M$ is infinite-dimensional and $r\geq\ell$, then $0\neq\Fr_1(M)\Sym^{r-\ell}M\subsetneq\Sym^rM$. Hence the simplicity range $1\leq r<\ell$ is exact for such $M$; see Corollary~\ref{cor:symmetric-infinite-chen-bases}.

Over an arbitrary field, the symmetric powers also distinguish Lie representations from associative representations. If $\dim_KM\geq2$, $r\geq2$, and $r!\neq0$ in $K$, then $\Sym^rM$ is a simple $A^-$-module which is not obtained by restriction from any associative $A$-module structure; see Corollary~\ref{cor:symmetric-simple-nonassociative}. In characteristic $\ell>0$, the symmetric powers of every associative left $A$-module $M$ are restricted for all $r\geq0$: the induced representation $\rho_r:A^-\to\End_K(\Sym^rM)$ satisfies $\rho_r(a^\ell)=\rho_r(a)^\ell$ for every $a\in A$, where $a^\ell$ is computed in $A$; see Theorem~\ref{thm:restricted-symmetric}.

We compute the representation kernels of $\Sym^rM$ for every nonzero associative left $A$-module $M$. Writing $\Ann_{A^-}(\Sym^rM)$ for the kernel of the induced Lie representation, Theorem~\ref{thm:symmetric-lie-kernel-formula} proves that $\Ann_{A^-}(\Sym^rM)=\Ann_A(M)$ whenever $r\geq1$ and $r\neq0$ in $K$. If $r\geq1$ and $r=0$ in $K$, the kernel consists of the elements of $A$ acting as scalar operators on $M$; when $A$ is unital, it is $\Ann_A(M)+K1$. Theorem~\ref{thm:symmetric-lie-kernel-formula} does not require $r!\neq0$ in $K$.

Ara and Rangaswamy enlarged the family of Chen modules by adding certain modules associated with infinite emitters and twisted modules associated with irreducible polynomials and exclusive cycles \cite[Definition~3.7]{AraRangaswamy2014}. They computed the annihilators of these modules and proved that every primitive ideal of $A$ is such an annihilator \cite[Theorem~3.9]{AraRangaswamy2014}; admissible pairs enter the ideal descriptions as in \cite{Tomforde2007}. Applying \cite[Lemmas~3.1 and~3.2]{AraRangaswamy2014} to the kernel theorem, we compute the representation kernels for the symmetric powers of $V_{[p]}$ and $\mathbf N_w$. Using all five Chen families listed in Subsection~\ref{subsec:lpa-chen-modules}, we also realize every primitive ideal of $A$ as $\Ann_{A^-}(\Sym^rM)$ for a suitable $M$ and every $r\geq1$ with $r\neq0$ in $K$; see Theorem~\ref{thm:symmetric-primitive-lie-kernels}.

For $M=V_{[p]}$ or $M=\mathbf N_w$, the results on individual degrees extend to the whole symmetric algebra. In characteristic zero, $\Sym M$ is completely reducible, every $A^-$-submodule is a direct sum of homogeneous components, and $\End_{A^-}(\Sym M)\cong\compactprod_{r\geq0}K$. In characteristic $\ell>0$, the sum $\bigoplus_{0\leq r<\ell}\Sym^rM$ is completely reducible, its submodules are direct sums of homogeneous components, and its endomorphism algebra is $\compactprod_{r=0}^{\ell-1}K$. The full algebra has the decomposition
$$
\Sym M=\bigoplus_{a=0}^{\ell-1}\bigl(\bigoplus_{k\geq0}\Sym^{a+k\ell}M\bigr).
$$
Each inner direct sum is an $A^-$-submodule and a free module over $\Fr(M)$, and there are no nonzero $A^-$-homomorphisms between the inner direct sums for distinct values of $a$; see Theorem~\ref{thm:residue-decomposition} and Proposition~\ref{prop:fock-free-frobenius}.

The Toeplitz graph and the rose graph with two loops illustrate different features of these representations. For the Toeplitz graph, the matrix units of the sink ideal have rank one on the sink module. On its symmetric algebra, identified with a polynomial algebra, these elements act as the derivations $X_i\partial/\partial X_j$. For the elements $S=e+f$ and $T=e^*+f^*$ defined in Subsection~\ref{subsec:toeplitz-graph}, we prove $I(w)^-\subseteq\operatorname{Lie}_K\langle S,T\rangle$. For every $r\geq1$ with $r!\neq0$ in $K$, the algebra $U(\operatorname{Lie}_K\langle S,T\rangle)$ acts densely on $\Sym^r\mathbf N_w$. For the rose graph $R_2$, with loops $a,b$, we have $L_K(R_2)\cong L_K(1,2)$ \cite[Proposition~1.3.2]{AbramsAraSiles2017}. For every $r\geq1$ with $r!\neq0$ in $K$, the modules $\Sym^rV_{[a^\infty]}$ and $\Sym^rV_{[b^\infty]}$ are nonisomorphic faithful simple $L_K(R_2)^-$-modules. The image of $L_K(R_2)$ in $\End_K(V_{[a^\infty]})$ is dense and contains no nonzero operator of finite rank.

Section~2 fixes the notation for Leavitt path algebras, Chen modules and symmetric powers. Sections~3 and~4 develop the constructions of matrix units and prove the simplicity and classification results. Sections~5--7 treat Frobenius structure, restriction from associative modules and restricted representations, and representation kernels, respectively. Section~8 contains the Toeplitz and rose examples. Section~9 studies the symmetric algebra as a graded $A^-$-module.

\section{Preliminaries}

\subsection{Leavitt path algebras and Chen modules}
\label{subsec:lpa-chen-modules}

We follow \cite{AbramsAraSiles2017} for graph-theoretic and Leavitt path algebra terminology, \cite{Rangaswamy2013} for admissible pairs and the notation $I(H,S)$, and \cite{EtingofRepTheory2011} for Lie-algebra and representation-theoretic terminology. We regard representations as modules and invariant subspaces as submodules throughout.

We fix notation for the rest of the paper. Let $K$ be a field and
$E=(E^0,E^1,r,s)$ a directed graph, where $r,s:E^1\to E^0$ are the range and source
maps, respectively. A vertex $v$ is a \emph{sink} if $s^{-1}(v)=\varnothing$, an
\emph{infinite emitter} if $s^{-1}(v)$ is infinite, and \emph{regular} if
$0<|s^{-1}(v)|<\infty$. Write
$\operatorname{Reg}(E)$ for the set of regular vertices.

A finite path is either a vertex, viewed as a path of length $0$, or a product
$\alpha=e_1\cdots e_n$ with $r(e_i)=s(e_{i+1})$ for $1\leq i<n$. In the latter case,
$|\alpha|=n$, $s(\alpha)=s(e_1)$, and $r(\alpha)=r(e_n)$. For a vertex $v$, put
$|v|=0$ and $s(v)=r(v)=v$, and let $\operatorname{Path}(E)$ denote the set of finite
paths.

A cycle is a finite path $c=e_1\cdots e_n$ of positive length such that
$s(c)=r(c)$ and the vertices $s(e_1),\ldots,s(e_n)$ are pairwise distinct
\cite[Definition~2.0.2]{AbramsAraSiles2017}. If $s(c)=r(c)=v$, we say that $c$ is based
at $v$.

An infinite path is a product $p=e_1e_2\cdots$ with $r(e_i)=s(e_{i+1})$ for all
$i\geq1$; put $s(p)=s(e_1)$. A finite path $\alpha$ is an \emph{initial segment} of a
finite or infinite path $q$ if $q=\alpha\tau$ for some finite or infinite path
$\tau$. The path $\tau$ is then unique. When $\alpha$ is a vertex, the notation
$q=\alpha\tau$ means $s(q)=\alpha$ and $\tau=q$.

For each edge $e\in E^1$, let $e^*$ denote the corresponding ghost edge, with
$s(e^*)=r(e)$ and $r(e^*)=s(e)$. If $\alpha=e_1\cdots e_n$ has positive length, set
$\alpha^*=e_n^*\cdots e_1^*$. The element $\alpha^*$ is called the ghost path associated with $\alpha$. For a vertex $v$, set $v^*=v$.

For vertices $u,v\in E^0$, write $u\geq v$ if there is a finite path from $u$ to $v$.
The following $M(X)$ extends the notation $M(v)$ in \cite{Rangaswamy2013} to a subset $X\subseteq E^0$, while $H(X)$ is a convention of this paper:
$$
M(X)=\{u\in E^0:u\geq x\text{ for some }x\in X\}
\quad\text{and}\quad
H(X)=E^0\setminus M(X).
$$
For a vertex $v$, write $M(v)=M(\{v\})$ and $H(v)=H(\{v\})$. If
$p=e_1e_2\cdots$ is an infinite path, put
$$
p^0=\{s(e_i):i\geq1\},\qquad M(p)=M(p^0),\quad\text{and}\quad H(p)=E^0\setminus M(p).
$$
The notation $M(p),H(p)$ follows \cite[Section~3]{AraRangaswamy2014}.

A subset $H\subseteq E^0$ is \emph{hereditary} if $u\in H$ and $u\geq v$ imply
$v\in H$. It is \emph{saturated} if, whenever $v\in\operatorname{Reg}(E)$ and
$r(s^{-1}(v))\subseteq H$, one has $v\in H$. If $H$ is hereditary and saturated, a
vertex $v\in E^0\setminus H$ is a \emph{breaking vertex} of $H$ if $v$ is an infinite
emitter and
$1\leq |s^{-1}(v)\cap r^{-1}(E^0\setminus H)|<\infty$.
The set of breaking vertices of $H$ is denoted by $B_H$. For $v\in B_H$, put
$$
v^H=v-\sum_{\substack{e\in E^1\\ s(e)=v,\ r(e)\notin H}}ee^*.
$$
An \emph{admissible pair} is a pair $(H,S)$ in which $H$ is hereditary and saturated and
$S\subseteq B_H$. We write $I(H,S)$ for the ideal of $L_K(E)$ generated by
$H\cup\{v^H:v\in S\}$ \cite{Rangaswamy2013}. If $c$ is a cycle based at $v$, then
$I(H,S,c-v)$ denotes the ideal generated by $I(H,S)$ and $c-v$.

\begin{definition}[Leavitt path algebra]\label{def:lpa}
Let $E$ be a graph and let $K$ be a field. The \emph{Leavitt path algebra} of $E$ over $K$, denoted $L_K(E)$, is the universal $K$-algebra generated by $E^0\cup E^1\cup(E^1)^*$ subject to the following relations:

\par\noindent\hspace*{3em}
$\displaystyle
\begin{array}{@{}r@{\quad}l@{\quad}l@{}}
\textup{(V)} & vv'=\delta_{v,v'}v & \text{for all } v,v'\in E^0,\\[1mm]
\textup{(E1)} & s(e)e=er(e)=e & \text{for all } e\in E^1,\\[1mm]
\textup{(E2)} & r(e)e^*=e^*s(e)=e^* & \text{for all } e\in E^1,\\[1mm]
\textup{(CK1)} & e^*f=\delta_{e,f}r(e) & \text{for all } e,f\in E^1,\\[1mm]
\textup{(CK2)} & v=\sum_{s(e)=v}ee^* & \text{for every } v\in\operatorname{Reg}(E).
\end{array}
$
\par
\end{definition}

The algebra $L_K(E)$ is unital precisely when $E^0$ is finite, in which case
$1=\sum_{v\in E^0}v$. For arbitrary $E$, it has local units. Unless stated otherwise,
all left $L_K(E)$-modules are unitary, that is, $L_K(E)M=M$.

Every element of $L_K(E)$ is a finite $K$-linear combination of monomials
$\alpha\beta^*$, where $\alpha,\beta\in\operatorname{Path}(E)$ and
$r(\alpha)=r(\beta)$. Vertices are allowed as paths of length $0$.

Throughout the paper, $A=L_K(E)$. Regard $A$ as a Lie algebra under the commutator bracket
$[a,b]=ab-ba$, and denote it by $A^-$. Every left
$A$-module becomes a left $A^-$-module by restriction because
$[a,b]m=(ab-ba)m=a(bm)-b(am)$.

We recall the two families of Chen modules $V_{[p]}$ and $\mathbf N_w$ used below. Let
$p=e_1e_2\cdots$ be an infinite path. Following \cite[Section~3]{AraRangaswamy2014}, put
$$
\tau_{\leq n}(p)=e_1\cdots e_n
\quad\text{and}\quad
\tau_{>n}(p)=e_{n+1}e_{n+2}\cdots,
$$
where $n\geq1$. We also set $\tau_{\leq0}(p)=s(p)$ and $\tau_{>0}(p)=p$. Thus $\tau_{\leq n}(p)\in\operatorname{Path}(E)$, $|\tau_{\leq n}(p)|=n$, and $p=\tau_{\leq n}(p)\tau_{>n}(p)$ for $n\geq0$.
Infinite paths $p$ and $q$ are \emph{tail-equivalent} if
$\tau_{>m}(p)=\tau_{>n}(q)$ for some $m,n\geq0$; write $[p]$ for the tail-equivalence
class of $p$.

For a vertex $v$ that is a sink or an infinite emitter, and for an infinite path $p$, the sets $H(v)$ and $H(p)$ are hereditary and saturated. Tail-equivalent infinite paths have the same set $H(p)$, so $H(p)$ depends
only on $[p]$ \cite{AraRangaswamy2014}.

A cycle $c$ is \emph{exclusive} if every cycle sharing a vertex with $c$ is a cyclic
rotation of $c$. Put $c^\infty=ccc\cdots$. We say that an infinite path $p$
\emph{ends in} $c$ if $p$ is tail-equivalent to $c^\infty$
\cite{AraRangaswamy2014}.

The Chen module $V_{[p]}$ is the $K$-vector space with basis $[p]$:
$V_{[p]}=\bigoplus_{q\in[p]}Kq$.
For $q\in[p]$, $v\in E^0$, and $e\in E^1$, the action is
\[
\begin{array}{@{}l@{\;}c@{\;}l@{}}
v\cdot q
&=&
\begin{cases}
q, & \text{if }v=s(q),\\
0, & \text{otherwise,}
\end{cases}
\\[3mm]
e\cdot q
&=&
\begin{cases}
eq, & \text{if }r(e)=s(q),\\
0, & \text{otherwise,}
\end{cases}
\\[3mm]
e^*\cdot q
&=&
\begin{cases}
\tau_{>1}(q), & \text{if }\tau_{\leq1}(q)=e,\\
0, & \text{otherwise.}
\end{cases}
\end{array}
\]

For a sink $w$, put
$\Omega_w=\{q\in\operatorname{Path}(E):r(q)=w\}$.
The corresponding Chen sink module is
$\mathbf N_w=\bigoplus_{q\in\Omega_w}Kq$.
For $q\in\Omega_w$, $v\in E^0$, and $e\in E^1$, the action is
\[
\begin{array}{@{}l@{\;}c@{\;}l@{}}
v\cdot q
&=&
\begin{cases}
q, & \text{if }v=s(q),\\
0, & \text{otherwise,}
\end{cases}
\\[3mm]
e\cdot q
&=&
\begin{cases}
eq, & \text{if }r(e)=s(q),\\
0, & \text{otherwise,}
\end{cases}
\\[3mm]
e^*\cdot q
&=&
\begin{cases}
q', & \text{if }q=eq'\text{ for some finite path }q',\\
0, & \text{otherwise.}
\end{cases}
\end{array}
\]
The vertex $w$ is included in $\Omega_w$ as a path of length $0$.

For either module $M$, write $\Omega$ for its basis, with $\Omega=[p]$ if $M=V_{[p]}$ and $\Omega=\Omega_w$ if $M=\mathbf N_w$.
The notation $\Omega_w$ is a convention of this paper.

\begin{proposition}
\label{prop:chen-standard-monomial-action}
Let $M$ be either $V_{[p]}$ or $\mathbf N_w$, with basis $\Omega$. Let
$a=\mu\nu^*$ be a monomial of $A$, with
$\mu,\nu\in\operatorname{Path}(E)$ and $r(\mu)=r(\nu)$. Then, for every
$\omega\in\Omega$,
$$
\mu\nu^*\omega=
\begin{cases}
\mu\tau, & \text{if }\omega=\nu\tau,\\
0, & \text{otherwise.}
\end{cases}
$$
Here $\tau$ is infinite when $M=V_{[p]}$, and finite when $M=\mathbf N_w$. If $\nu$ is
a vertex, then $\tau=\omega$ by the length-zero convention above.
\end{proposition}

\begin{proof}
If $\omega=\nu\tau$, then $\nu^*\omega=\tau$ and $\mu\nu^*\omega=\mu\tau$. The product $\mu\tau$ is defined because $r(\mu)=r(\nu)=s(\tau)$. If $M=V_{[p]}$, then
$$
\tau_{>|\mu|}(\mu\tau)=\tau=\tau_{>|\nu|}(\omega),
$$
so $\mu\tau\in[p]$. If $M=\mathbf N_w$, then $r(\mu\tau)=r(\omega)=w$, so $\mu\tau\in\Omega_w$.

Suppose that $\nu$ is not an initial segment of $\omega$. If $\nu$ is a vertex, then $\nu\neq s(\omega)$, so $\nu\omega=0$. Otherwise, write $\nu=e_1\cdots e_n$. Starting with $\omega_0=\omega$, let $t$ be the largest integer with $0\leq t\leq n$ for which $\omega_1,\ldots,\omega_t\in\Omega$ satisfy $\omega_{h-1}=e_h\omega_h$ for $1\leq h\leq t$. Since $\nu$ is not an initial segment of $\omega$, we have $t<n$, and no $\tau\in\Omega$ satisfies $\omega_t=e_{t+1}\tau$. By the ghost-edge action, $e_{t+1}^*\omega_t=0$, and hence
$$
\nu^*\omega=e_n^*\cdots e_{t+1}^*\omega_t=0.
$$
Therefore $\mu\nu^*\omega=0$.
\end{proof}

We use the following results from \cite[Theorems~3.3 and~3.7]{Chen2015}.

\begin{theorem}
\label{thm:chen-path-type-modules}
Let $p,q$ be infinite paths, and let $w,w'$ be sinks.
\begin{enumerate}
\item $V_{[p]}$ is a simple left $A$-module, $\End_A(V_{[p]})\cong K$, and
$V_{[p]}\cong V_{[q]}$ if and only if $[p]=[q]$.
\item $\mathbf N_w$ is a simple left $A$-module, $\End_A(\mathbf N_w)\cong K$, and
$\mathbf N_w\cong\mathbf N_{w'}$ if and only if $w=w'$.
\item No $\mathbf N_w$ is isomorphic to any $V_{[p]}$.
\end{enumerate}
\end{theorem}

The Chen modules listed in \cite[Definition~3.7]{AraRangaswamy2014} belong to the following five families:
\begin{enumerate}
\item $\mathbf N_w$, where $w$ is a sink;
\item $\mathbf N_v^{B_{H(v)}}$, where $v$ is an infinite emitter with $v\in B_{H(v)}$;
\item $\mathbf N_v^{H(v)}$, where $v$ is an infinite emitter with $r(s^{-1}(v))\subseteq H(v)$;
\item $V_{[p]}$, where $p$ is an infinite path;
\item $V_{[q]}^f$, where $q=c^\infty$, $c$ is an exclusive cycle, and $f\in K[x,x^{-1}]$ is irreducible with $f\neq x-1$.
\end{enumerate}
The modules $\mathbf N_w$ and $V_{[p]}$ were defined above. The two families indexed by infinite emitters are obtained from sink modules over quotient graphs, and the twisted modules $V_{[q]}^f$ are constructed in \cite[Section~3]{AraRangaswamy2014}. The representation-kernel results in Section~7 apply to all five families.

We also use the following descriptions of $\Ann_A(\mathbf N_w)$ and $\Ann_A(V_{[p]})$ from \cite[Lemmas~3.1 and~3.2]{AraRangaswamy2014}.

\begin{theorem}
\label{thm:ar-chen-annihilator-formulas}
Let $A=L_K(E)$.
\begin{enumerate}
\item If $w$ is a sink, then
$\Ann_A(\mathbf N_w)=I(H(w),B_{H(w)})$.

\item Let $p$ be an infinite path. If $p$ does not end in an exclusive cycle, then
$\Ann_A(V_{[p]})=I(H(p),B_{H(p)})$.

\item If $p$ ends in an exclusive cycle $c$ based at a vertex $v$, then
$\Ann_A(V_{[p]})=I(H(p),B_{H(p)},c-v)$.
\end{enumerate}
Moreover, every primitive ideal of $L_K(E)$ is the annihilator of a Chen module from one of these five families \cite[Theorem~3.9]{AraRangaswamy2014}.
\end{theorem}

\begin{remark}
The final assertion of Theorem~\ref{thm:ar-chen-annihilator-formulas} concerns all five families listed above. Our results on density and simplicity, and our description of $\Hom_{A^-}(\Sym^rM,\Sym^sN)$ for Chen modules $M,N$, concern $V_{[p]}$ and $\mathbf N_w$.
\end{remark}

\subsection{Symmetric powers of Lie modules}
\label{subsec:symmetric-lie-modules}

Let $M$ be a $K$-vector space, and let $T(M)=\bigoplus_{n\geq0}M^{\otimes n}$
be its tensor algebra, with $M^{\otimes0}=K$. Let $I_{\mathrm{sym}}$ be the
two-sided ideal of $T(M)$ generated by the elements $m\otimes n-n\otimes m$,
where $m,n\in M$. We write $\Sym M=T(M)/I_{\mathrm{sym}}$ for the symmetric algebra of $M$. Since $I_{\mathrm{sym}}$ is homogeneous, this quotient inherits the grading
$\Sym M=\bigoplus_{r\geq0}\Sym^rM$, where $\Sym^rM$ is the homogeneous
component of degree $r$. In particular, $\Sym^0M=K$ and $\Sym^1M=M$. We denote the
image of $m_1\otimes\cdots\otimes m_r$ by $m_1\cdots m_r$. This definition is valid over an arbitrary field and involves no division by $r!$.

Let $\mathfrak g$ be a Lie algebra over $K$ and $M$ a left $\mathfrak g$-module. For
$x\in\mathfrak g$, let $D_x$ be the unique degree-zero derivation of $T(M)$ that
extends the action of $x$ on $M$. On pure tensors,
$$
D_x(m_1\otimes\cdots\otimes m_r)=
\sum_{i=1}^r m_1\otimes\cdots\otimes(xm_i)\otimes\cdots\otimes m_r.
$$

\begin{lemma}
\label{lem:symmetric-ideal-stable}
For every $x\in\mathfrak g$, one has $D_x(I_{\mathrm{sym}})\subseteq I_{\mathrm{sym}}$.
\end{lemma}

\begin{proof}
Fix $x\in\mathfrak g$. For $m,n\in M$, put $c(m,n)=m\otimes n-n\otimes m$. Then
$$
D_x(c(m,n))=c(xm,n)+c(m,xn)\in I_{\mathrm{sym}}.
$$
Since $I_{\mathrm{sym}}$ is generated by the elements $c(m,n)$, the Leibniz rule implies
$$
\begin{aligned}
D_x(u\,c(m,n)\,v)
&=D_x(u)c(m,n)v+uD_x(c(m,n))v\\
&\quad+uc(m,n)D_x(v)\in I_{\mathrm{sym}}
\end{aligned}
$$
for all $u,v\in T(M)$. Hence $D_x(I_{\mathrm{sym}})\subseteq I_{\mathrm{sym}}$.
\end{proof}

\begin{theorem}
\label{thm:symmetric-powers-lie-modules}
Let $\mathfrak g$ be a Lie algebra over $K$, and let $M$ be a left $\mathfrak g$-module. Then $\Sym M$ is a $\mathfrak g$-module algebra by degree-zero derivations. In particular, each $\Sym^rM$ is a left $\mathfrak g$-module, with action
$x\cdot(m_1\cdots m_r)=\sum_{i=1}^r m_1\cdots(xm_i)\cdots m_r$.
For $r=0$, the action on $\Sym^0M=K$ is trivial.
\end{theorem}

\begin{proof}
Let $q:T(M)\to\Sym M$ be the quotient map. By Lemma~\ref{lem:symmetric-ideal-stable}, each $D_x$ induces a $K$-linear map $\overline D_x:\Sym M\to\Sym M$ defined by $\overline D_x(q(t))=q(D_x(t))$. The Leibniz rule for $D_x$ descends to $\overline D_x$, so $\overline D_x$ is a derivation. It preserves each homogeneous component $\Sym^rM$.

For $x,y\in\mathfrak g$, the commutator $[\overline D_x,\overline D_y]$ is a derivation, and for every $m\in M$,
$$
[\overline D_x,\overline D_y](m)=x(ym)-y(xm)=[x,y]m=\overline D_{[x,y]}(m).
$$
Since $M$ generates $\Sym M$, the two derivations agree on $\Sym M$. The map $x\mapsto\overline D_x$ is $K$-linear and therefore defines a $\mathfrak g$-module algebra structure on $\Sym M$. Since each $\overline D_x$ preserves degree, the restriction $\rho_r(x)=\overline D_x|_{\Sym^rM}$ is a Lie algebra homomorphism for every $r\geq0$. Finally, $D_x$ vanishes on $K=M^{\otimes0}$, so the action on $\Sym^0M=K$ is trivial.
\end{proof}

For an associative $K$-algebra $B$ and a left $B$-module $M$, apply the preceding construction to $B^-$ and the restricted action on $M$. For every $r\geq0$, the induced action is
$$
b\cdot(m_1\cdots m_r)=\sum_{i=1}^r m_1\cdots(bm_i)\cdots m_r,
$$
where $b\in B$ and $m_1,\ldots,m_r\in M$. Thus $\Sym M=\bigoplus_{r\geq0}\Sym^rM$ is a $B^-$-module algebra under degree-zero derivations. In particular, this construction applies to $B=A=L_K(E)$.

\subsection{Multisets and monomial bases}
\label{subsec:multiconfiguration-notation}

A \emph{finite multiset} on a set $\Omega$ is represented by a function
$\mathsf{m}:\Omega\to\mathbb Z_{\geq0}$ with finite support; see \cite[\S~1.2, p.~15]{Stanley1986}.
All multisets considered below are finite. The value $\mathsf{m}(\omega)$ is the multiplicity of $\omega$ in $\mathsf{m}$.
Write $\supp(\mathsf{m})=\{\omega\in\Omega:\mathsf{m}(\omega)>0\}$ and
$|\mathsf{m}|=\sum_{\omega\in\Omega}\mathsf{m}(\omega)$, the \emph{cardinality} of $\mathsf{m}$.

Monomials are indexed by finitely supported families of nonnegative integers in \cite[Chapter~III, \S6, no.~6, Theorem~1 and formula~(15)]{Bourbaki1974}. We use the equivalent language of finite multisets to describe how elementary operators replace one occurrence of a basis element by another and how multiplicities decompose into quotients and remainders in prime characteristic.

For $r\geq0$, put
$$
\MConf_r(\Omega)=\{\mathsf{m}:\Omega\to\mathbb Z_{\geq0}:\supp(\mathsf{m})\text{ is finite and }|\mathsf{m}|=r\},
$$
and $\MConf(\Omega)=\bigcup_{r\geq0}\MConf_r(\Omega)$. The unique element of $\MConf_0(\Omega)$ is denoted by $\mathsf{0}$. For $\omega\in\Omega$, let $\delta_\omega$ be the multiset in which $\omega$ has multiplicity $1$ and every other element has multiplicity $0$.

\begin{example}
\label{ex:multiset-cardinality}
Let $E$ be the graph:
\begin{center}
    \begin{tikzpicture}
        \node at (0,0) (v) {$\bullet$};
        \node at (0,-0.3) {$v$};

        \node at (3,0) (w) {$\bullet$};
        \node at (3,-0.3) {$w$};

        \draw[->] (v) to[bend left=25] node[above] {$e$} (w);
        \draw[->] (v) to[bend right=25] node[below] {$f$} (w);
    \end{tikzpicture}
\end{center}
Then $w$ is a sink, and the Chen module $\mathbf N_w$ has basis $\Omega_w=\{w,e,f\}$. Define a multiset $\mathsf{m}$ on $\Omega_w$ by
$$
\mathsf{m}(e)=2,\qquad \mathsf{m}(f)=1
\quad\text{and}\quad \mathsf{m}(w)=0.
$$
Equivalently, $\mathsf{m}=2\delta_e+\delta_f$, where addition and nonnegative integer multiples of functions are taken componentwise. Thus
$$
\supp(\mathsf{m})=\{e,f\}
\quad\text{and}\quad
|\mathsf{m}|=3.
$$
The support has two elements, while the multiset has cardinality $3$. The multiplicities are nonnegative integers, so $\mathsf{m}(e)=2$ also when $\operatorname{char}K=2$.
\end{example}

If $S\subseteq\Omega$, we identify a multiset on $S$ with its extension by
zero to $\Omega$. Thus
$\MConf_r(S)=\{\mathsf{m}\in\MConf_r(\Omega):\supp(\mathsf{m})\subseteq S\}$.
For a finite subset $\mathcal X\subseteq\MConf(\Omega)$, put
$\supp(\mathcal X)=\bigcup_{\mathsf{m}\in\mathcal X}\supp(\mathsf{m})$.

All operations on $\MConf(\Omega)$ are componentwise. Thus
$(\mathsf{m}+\mathsf{n})(\omega)=\mathsf{m}(\omega)+\mathsf{n}(\omega)$. Write
$\mathsf{m}\leq\mathsf{n}$ if $\mathsf{m}(\omega)\leq\mathsf{n}(\omega)$ for every
$\omega\in\Omega$; in this case $\mathsf{n}-\mathsf{m}$ is also defined componentwise.
We further put
$$
(\mathsf{m}\wedge\mathsf{n})(\omega)=\min\{\mathsf{m}(\omega),\mathsf{n}(\omega)\}
\quad\text{and}\quad
(\mathsf{m}\vee\mathsf{n})(\omega)=\max\{\mathsf{m}(\omega),\mathsf{n}(\omega)\}.
$$
If $B\subseteq\Omega$, set $|\mathsf{m}|_B=\sum_{\omega\in B}\mathsf{m}(\omega)$.

For $r\geq0$, put
$\Conf_r(\Omega)=\{I\subseteq\Omega:|I|=r\}$.
A finite subset $I\subseteq\Omega$ is identified with its characteristic function
$\chi_I=\sum_{\omega\in I}\delta_\omega$. In this way, $\Conf_r(\Omega)$ embeds in
$\MConf_r(\Omega)$ as the set of multisets whose multiplicities are at most $1$.

Let $M$ be a $K$-vector space with basis $\Omega$. The space $\Sym^rM$ denotes the homogeneous component of degree $r$. For
$\mathsf{m}\in\MConf(\Omega)$, define
$x_{\mathsf{m}}=\compactprod_{\omega\in\supp(\mathsf{m})}\omega^{\mathsf{m}(\omega)} \in\Sym^{|\mathsf{m}|}M$,
with $x_{\mathsf{0}}=1\in\Sym^0M=K$. The total degree of $x_{\mathsf{m}}$ equals the cardinality $|\mathsf{m}|$ of $\mathsf{m}$.
For a finite subset $I\subseteq\Omega$, the monomial $x_{\chi_I}$ is square-free.

We record the following standard properties of symmetric algebras in the multiset notation introduced above; see \cite[Chapter~III, \S6, no.~2, Proposition~5; no.~6, Theorem~1 and formula~(15); Exercise~5(a)]{Bourbaki1974}. We include a proof so that the reader can check each assertion directly in this notation.

\begin{theorem}
\label{thm:multiconfiguration-basis}
Let $M$ be a $K$-vector space with basis $\Omega$. Then the following assertions hold.
\begin{enumerate}
\item For every $r\geq0$, the set
$\{x_{\mathsf{m}}:\mathsf{m}\in\MConf_r(\Omega)\}$
is a $K$-basis of $\Sym^rM$.

\item As a $K$-vector space, the symmetric algebra has the decomposition
$\Sym M=\bigoplus_{\mathsf{m}\in\MConf(\Omega)}Kx_{\mathsf{m}}$.

\item Multiplication is given by
$x_{\mathsf{m}}x_{\mathsf{n}}=x_{\mathsf{m}+\mathsf{n}}$
for all $\mathsf{m},\mathsf{n}\in\MConf(\Omega)$.

\item If $S\subseteq\Omega$ is finite and $M_S=\operatorname{span}_K(S)$, then the graded algebra homomorphism $\iota_S:\Sym M_S\to\Sym M$ induced by the inclusion $M_S\hookrightarrow M$ is injective. Its image is the subalgebra spanned by the $x_{\mathsf{m}}$ with $\supp(\mathsf{m})\subseteq S$. In particular,
$$
\Sym^rM_S=
\operatorname{span}_K\{x_{\mathsf{m}}:\mathsf{m}\in\MConf_r(\Omega),\ \supp(\mathsf{m})\subseteq S\}.
$$

\item If $|S|=n<\infty$, then
$$
\dim_K\Sym^rM_S=
\begin{cases}
1, & \text{if }n=0\text{ and }r=0,\\
0, & \text{if }n=0\text{ and }r\geq1,\\
\binom{n+r-1}{r}, & \text{if }n\geq1.
\end{cases}
$$
\end{enumerate}
\end{theorem}

\begin{proof}
Suppose first that $\Omega=\{\omega_1,\ldots,\omega_n\}$ is finite. The assignments $\omega_i\mapsto X_i$ and $X_i\mapsto\omega_i$ induce graded algebra homomorphisms
$$
\Phi:\Sym M\longrightarrow K[X_1,\ldots,X_n]
\quad\text{and}\quad
\Psi:K[X_1,\ldots,X_n]\longrightarrow\Sym M.
$$
The composite $\Phi\Psi$ fixes every $X_i$, and $\Psi\Phi$ fixes every $\omega_i$. Since these elements generate the respective algebras, both composites are identity maps. Under the resulting isomorphism, $x_{\mathsf{m}}$ corresponds to $X_1^{\mathsf{m}(\omega_1)}\cdots X_n^{\mathsf{m}(\omega_n)}$. Thus the vectors $x_{\mathsf{m}}$, $\mathsf{m}\in\MConf(\Omega)$, form a homogeneous $K$-basis of $\Sym M$, and those with $|\mathsf{m}|=r$ form a basis of $\Sym^rM$. Since multiplication adds exponents, $x_{\mathsf{m}}x_{\mathsf{n}}=x_{\mathsf{m}+\mathsf{n}}$.

Now let $\Omega$ be arbitrary. For a finite subset $S\subseteq\Omega$, put $M_S=\operatorname{span}_K(S)$ and let $\iota_S:\Sym M_S\to\Sym M$ be the graded algebra homomorphism induced by inclusion. Let $\pi_S:M\to M_S$ be the linear map fixing $S$ and sending $\Omega\setminus S$ to $0$. The linear map $\pi_S$ induces a graded $K$-algebra homomorphism $\Sym(\pi_S):\Sym M\to\Sym M_S$ that fixes $K$ and satisfies
$$
\Sym(\pi_S)(m_1\cdots m_r)=\pi_S(m_1)\cdots\pi_S(m_r),
$$
where $m_1,\ldots,m_r\in M$ and $r\geq1$.
Since $\pi_S$ restricts to the identity on $M_S$, we have
$$
\Sym(\pi_S)\circ\iota_S
=\operatorname{id}_{\Sym M_S},
$$
so $\iota_S$ is injective. We identify $\Sym M_S$ with its image under $\iota_S$.

Every element of $\Sym M$ is a finite linear combination of products of elements of $\Omega$, so the vectors $x_{\mathsf{m}}$ span $\Sym M$. Suppose that
$$
\sum_{\mathsf{m}\in\mathcal F}c_{\mathsf{m}}x_{\mathsf{m}}=0,
$$
where $\mathcal F\subseteq\MConf(\Omega)$ is finite, and put $S=\bigcup_{\mathsf{m}\in\mathcal F}\supp(\mathsf{m})$. Since $\iota_S$ is injective, the same relation holds in $\Sym M_S$. Linear independence in the finite case implies $c_{\mathsf{m}}=0$ for every $\mathsf{m}\in\mathcal F$. Hence the $x_{\mathsf{m}}$ form a $K$-basis of $\Sym M$. Since each $x_{\mathsf{m}}$ has degree $|\mathsf{m}|$,
$$
\Sym M=\bigoplus_{\mathsf{m}\in\MConf(\Omega)}Kx_{\mathsf{m}}
\quad\text{and}\quad
\Sym^rM=\bigoplus_{\mathsf{m}\in\MConf_r(\Omega)}Kx_{\mathsf{m}}.
$$

For $\mathsf{m},\mathsf{n}\in\MConf(\Omega)$, put $S=\supp(\mathsf{m})\cup\supp(\mathsf{n})$. By the finite case,
$$
x_{\mathsf{m}}x_{\mathsf{n}}=x_{\mathsf{m}+\mathsf{n}}
\quad\text{in }\Sym M_S\subseteq\Sym M.
$$
For every finite $S\subseteq\Omega$, the finite case also implies
$$
\Sym M_S=\bigoplus_{\mathsf{m}\in\MConf(S)}Kx_{\mathsf{m}}.
$$
Using the identification of multisets on $S$ with their extensions by zero to $\Omega$, we obtain
$$
\Sym^rM_S
=\bigoplus_{\mathsf{m}\in\MConf_r(S)}Kx_{\mathsf{m}}
=\operatorname{span}_K\{x_{\mathsf{m}}:\mathsf{m}\in\MConf_r(\Omega),\ \supp(\mathsf{m})\subseteq S\}.
$$

Finally, let $n=|S|$. If $n=0$, then $M_S=0$, so $\Sym^0M_S=K$ and $\Sym^rM_S=0$ for $r\geq1$. If $n\geq1$, enumerate $S=\{\omega_1,\ldots,\omega_n\}$. The map $\mathsf{m}\mapsto(\mathsf{m}(\omega_1),\ldots,\mathsf{m}(\omega_n))$ identifies $\MConf_r(S)$ with the tuples $(a_1,\ldots,a_n)\in\mathbb Z_{\geq0}^n$ satisfying $a_1+\cdots+a_n=r$. Each tuple is represented uniquely by a string of $r$ identical stars and $n-1$ bars, with $a_i$ stars in the $i$th group; empty groups are allowed. Choosing the bar positions among the $r+n-1$ positions shows that
$$
\dim_K\Sym^rM_S
=|\MConf_r(S)|
=\binom{n+r-1}{n-1}
=\binom{n+r-1}{r}.
$$
\end{proof}

\begin{example}
\label{ex:multiset-monomials}
For the graph in Example~\ref{ex:multiset-cardinality}, let $M=\mathbf N_w$. By Theorem~\ref{thm:multiconfiguration-basis},
$$
\Sym^2M=Kw^2\oplus Kwe\oplus Kwf\oplus Ke^2\oplus Kef\oplus Kf^2.
$$
Hence $\dim_K\Sym^2M=6=\binom{4}{2}$. The square-free monomials $we,wf,ef$ are indexed by the two-element subsets of $\Omega_w$. The monomials $w^2,e^2,f^2$ correspond to the multisets $2\delta_w,2\delta_e,2\delta_f$, respectively. All these products are taken in $\Sym M$. In particular, $w^2\in\Sym^2M$ is distinct from $w\in\Sym^1M$, although $w^2=w$ in $A=L_K(E)$.
\end{example}

For $z\in\Sym M$, write uniquely
$z=\sum_{\mathsf{m}\in\mathcal F}c_{\mathsf{m}}x_{\mathsf{m}}$,
where $\mathcal F\subseteq\MConf(\Omega)$ is finite and all
$c_{\mathsf{m}}$ are nonzero. We define
$$
\supp_{\MConf}(z)=\mathcal F
\quad\text{and}\quad
\supp_\Omega(z)=\bigcup_{\mathsf{m}\in\mathcal F}\supp(\mathsf{m}).
$$

\begin{lemma}
\label{lem:finite-support-reduction}
Let $z_1,\ldots,z_t\in\Sym M$. Then there is a finite subset $S\subseteq\Omega$ such that
$z_1,\ldots,z_t\in\Sym M_S$. If each $z_i$ is homogeneous of degree $r_i$, then
$z_i\in\Sym^{r_i}M_S$.
\end{lemma}

\begin{proof}
Using the monomial expansion given above for each $z_i$, put $S=\bigcup_{i=1}^t\supp_\Omega(z_i)$. Each $\supp_\Omega(z_i)$ is finite, so $S$ is finite. Every monomial in the expansion of $z_i$ is supported in $S$, and hence $z_i\in\Sym M_S$ for $1\leq i\leq t$. If $z_i$ is homogeneous of degree $r_i$, all monomials in its expansion have degree $r_i$. Thus $z_i\in\Sym^{r_i}M_S$.
\end{proof}

For $\mathsf{q}\in\MConf_r(\Omega)$, choose a finite set $F=\{v_1,\ldots,v_n\}\subseteq\Omega$ containing $\supp(\mathsf{q})$. Replacing one occurrence of $v_j$ by $v_i$ gives $\mathsf{q}-\delta_{v_j}+\delta_{v_i}$, where $1\leq i,j\leq n$ and $\mathsf{q}(v_j)>0$. For $\mathsf{m},\mathsf{n}\in\MConf_r(\Omega)$, define their distance by $d(\mathsf{m},\mathsf{n})=r-|\mathsf{m}\wedge\mathsf{n}|$.

\begin{proposition}
\label{prop:multiconfiguration-transport}
Let $\mathsf{m},\mathsf{n}\in\MConf_r(\Omega)$. Then
$$
d(\mathsf{m},\mathsf{n})
=|\mathsf{m}-\mathsf{m}\wedge\mathsf{n}|
=|\mathsf{n}-\mathsf{m}\wedge\mathsf{n}|
=\frac12\sum_{\omega\in\Omega}|\mathsf{m}(\omega)-\mathsf{n}(\omega)|.
$$
Moreover, $d(\mathsf{m},\mathsf{n})$ is the least number of steps needed to transform $\mathsf{m}$ into $\mathsf{n}$, each step replacing one occurrence of an element of $\Omega$ by another. More precisely, choose a finite set $F=\{v_1,\ldots,v_n\}\subseteq\Omega$ containing $\supp(\mathsf{m})\cup\supp(\mathsf{n})$, and put $d=d(\mathsf{m},\mathsf{n})$. There exist pairs of indices $(j_1,i_1),\ldots,(j_d,i_d)$ in $\{1,\ldots,n\}^2$ such that
$$
\mathsf{m}_0=\mathsf{m}
\quad\text{and}\quad
\mathsf{m}_k=\mathsf{m}_{k-1}-\delta_{v_{j_k}}+\delta_{v_{i_k}}
\quad\text{for }1\leq k\leq d
$$
are well-defined and satisfy $\mathsf{m}_d=\mathsf{n}$. No sequence of such operations from $\mathsf{m}$ to $\mathsf{n}$ has length less than $d$.
\end{proposition}

\begin{proof}
Since $|\mathsf{m}|=|\mathsf{n}|=r$, we have
$$
|\mathsf{m}-\mathsf{m}\wedge\mathsf{n}|=r-|\mathsf{m}\wedge\mathsf{n}|=|\mathsf{n}-\mathsf{m}\wedge\mathsf{n}|.
$$
For each $\omega\in\Omega$,
$$
|\mathsf{m}(\omega)-\mathsf{n}(\omega)|=\mathsf{m}(\omega)+\mathsf{n}(\omega)-2\min\{\mathsf{m}(\omega),\mathsf{n}(\omega)\}.
$$
Summing over $\omega$ yields
$$
\sum_{\omega\in\Omega}|\mathsf{m}(\omega)-\mathsf{n}(\omega)|=2r-2|\mathsf{m}\wedge\mathsf{n}|=2d(\mathsf{m},\mathsf{n}).
$$

Put $\mathsf{a}=\mathsf{m}-\mathsf{m}\wedge\mathsf{n}$ and $\mathsf{b}=\mathsf{n}-\mathsf{m}\wedge\mathsf{n}$, so $|\mathsf{a}|=|\mathsf{b}|=d$. Choose lists of indices $j_1,\ldots,j_d$ and $i_1,\ldots,i_d$ in which each $s\in\{1,\ldots,n\}$ occurs $\mathsf{a}(v_s)$ and $\mathsf{b}(v_s)$ times, respectively. If $s$ occurs in the first list, then $\mathsf{m}(v_s)>\mathsf{n}(v_s)$, so it does not occur in the second list. Consequently, at each step $1\leq k\leq d$,
$$
\mathsf{m}_{k-1}(v_{j_k})
=\mathsf{m}(v_{j_k})-|\{1\leq h<k:j_h=j_k\}|
\geq(\mathsf{m}\wedge\mathsf{n})(v_{j_k})+1>0.
$$
Thus every $\mathsf{m}_k$ is defined, and $\mathsf{m}_d=\mathsf{m}-\mathsf{a}+\mathsf{b}=\mathsf{n}$.

Any step $\mathsf{q}\to\mathsf{q}'$ replacing one occurrence of an element of $\Omega$ by another changes at most two multiplicities, each by $1$. Hence
$$
\sum_{\omega\in\Omega}|\mathsf{q}'(\omega)-\mathsf{n}(\omega)|
\geq\sum_{\omega\in\Omega}|\mathsf{q}(\omega)-\mathsf{n}(\omega)|-2.
$$
Since this sum is initially $2d(\mathsf{m},\mathsf{n})$ and is $0$ at $\mathsf{q}=\mathsf{n}$, every sequence of such operations from $\mathsf{m}$ to $\mathsf{n}$ has length at least $d(\mathsf{m},\mathsf{n})$.
\end{proof}

\begin{example}
\label{ex:multiset-distance}
For the basis $\Omega_w=\{w,e,f\}$ in Example~\ref{ex:multiset-cardinality}, put
$$
\mathsf{m}=2\delta_e+\delta_f
\quad\text{and}\quad
\mathsf{n}=\delta_f+2\delta_w.
$$
Then $|\mathsf{m}|=|\mathsf{n}|=3$, and
$$
\mathsf{m}\wedge\mathsf{n}=\delta_f
\quad\text{and}\quad
\mathsf{m}\vee\mathsf{n}=2\delta_e+\delta_f+2\delta_w.
$$
Thus $d(\mathsf{m},\mathsf{n})=3-1=2$. The sequence
$$
2\delta_e+\delta_f
\longrightarrow\delta_e+\delta_f+\delta_w
\longrightarrow\delta_f+2\delta_w
$$
replaces one occurrence of $e$ by $w$ at each step and has minimum length by Proposition~\ref{prop:multiconfiguration-transport}. In this example, $|\mathsf{m}\wedge\mathsf{n}|=1$ and $|\mathsf{m}\vee\mathsf{n}|=5$; neither operation preserves the common cardinality $3$.
\end{example}

Assume now that $\operatorname{char}K=\ell>0$. For
$\mathsf{m}\in\MConf(\Omega)$, put
$$
\left\lfloor\frac{\mathsf{m}}{\ell}\right\rfloor(\omega)
=
\left\lfloor\frac{\mathsf{m}(\omega)}{\ell}\right\rfloor
\quad\text{and}\quad
\operatorname{rem}_{\ell}(\mathsf{m})(\omega)
=
\mathsf{m}(\omega)-\ell\left\lfloor\frac{\mathsf{m}(\omega)}{\ell}\right\rfloor.
$$
Set
$b_\ell(\mathsf{m})=\left|\left\lfloor\frac{\mathsf{m}}{\ell}\right\rfloor\right|$.
For $d\geq0$, let
$$
\mathcal R_d^{(\ell)}(\Omega)=
\{\mathsf{a}\in\MConf_d(\Omega):0\leq\mathsf{a}(\omega)<\ell\text{ for all }\omega\in\Omega\},
$$
and put $\mathcal R^{(\ell)}(\Omega)=\bigcup_{d\geq0}\mathcal R_d^{(\ell)}(\Omega)$.
Thus $\mathcal R^{(\ell)}(\Omega)$ consists of the multisets in which every element has multiplicity less than $\ell$. For a vector space $M$ with basis $\Omega$, define
$$
\Fr_q(M)=
\operatorname{span}_K\{x_{\ell\mathsf{q}}:\mathsf{q}\in\MConf_q(\Omega)\}
\subseteq\Sym^{q\ell}M
\quad\text{and}\quad
\Fr(M)=\bigoplus_{q\geq0}\Fr_q(M).
$$

\begin{theorem}
\label{thm:frobenius-decomposition-multiconfigurations}
Assume $\operatorname{char}K=\ell>0$, and let $M$ be a $K$-vector space with basis
$\Omega$. Then the following assertions hold.
\begin{enumerate}
\item Every $\mathsf{m}\in\MConf(\Omega)$ has a unique decomposition
$\mathsf{m}=\ell\mathsf{q}+\mathsf{a}$,
with $\mathsf{q}\in\MConf(\Omega)$ and
$\mathsf{a}\in\mathcal R^{(\ell)}(\Omega)$. Namely,
$\mathsf{q}=\left\lfloor\frac{\mathsf{m}}{\ell}\right\rfloor$ and $\mathsf{a}=\operatorname{rem}_{\ell}(\mathsf{m})$.

\item For this decomposition,
$$
x_{\mathsf{m}}=x_{\ell\mathsf{q}}x_{\mathsf{a}},
\qquad
b_\ell(\mathsf{m})=|\mathsf{q}|
\quad\text{and}\quad
|\mathsf{a}|\equiv |\mathsf{m}|\pmod{\ell}.
$$

\item For every $q\geq0$,
$\Fr_q(M)=\operatorname{span}_K\{z^\ell:z\in\Sym^qM\}$.
Consequently, $\Fr(M)$ is the graded subalgebra of $\Sym M$ generated by the elements
$\omega^\ell$, $\omega\in\Omega$.

\item $\Sym M$ is a free module over $\Fr(M)$ with basis
$\{x_{\mathsf{a}}:\mathsf{a}\in\mathcal R^{(\ell)}(\Omega)\}$.
Equivalently,
$\Sym M=\bigoplus_{\mathsf{a}\in\mathcal R^{(\ell)}(\Omega)}\Fr(M)x_{\mathsf{a}}$.
\end{enumerate}
\end{theorem}

\begin{proof}
Apply Euclidean division by $\ell$ to each $\mathsf{m}(\omega)$:
$$
\mathsf{m}(\omega)=\ell\mathsf{q}(\omega)+\mathsf{a}(\omega),
\quad\text{with }0\leq\mathsf{a}(\omega)<\ell.
$$
If $\mathsf{m}(\omega)=0$, then $\mathsf{q}(\omega)=\mathsf{a}(\omega)=0$. Thus $\supp(\mathsf{q})\cup\supp(\mathsf{a})\subseteq\supp(\mathsf{m})$, so both supports are finite. The quotient and remainder are unique for every $\omega\in\Omega$, so the decomposition $\mathsf{m}=\ell\mathsf{q}+\mathsf{a}$ is unique.

By the multiplication rule, we get
$x_{\ell\mathsf{q}}x_{\mathsf{a}}=x_{\ell\mathsf{q}+\mathsf{a}}=x_{\mathsf{m}}$.
Moreover,
$b_\ell(\mathsf{m}) = \sum_{\omega\in\Omega}\left\lfloor\frac{\mathsf{m}(\omega)}{\ell}\right\rfloor = |\mathsf{q}|$.
The identity $|\mathsf{m}|=\ell|\mathsf{q}|+|\mathsf{a}|$ implies
$|\mathsf{a}|\equiv|\mathsf{m}|\pmod{\ell}$.

For (3), write $z\in\Sym^qM$ as
$z=\sum_{\mathsf{u}\in\mathcal F}c_{\mathsf{u}}x_{\mathsf{u}}$
with $\mathcal F\subseteq\MConf_q(\Omega)$ finite. Since $\Sym M$ is commutative and
$\operatorname{char}K=\ell$, the binomial theorem implies
$$
z^\ell=\sum_{\mathsf{u}\in\mathcal F}c_{\mathsf{u}}^{\,\ell}x_{\mathsf{u}}^{\ell}
=\sum_{\mathsf{u}\in\mathcal F}c_{\mathsf{u}}^{\,\ell}x_{\ell\mathsf{u}}.
$$
Thus every $\ell$th power from $\Sym^qM$ lies in $\Fr_q(M)$. Conversely, each basis
vector $x_{\ell\mathsf{u}}$ of $\Fr_q(M)$ equals $x_{\mathsf{u}}^{\ell}$. Hence
$\Fr_q(M)$ is the span of these powers. Moreover,
$x_{\ell\mathsf{q}}=\compactprod_{\omega\in\supp(\mathsf{q})}(\omega^\ell)^{\mathsf{q}(\omega)}$.
Therefore $\Fr(M)$ is generated by the elements $\omega^\ell$, $\omega\in\Omega$.

It remains to prove (4). By (1), every multiset $\mathsf{m}$ has a unique form
$\ell\mathsf{q}+\mathsf{a}$ with $\mathsf{a}\in\mathcal R^{(\ell)}(\Omega)$. Hence every monomial basis vector of $\Sym M$ has the form
$x_{\mathsf{m}}=x_{\ell\mathsf{q}}x_{\mathsf{a}}\in\Fr(M)x_{\mathsf{a}}$.
Thus the $x_{\mathsf{a}}$, with $\mathsf{a}\in\mathcal R^{(\ell)}(\Omega)$, generate $\Sym M$ as an $\Fr(M)$-module.

Suppose that a finite relation
$\sum_{\mathsf{a}\in\mathcal A} f_{\mathsf{a}}x_{\mathsf{a}}=0$
holds, where $\mathcal A\subseteq\mathcal R^{(\ell)}(\Omega)$ is finite and each
$f_{\mathsf{a}}\in\Fr(M)$. Write each
$f_{\mathsf{a}}=\sum_{\mathsf{q}\in\mathcal Q_{\mathsf{a}}}c_{\mathsf{q},\mathsf{a}}x_{\ell\mathsf{q}}$
with $\mathcal Q_{\mathsf{a}}$ finite. The relation becomes
$$
\sum_{\mathsf{a}\in\mathcal A}
\sum_{\mathsf{q}\in\mathcal Q_{\mathsf{a}}}
c_{\mathsf{q},\mathsf{a}}x_{\ell\mathsf{q}+\mathsf{a}}=0.
$$
Uniqueness in (1) makes the multisets $\ell\mathsf{q}+\mathsf{a}$ pairwise
distinct. Since the $x_{\mathsf{m}}$ form a $K$-basis of $\Sym M$, every
$c_{\mathsf{q},\mathsf{a}}$ is zero. Hence every $f_{\mathsf{a}}=0$, so the $x_{\mathsf{a}}$, with $\mathsf{a}\in\mathcal R^{(\ell)}(\Omega)$, form a basis of $\Sym M$ over $\Fr(M)$.
\end{proof}

\begin{example}
\label{ex:multiset-division}
Assume $\operatorname{char}K=3$, and let $M=\mathbf N_w$ for the graph in Example~\ref{ex:multiset-cardinality}. Put $\mathsf{m}=7\delta_e+4\delta_f+2\delta_w$. With
$$
\mathsf{q}=2\delta_e+\delta_f
\quad\text{and}\quad
\mathsf{a}=\delta_e+\delta_f+2\delta_w,
$$
we have
$$
\mathsf{m}=3\mathsf{q}+\mathsf{a},\qquad
b_3(\mathsf{m})=|\mathsf{q}|=3
\quad\text{and}\quad
|\mathsf{m}|=13=3\cdot3+4.
$$
The corresponding factorization in $\Sym M$ is
$$
x_{\mathsf{m}}=e^7f^4w^2=(e^2f)^3(efw^2),
$$
where $(e^2f)^3=x_{3\mathsf{q}}\in\Fr_3(M)$ and $efw^2=x_{\mathsf{a}}$. Here $\mathsf{a}\in\mathcal R_4^{(3)}(\Omega_w)$: every multiplicity is less than $3$, although $|\mathsf{a}|=4$.
\end{example}

\begin{remark}
The decomposition of multiplicities in Theorem~\ref{thm:frobenius-decomposition-multiconfigurations} is independent of the characteristic. The hypothesis $\operatorname{char}K=\ell$ is needed for the equality $\Fr_q(M)=\operatorname{span}_K\{z^\ell:z\in\Sym^qM\}$. For the unique decomposition $\mathsf{m}=\ell\mathsf{q}+\mathsf{a}$ in that theorem, the value $b_\ell(\mathsf{m})=|\mathsf{q}|$ will determine the Frobenius filtration, and $\mathsf{a}$ will index the monomial classes in its successive quotients; see Theorems~\ref{thm:frobenius-filtration} and~\ref{thm:frobenius-filtration-graded}.
\end{remark}

\section{Dense actions and matrix units}
\label{sec:local-density}

Let $A=L_K(E)$, and let $M$ be a left $A$-module with fixed $K$-basis $\Omega$. We prove that if $A$ acts densely on $M$, then $U(A^-)$ acts densely on $\Sym^rM$ for every $r\geq1$ with $r!\neq0$ in $K$. To prove this, we construct elements of $U(A^-)$ whose restrictions to $\Sym^r(\operatorname{span}_K(F))$ realize all matrix units relative to the monomial basis, for each finite $F\subseteq\Omega$. We verify that $A$ acts densely on the Chen modules $V_{[p]}$ and $\mathbf N_w$ and establish finite separation for nonisomorphic Chen modules. Section~4 applies these results to prove simplicity, identify the endomorphism algebras, and determine the $K$-vector spaces of $A^-$-module homomorphisms $\Sym^rM\to\Sym^sN$, where $M$ and $N$ are Chen modules of the form $V_{[p]}$ or $\mathbf N_w$.

For a $K$-vector space $V$, the \emph{finite topology} on $\End_K(V)$ has a neighborhood basis at $T\in\End_K(V)$ consisting of the sets
$$
\mathcal N(T;v_1,\ldots,v_n)
=\{S\in\End_K(V):S(v_i)=T(v_i)\text{ for }1\leq i\leq n\},
$$
where $n\geq1$ and $v_1,\ldots,v_n\in V$. This is the topology $\mathcal T$ in \cite[\S11, pp.~178--179]{Lam2001}.

We say that an associative $K$-algebra $R$ \emph{acts densely} on a left $R$-module $V$ if, for every $T\in\End_K(V)$ and every finite subset $X\subseteq V$, there exists $a\in R$ such that $ax=T(x)$ for all $x\in X$. Equivalently, the image of $R$ in $\End_K(V)$ is dense in the finite topology. This is also equivalent to the following condition: for every finite linearly independent set $v_1,\ldots,v_n\in V$ and arbitrary $w_1,\ldots,w_n\in V$, some $a\in R$ satisfies $av_i=w_i$ for $1\leq i\leq n$. The image is a \emph{dense set of linear transformations} in the terminology of \cite[Proposition~11.18]{Lam2001}.

For a left $A$-module $M$ with fixed $K$-basis $\Omega$, $A$ acts densely on $M$ if and only if, for every finite subset $F=\{v_1,\ldots,v_n\}\subseteq\Omega$ and every $1\leq i,j\leq n$, there exists $a_{ij}\in A$ such that
$$
a_{ij}v_k=\delta_{jk}v_i,
$$
where $1\leq k\leq n$. The choices may depend on the finite sets fixed in each construction; throughout the paper, we suppress this dependence in the notation. Indeed, a dense action realizes each of these prescribed actions on the linearly independent set $F$. Conversely, let $x_1,\ldots,x_t\in M$ be linearly independent and let $y_1,\ldots,y_t\in M$. Choose a finite $F=\{v_1,\ldots,v_n\}\subseteq\Omega$ containing the supports of all these vectors, and extend $x_s\mapsto y_s$ to an endomorphism $T$ of $M_F=\operatorname{span}_K(F)$. Write $Tv_j=\sum_{i=1}^n t_{ij}v_i$ for $1\leq j\leq n$. Then
$$
a=\sum_{i,j=1}^n t_{ij}a_{ij}\in A
\quad\text{satisfies}\quad
ax_s=y_s\text{ for }1\leq s\leq t.
$$
Thus $A$ acts densely on $M$. The listing of $F$ is local to this calculation; no order on $\Omega$ is fixed.

For an arbitrary left $A^-$-module $M$ with basis $\Omega$, density of the image of $A^-$ is equivalent to the following condition: for every finite $F=\{v_1,\ldots,v_n\}\subseteq\Omega$ and $1\leq i,j\leq n$, there is $a_{ij}\in A^-$ such that $a_{ij}v_k=\delta_{jk}v_i$ for $1\leq k\leq n$. Both implications use only $K$-linearity, so no associative $A$-module structure on $M$ is required.

\begin{definition}
\label{def:local-matrix}
Let $M$ and $N$ be left $A$-modules with fixed $K$-bases $\Omega$ and $\Psi$, respectively. We say that $(M,\Omega)$ \emph{finitely separates from} $(N,\Psi)$ if, for every finite $F=\{v_1,\ldots,v_n\}\subseteq\Omega$, every finite $G\subseteq\Psi$, and every $1\leq i\leq n$, there is an idempotent $P_i\in A$ such that
\begingroup
\postdisplaypenalty=10000
$$
P_iv_k=\delta_{ik}v_i
\quad\text{and}\quad
P_iu=0,
$$
where $1\leq k\leq n$ and $u\in G$.
\endgroup
The pairs $(M,\Omega)$ and $(N,\Psi)$ are \emph{finitely separated} if each finitely separates from the other.
\end{definition}

Recall that, for $r\geq0$, the condition $r!\neq0$ in $K$ is equivalent to $\operatorname{char}K=0$ or $\operatorname{char}K=\ell>r$. If $r!\neq0$ in $K$, then the scalars $0,1,\ldots,r$ are pairwise distinct in $K$.

\begin{lemma}
\label{lem:prefix-projections}
Let $M$ be either $V_{[p]}$ or $\mathbf N_w$, with basis $\Omega$. For a
finite path $\alpha$, put $P_\alpha=\alpha\alpha^*$. Then $P_\alpha$ is an idempotent of
$A$. Moreover, for $\omega\in\Omega$,
$$
P_\alpha\omega=
\begin{cases}
\omega, & \text{if }\omega=\alpha\tau,\\
0, & \text{otherwise.}
\end{cases}
$$
\end{lemma}

\begin{proof}
Since $\alpha^*\alpha=r(\alpha)$, it follows that 
$$
P_\alpha^2=\alpha\alpha^*\alpha\alpha^*=\alpha r(\alpha)\alpha^*=P_\alpha.
$$
The asserted action of $P_\alpha$ follows from Proposition~\ref{prop:chen-standard-monomial-action} with $\mu=\nu=\alpha$.
\end{proof}

\begin{proposition}
\label{prop:chen-local-matrix}
Let $A=L_K(E)$, and let $M$ be either $V_{[p]}$ or $\mathbf N_w$, with basis $\Omega$.
Then $A$ acts densely on $M$. Moreover, for every finite $F=\{v_1,\ldots,v_n\}\subseteq\Omega$, there are pairwise orthogonal idempotents $P_1,\ldots,P_n\in A$ such that $P_iv_k=\delta_{ik}v_i$ for $1\leq i,k\leq n$.
\end{proposition}

\begin{proof}
By Theorem~\ref{thm:chen-path-type-modules}, $M$ is simple and $\End_A(M)=K\operatorname{id}_M$. Let $A^+=A\oplus K$ be the unitization of $A$, acting on $M$ by $(a,\lambda)m=am+\lambda m$. The $A$-submodules and the $A^+$-submodules of $M$ coincide, and $\End_{A^+}(M)=\End_A(M)$. According to \cite[Theorem~11.16, pp.~179--180]{Lam2001}, $A^+$ acts densely on $M$. Let $T\in\End_K(M)$ and let $X\subseteq M$ be finite. Since $A$ has local units and $AM=M$, choose an idempotent $e\in A$ with $ex=x$ for every $x\in X$. Choose $(a,\lambda)\in A^+$ such that $ax+\lambda x=T(x)$ for every $x\in X$. Then $(ae+\lambda e)x=T(x)$ for every $x\in X$, so $A$ acts densely on $M$.

It remains to construct the orthogonal idempotents. First let $M=\mathbf N_w$, and fix a finite subset $F=\{p_1,\ldots,p_n\}\subseteq\Omega_w$. For $1\leq j,k\leq n$, we have $r(p_j)=r(p_k)=w$. If $p_k=p_j\alpha$ or $p_j=p_k\alpha$ for some $\alpha\in\operatorname{Path}(E)$, then $s(\alpha)=w$. Since $s^{-1}(w)=\varnothing$, it follows that $|\alpha|=0$ and $\alpha=w$, so $p_j=p_k$. Thus, if $j\neq k$, neither factorization is possible, and so $p_j^*p_k=0$. Since $p_j^*p_j=r(p_j)=w$, we obtain $p_j^*p_k=\delta_{jk}w$ for $1\leq j,k\leq n$. The idempotents $P_i=p_ip_i^*$ satisfy $P_ip_k=\delta_{ik}p_i$ for $1\leq i,k\leq n$, and $P_iP_k=0=P_kP_i$ whenever $i\neq k$.

Now let $M=V_{[p]}$, and fix a finite subset $F=\{p_1,\ldots,p_n\}\subseteq[p]$. Since the paths in $F$ are pairwise distinct, choose $L\geq1$ such that $\tau_{\leq L}(p_1),\ldots,\tau_{\leq L}(p_n)$ are pairwise distinct. For $1\leq i\leq n$, put $\alpha_i=\tau_{\leq L}(p_i)$ and $P_i=\alpha_i\alpha_i^*$. By Lemma~\ref{lem:prefix-projections}, $P_ip_k=\delta_{ik}p_i$ for $1\leq i,k\leq n$. If $i\neq k$, then $|\alpha_i|=|\alpha_k|=L$ and $\alpha_i\neq\alpha_k$, so $\alpha_i^*\alpha_k=0$ and $P_iP_k=0=P_kP_i$.
\end{proof}

\begin{proposition}
\label{prop:chen-separated}
Let $M$ and $N$ be Chen modules of the form $V_{[p]}$ or $\mathbf N_w$, with respective bases $\Omega$ and $\Psi$, and assume $M\not\cong N$. Then $(M,\Omega)$ and $(N,\Psi)$ are finitely separated. More precisely, if $F=\{p_1,\ldots,p_n\}\subseteq\Omega$ and $G=\{q_1,\ldots,q_m\}\subseteq\Psi$ are finite, then there are pairwise orthogonal idempotents $P_1,\ldots,P_n\in A$ such that $P_ip_k=\delta_{ik}p_i$ for $1\leq i,k\leq n$ and $P_iG=0$ for $1\leq i\leq n$.
\end{proposition}

\begin{proof}
First suppose that $M=\mathbf N_w$. By the calculation in the proof of Proposition~\ref{prop:chen-local-matrix}, $p_i^*p_k=\delta_{ik}w$ for $1\leq i,k\leq n$. Hence the idempotents $P_i=p_ip_i^*$ satisfy $P_ip_k=\delta_{ik}p_i$ and $P_iP_k=0=P_kP_i$ for $i\neq k$.

If $N=\mathbf N_v$ with $v\neq w$ and $q_j=p_i\alpha$ for some $\alpha\in\operatorname{Path}(E)$, then $s(\alpha)=w$. Since $s^{-1}(w)=\varnothing$, we have $\alpha=w$, so $v=r(q_j)=r(p_i)=w$, a contradiction. If $N=V_{[q]}$ and $q_j=p_i\tau$ for an infinite path $\tau$, then $s(\tau)=w$, again contradicting $s^{-1}(w)=\varnothing$. Thus no $q_j$ has $p_i$ as an initial segment, and Lemma~\ref{lem:prefix-projections} implies $P_iq_j=0$ for $1\leq i\leq n$ and $1\leq j\leq m$.

Suppose that $M=V_{[p]}$. Choose $L_0\geq1$ such that $\tau_{\leq L_0}(p_1),\ldots,\tau_{\leq L_0}(p_n)$ are pairwise distinct. If $N=V_{[q]}$ with $[p]\neq[q]$, then $p_i\neq q_j$ for every $i,j$. For each such pair, choose $L_{ij}\geq1$ such that $\tau_{\leq L_{ij}}(p_i)\neq\tau_{\leq L_{ij}}(q_j)$, and take $L\geq L_0$ with $L\geq L_{ij}$ for all $i,j$. If $N=\mathbf N_w$, take $L\geq L_0$ with $L>|q_j|$ for every $j$. In either case, put $\alpha_i=\tau_{\leq L}(p_i)$ for $1\leq i\leq n$. The $\alpha_i$ are pairwise distinct, and no $q_j$ can have the form $\alpha_i\tau$. Put $P_i=\alpha_i\alpha_i^*$. For $i\neq k$, the relation $\alpha_i^*\alpha_k=0$ implies $P_iP_k=0=P_kP_i$. Lemma~\ref{lem:prefix-projections} also implies $P_ip_k=\delta_{ik}p_i$ for $1\leq i,k\leq n$ and $P_iq_j=0$ for $1\leq i\leq n$ and $1\leq j\leq m$.
\end{proof}

\subsection{Multiplicity operators and projections}

Let $M$ be a left $A$-module with fixed $K$-basis $\Omega$, and assume that $A$ acts densely on $M$. For a finite subset $F=\{v_1,\ldots,v_n\}\subseteq\Omega$, put $M_F=\operatorname{span}_K(F)$. For $1\leq i\leq n$, choose $h_i\in A$ such that $h_iv_k=\delta_{ik}v_i$, where $1\leq k\leq n$. For $B\subseteq F$, put $h_B=\sum_{i:v_i\in B}h_i$, and set $H_F=\sum_{i=1}^n h_i$.

\begin{theorem}
\label{thm:multiplicity-calculus}
Let $F=\{v_1,\ldots,v_n\}\subseteq\Omega$ and let $r\geq0$. On $\Sym^rM_F$, the following hold.
\begin{enumerate}
\item For $1\leq i\leq n$ and $\mathsf{m}\in\MConf_r(F)$,
$h_i x_{\mathsf{m}}=\mathsf{m}(v_i)x_{\mathsf{m}}$.
\item For $B\subseteq F$,
$h_B x_{\mathsf{m}}=|\mathsf{m}|_B x_{\mathsf{m}}$.
In particular, $H_F$ acts as $rI$ on $\Sym^rM_F$.
\item If $1\leq i,j\leq n$ and $a_{ij}\in A$ satisfies $a_{ij}v_k=\delta_{jk}v_i$ for $1\leq k\leq n$, then
$$
a_{ij} x_{\mathsf{m}}=
\begin{cases}
0, & \text{if }\mathsf{m}(v_j)=0,\\
\mathsf{m}(v_j)x_{\mathsf{m}-\delta_{v_j}+\delta_{v_i}}, & \text{if }\mathsf{m}(v_j)>0.
\end{cases}
$$
\item On $\Sym^rM_F$,
$[h_B,a_{ij}]=(\mathbf 1_B(v_i)-\mathbf 1_B(v_j))a_{ij}$.
\end{enumerate}
\end{theorem}

\begin{proof}
For (1), fix $1\leq i\leq n$ and $\mathsf{m}\in\MConf_r(F)$. Write $x_{\mathsf{m}}=\compactprod_{k=1}^n v_k^{\mathsf{m}(v_k)}$. By the derivation rule,
$$
h_i x_{\mathsf{m}}
=\sum_{\substack{1\leq k\leq n\\\mathsf{m}(v_k)>0}}
\mathsf{m}(v_k)\Bigl({\textstyle\compactprod_{\substack{1\leq s\leq n\\s\neq k}}v_s^{\mathsf{m}(v_s)}}\Bigr)
v_k^{\mathsf{m}(v_k)-1}(h_i v_k).
$$
Since $h_i v_k=\delta_{ik}v_i$, every term with $k\neq i$ is zero. If $\mathsf{m}(v_i)=0$, the index $k=i$ does not occur in the sum, so $h_i x_{\mathsf{m}}=0$. If $\mathsf{m}(v_i)>0$, then
$$
h_i x_{\mathsf{m}}
=\mathsf{m}(v_i)\Bigl({\textstyle\compactprod_{\substack{1\leq s\leq n\\s\neq i}}v_s^{\mathsf{m}(v_s)}}\Bigr)
v_i^{\mathsf{m}(v_i)-1}v_i
=\mathsf{m}(v_i)x_{\mathsf{m}}.
$$
Thus $h_i x_{\mathsf{m}}=\mathsf{m}(v_i)x_{\mathsf{m}}$ in both cases.

Summing over the indices $i$ with $v_i\in B$, we obtain $h_Bx_{\mathsf{m}}=|\mathsf{m}|_Bx_{\mathsf{m}}$. Taking $B=F$ shows that $H_F$ acts as $rI$ on $\Sym^rM_F$. This proves (2).

For (3), if $\mathsf{m}(v_j)=0$, then $a_{ij}v_k=0$ for every $v_k\in\supp(\mathsf{m})$, so $a_{ij} x_{\mathsf{m}}=0$. If $\mathsf{m}(v_j)>0$, then, by Theorem~\ref{thm:symmetric-powers-lie-modules}, the relations $a_{ij}v_j=v_i$ and $a_{ij}v_k=0$ for $k\neq j$ leave exactly $\mathsf{m}(v_j)$ nonzero summands, each equal to $x_{\mathsf{m}-\delta_{v_j}+\delta_{v_i}}$.

For (4), if $\mathsf{m}(v_j)=0$, both sides vanish on $x_{\mathsf{m}}$. Otherwise, put $\mathsf{n}=\mathsf{m}-\delta_{v_j}+\delta_{v_i}$. Then
$$
h_Ba_{ij} x_{\mathsf{m}}=\mathsf{m}(v_j)|\mathsf{n}|_B x_{\mathsf{n}}
\quad\text{and}\quad
a_{ij}h_B x_{\mathsf{m}}=|\mathsf{m}|_B\mathsf{m}(v_j)x_{\mathsf{n}}.
$$
Subtracting these equations and using $|\mathsf{n}|_B-|\mathsf{m}|_B=\mathbf 1_B(v_i)-\mathbf 1_B(v_j)$, we obtain $[h_B,a_{ij}]=(\mathbf 1_B(v_i)-\mathbf 1_B(v_j))a_{ij}$ on $\Sym^rM_F$.
\end{proof}

Assume now that $r!\neq0$ in $K$. For $0\leq i\leq r$, set
$$
L_i^{(r)}(X)=\compactprod_{\substack{0\leq j\leq r\\j\neq i}}\frac{X-j}{i-j}\in K[X].
$$
Then $L_i^{(r)}(j)=\delta_{i,j}$ for $0\leq j\leq r$. For $\mathsf{m}\in\MConf_r(F)$, define
$P_{\mathsf{m}}=\compactprod_{i=1}^n L_{\mathsf{m}(v_i)}^{(r)}(h_i)\in U(A^-)$,
with the factors taken in the order of the chosen listing of $F$.

\begin{theorem}
\label{thm:local-lagrange-projections}
Assume $r!\neq0$ in $K$, and let $F=\{v_1,\ldots,v_n\}\subseteq\Omega$. Then, on $\Sym^rM_F$,
$$
P_{\mathsf{m}} x_{\mathsf{n}}=
\begin{cases}
x_{\mathsf{m}}, & \text{if }\mathsf{n}=\mathsf{m},\\
0, & \text{if }\mathsf{n}\neq\mathsf{m}.
\end{cases}
$$
Consequently, the image of the unital subalgebra of $U(A^-)$ generated by $h_1,\ldots,h_n$ is the full diagonal algebra with respect to the basis $\{x_{\mathsf{m}}:\mathsf{m}\in\MConf_r(F)\}$.
\end{theorem}

\begin{proof}
Let $\mathcal B$ be the unital subalgebra of $U(A^-)$ generated by $h_1,\ldots,h_n$. By Theorem~\ref{thm:multiplicity-calculus}, each $x_{\mathsf{n}}$ with $\mathsf{n}\in\MConf_r(F)$ is an eigenvector of every $h_i$, with eigenvalue $\mathsf{n}(v_i)$. Hence
$$
P_{\mathsf{m}} x_{\mathsf{n}}=\Bigl({\textstyle\compactprod_{i=1}^n L_{\mathsf{m}(v_i)}^{(r)}(\mathsf{n}(v_i))}\Bigr)x_{\mathsf{n}}.
$$
The identities $L_i^{(r)}(j)=\delta_{i,j}$ imply $P_{\mathsf{m}}x_{\mathsf{n}}=\delta_{\mathsf{m},\mathsf{n}}x_{\mathsf{m}}$.

Every diagonal operator $D$ on $\Sym^rM_F$, with $Dx_{\mathsf{m}}=\lambda_{\mathsf{m}}x_{\mathsf{m}}$, satisfies
$$
D=\Bigl({\textstyle\sum_{\mathsf{m}\in\MConf_r(F)}\lambda_{\mathsf{m}}P_{\mathsf{m}}}\Bigr)\Big|_{\Sym^rM_F}.
$$
Conversely, each $h_i$ acts diagonally on $\Sym^rM_F$, so every operator in the image of $\mathcal B$ is diagonal. Hence the image of $\mathcal B$ is the full diagonal algebra.
\end{proof}

\subsection{Matrix units and surjectivity}

Let $F=\{v_1,\ldots,v_n\}\subseteq\Omega$ and let $\mathsf{m},\mathsf{n}\in\MConf_r(F)$. Put $d=d(\mathsf{m},\mathsf{n})=r-|\mathsf{m}\wedge\mathsf{n}|$. Consider a sequence of index pairs
$\Pi=((j_1,i_1),\ldots,(j_d,i_d))$
in $\{1,\ldots,n\}^2$ such that each $s\in\{1,\ldots,n\}$ occurs among $j_1,\ldots,j_d$ exactly $(\mathsf{m}-\mathsf{m}\wedge\mathsf{n})(v_s)$ times and among $i_1,\ldots,i_d$ exactly $(\mathsf{n}-\mathsf{m}\wedge\mathsf{n})(v_s)$ times.

\begin{lemma}
\label{lem:transport-plan-admissible}
Let $\Pi$ have the occurrence counts specified in the preceding paragraph, and put
$\mathsf{m}_0=\mathsf{m}$ and $\mathsf{m}_k=\mathsf{m}_{k-1}-\delta_{v_{j_k}}+\delta_{v_{i_k}}$ for $1\leq k\leq d$.
Then every $\mathsf{m}_k$ is well-defined and $\mathsf{m}_d=\mathsf{n}$.
\end{lemma}

\begin{proof}
Put $\mathsf{c}=\mathsf{m}\wedge\mathsf{n}$. If $s$ occurs among $j_1,\ldots,j_d$, then $\mathsf{m}(v_s)>\mathsf{n}(v_s)$, so it does not occur among $i_1,\ldots,i_d$. For $1\leq k\leq d$, the prescribed number of occurrences of $j_k$ among $j_1,\ldots,j_d$ implies
$$
\begin{aligned}
\mathsf{m}_{k-1}(v_{j_k})
&=\mathsf{m}(v_{j_k})-|\{1\leq h<k:j_h=j_k\}|\\
&\geq\mathsf{c}(v_{j_k})+1>0.
\end{aligned}
$$
Thus each $\mathsf{m}_k$ is defined. Finally, we have $\mathsf{m}_d=\mathsf{m}-(\mathsf{m}-\mathsf{c})+(\mathsf{n}-\mathsf{c})=\mathsf{n}$.
\end{proof}

\begin{theorem}
\label{thm:transport-multiconfigurations}
Assume that $A$ acts densely on a left $A$-module $M$ with fixed $K$-basis $\Omega$. Let $F=\{v_1,\ldots,v_n\}\subseteq\Omega$ and $\mathsf{m},\mathsf{n}\in\MConf_r(F)$. For a sequence $\Pi$ as in Lemma~\ref{lem:transport-plan-admissible}, there is $U_{\Pi}\in U(A^-)$ such that $U_{\Pi}x_{\mathsf{m}}=c_{\mathsf{m},\mathsf{n}}x_{\mathsf{n}}$, where $c_{\mathsf{m},\mathsf{n}}
=\compactprod_{s=1}^n
\big(\mathsf{m}(v_s)\big)_{\mathsf{m}(v_s)-(\mathsf{m}\wedge\mathsf{n})(v_s)}$.
Here $(q)_0=1$ and $(q)_a=q(q-1)\cdots(q-a+1)$ for $a>0$. The scalar $c_{\mathsf{m},\mathsf{n}}$ is independent of the choice of $\Pi$. If $r!\neq0$ in $K$, then $c_{\mathsf{m},\mathsf{n}}\in K^\times$. The integer factors in the displayed product are viewed as scalars in $K$.
\end{theorem}

\begin{proof}
Write $\Pi=((j_1,i_1),\ldots,(j_d,i_d))$. For each $k$, choose $a_{i_kj_k}\in A$ satisfying $a_{i_kj_k}v_s=\delta_{j_k,s}v_{i_k}$ for $1\leq s\leq n$, and set
$$
U_{\Pi}=
\begin{cases}
1_{U(A^-)}, & \text{if }d=0,\\
a_{i_dj_d}\cdots a_{i_1j_1}, & \text{if }d>0.
\end{cases}
$$
By Lemma~\ref{lem:transport-plan-admissible}, $\mathsf{m}_{k-1}(v_{j_k})>0$ at each step. Theorem~\ref{thm:multiplicity-calculus} therefore implies $a_{i_kj_k} x_{\mathsf{m}_{k-1}}=\mathsf{m}_{k-1}(v_{j_k})x_{\mathsf{m}_k}$. Iterating this equality yields
$$
U_{\Pi}x_{\mathsf{m}}=\Bigl({\textstyle\compactprod_{k=1}^d\mathsf{m}_{k-1}(v_{j_k})}\Bigr)x_{\mathsf{n}}.
$$

For $1\leq s\leq n$, put $b_s=\mathsf{m}(v_s)-(\mathsf{m}\wedge\mathsf{n})(v_s)$. The index $s$ occurs $b_s$ times among $j_1,\ldots,j_d$; if $b_s>0$, it does not occur among $i_1,\ldots,i_d$. The factors in $\compactprod_{k=1}^d\mathsf{m}_{k-1}(v_{j_k})$ corresponding to these occurrences are therefore $\mathsf{m}(v_s),\mathsf{m}(v_s)-1,\ldots,\mathsf{m}(v_s)-b_s+1$. Their product is $(\mathsf{m}(v_s))_{b_s}$, with the empty product equal to $1$ when $b_s=0$. Hence $U_{\Pi}x_{\mathsf{m}}=c_{\mathsf{m},\mathsf{n}}x_{\mathsf{n}}$, with $c_{\mathsf{m},\mathsf{n}}$ independent of $\Pi$.

If $r!\neq0$ in $K$, every integer factor in a nonempty product $(\mathsf{m}(v_s))_{b_s}$ lies in $\{1,\ldots,r\}$ and is nonzero in $K$. Thus $c_{\mathsf{m},\mathsf{n}}\in K^\times$.
\end{proof}

\begin{theorem}
\label{thm:symmetric-finite-density}
Assume that $A$ acts densely on a left $A$-module $M$ with fixed $K$-basis $\Omega$, and let $r\geq1$ with $r!\neq0$ in $K$. If $F\subseteq\Omega$ is finite, put $W_F=\Sym^rM_F$ and
$\operatorname{Stab}_{U(A^-)}(W_F) =\{u\in U(A^-):uW_F\subseteq W_F\}$.
Then $\operatorname{Stab}_{U(A^-)}(W_F)$ is a subalgebra of $U(A^-)$, and the
restriction homomorphism
$$
\operatorname{res}_F:\operatorname{Stab}_{U(A^-)}(W_F)
\longrightarrow\End_K(W_F),
\quad\text{defined by}\quad u\longmapsto u|_{W_F},
$$
is surjective. Equivalently, every endomorphism of $W_F$ is the restriction of the
action of an element of $U(A^-)$ that stabilizes $W_F$.
\end{theorem}

\begin{proof}
The stabilizer is a subalgebra, and restriction is an algebra homomorphism. If $W_F=0$, the restriction homomorphism is surjective. Suppose that $W_F\neq0$.

Fix $\mathsf{m},\mathsf{n}\in\MConf_r(F)$, and choose $U_\Pi\in U(A^-)$ and $c_{\mathsf{m},\mathsf{n}}\in K^\times$ as in Theorem~\ref{thm:transport-multiconfigurations}, so that $U_\Pi x_{\mathsf{m}}=c_{\mathsf{m},\mathsf{n}}x_{\mathsf{n}}$. Put $E_{\mathsf{n},\mathsf{m}}=c_{\mathsf{m},\mathsf{n}}^{-1}P_{\mathsf{n}}U_\Pi P_{\mathsf{m}}$. By Theorem~\ref{thm:local-lagrange-projections}, we have
$$
E_{\mathsf{n},\mathsf{m}} x_{\mathsf{q}}=\delta_{\mathsf{m},\mathsf{q}}x_{\mathsf{n}}\quad\text{for all }\mathsf{q}\in\MConf_r(F).
$$
Thus $E_{\mathsf{n},\mathsf{m}}$ preserves $W_F$, and the restrictions $E_{\mathsf{n},\mathsf{m}}|_{W_F}$ are the matrix units relative to the basis $\{x_{\mathsf{q}}:\mathsf{q}\in\MConf_r(F)\}$. Since these operators span $\End_K(W_F)$, the homomorphism $\operatorname{res}_F$ is surjective.
\end{proof}

\begin{corollary}
\label{cor:symmetric-finite-interpolation}
Assume that $A$ acts densely on a left $A$-module $M$ with fixed $K$-basis $\Omega$, and let $r\geq1$ with $r!\neq0$ in $K$. If $x_1,\ldots,x_m\in\Sym^rM$ are linearly independent and
$y_1,\ldots,y_m\in\Sym^rM$ are arbitrary, then there exists $u\in U(A^-)$ such that
$ux_i=y_i$ for $1\leq i\leq m$.
\end{corollary}

\begin{proof}
Choose a finite $F\subseteq\Omega$ containing the supports of all $x_i$ and $y_i$, so these vectors lie in $W_F=\Sym^rM_F$. Since $x_1,\ldots,x_m$ are linearly independent, the assignments $x_i\mapsto y_i$ define a $K$-linear map from $\operatorname{span}_K\{x_1,\ldots,x_m\}$ to $W_F$. Extend this map to $T\in\End_K(W_F)$.

By Theorem~\ref{thm:symmetric-finite-density}, there is $u\in\operatorname{Stab}_{U(A^-)}(W_F)$ such that $u|_{W_F}=T$. Thus $ux_i=T(x_i)=y_i$ for $1\leq i\leq m$.
\end{proof}

\begin{theorem}
\label{thm:symmetric-density-with-separation}
Let $M$ and $N$ be left $A$-modules with fixed $K$-bases $\Omega$ and $\Psi$, respectively. Assume that $A$ acts densely on $M$ and $(M,\Omega)$ finitely separates from $(N,\Psi)$. Let
$r\geq1$ with $r!\neq0$ in $K$, let $s\geq0$, and let
$\mathcal F\subseteq\MConf_r(\Omega)$ and $\mathcal G\subseteq\MConf_s(\Psi)$ be
finite. For $\mathsf{n}\in\MConf_s(\Psi)$, write $y_{\mathsf{n}}=\compactprod_{\psi\in\supp(\mathsf{n})}\psi^{\mathsf{n}(\psi)}$, with $y_{\mathsf{0}}=1$ when $s=0$. Put
$$
C_{\mathcal F}=\operatorname{span}_K\{x_{\mathsf{m}}:\mathsf{m}\in\mathcal F\}
\quad\text{and}\quad
D_{\mathcal G}=\operatorname{span}_K\{y_{\mathsf{n}}:\mathsf{n}\in\mathcal G\}.
$$
For every $K$-linear map $\Phi:C_{\mathcal F}\to C_{\mathcal F}$, there is
$u_\Phi\in U(A^-)$ such that
$$
u_\Phi z=\Phi(z)
\quad\text{and}\quad
u_\Phi y=0,
$$
where $z\in C_{\mathcal F}$ and $y\in D_{\mathcal G}$.
\end{theorem}

\begin{proof}
Put $F=\supp(\mathcal F)=\{v_1,\ldots,v_n\}$ and $G=\supp(\mathcal G)$. Since $(M,\Omega)$ finitely separates from $(N,\Psi)$, for each $1\leq i\leq n$ there is an idempotent $P_i\in A$ such that $P_iv_k=\delta_{ik}v_i$ for $1\leq k\leq n$ and $P_iu=0$ for $u\in G$. The induced action therefore satisfies
$$
P_ix_{\mathsf{m}}=\mathsf{m}(v_i)x_{\mathsf{m}}
\quad\text{and}\quad
P_i|_{D_{\mathcal G}}=0,
$$
where $1\leq i\leq n$ and $\mathsf{m}\in\mathcal F$.

For $\mathsf{m}\in\mathcal F$, put $Q_{\mathsf{m}}=\compactprod_{i=1}^n L_{\mathsf{m}(v_i)}^{(r)}(P_i)$, with the factors taken in the order of the chosen listing of $F$. Although the $P_i$ need not commute in $U(A^-)$, their restrictions to $C_{\mathcal F}$ are diagonal and their restrictions to $D_{\mathcal G}$ are zero, so the restrictions commute. Consequently,
$$
Q_{\mathsf{m}}x_{\mathsf{q}}=\delta_{\mathsf{m},\mathsf{q}}x_{\mathsf{m}}
\quad\text{and}\quad
Q_{\mathsf{m}}|_{D_{\mathcal G}}=\Bigl({\textstyle\compactprod_{i=1}^n L_{\mathsf{m}(v_i)}^{(r)}(0)}\Bigr)\operatorname{id}_{D_{\mathcal G}},
$$
where $\mathsf{q}\in\mathcal F$.
Since $|\mathsf{m}|=r\geq1$, there is an index $i$ with $\mathsf{m}(v_i)>0$. Then $L_{\mathsf{m}(v_i)}^{(r)}(0)=0$, and hence $Q_{\mathsf{m}}|_{D_{\mathcal G}}=0$.

For $\mathsf{m},\mathsf{n}\in\mathcal F$, choose $U_\Pi\in U(A^-)$ and $c_{\mathsf{m},\mathsf{n}}\in K^\times$ as in Theorem~\ref{thm:transport-multiconfigurations}, so that $U_\Pi x_{\mathsf{m}}=c_{\mathsf{m},\mathsf{n}}x_{\mathsf{n}}$. Put $E_{\mathsf{n},\mathsf{m}}=c_{\mathsf{m},\mathsf{n}}^{-1}P_{\mathsf{n}}U_\Pi Q_{\mathsf{m}}$. Since $Q_{\mathsf{m}}x_{\mathsf{q}}=\delta_{\mathsf{m},\mathsf{q}}x_{\mathsf{m}}$, $P_{\mathsf{n}}x_{\mathsf{n}}=x_{\mathsf{n}}$, and $Q_{\mathsf{m}}|_{D_{\mathcal G}}=0$, we have
$$
E_{\mathsf{n},\mathsf{m}}x_{\mathsf{q}}=\delta_{\mathsf{m},\mathsf{q}}x_{\mathsf{n}}
\quad\text{and}\quad
E_{\mathsf{n},\mathsf{m}}|_{D_{\mathcal G}}=0,
$$
where $\mathsf{q}\in\mathcal F$.
Write $\Phi(x_{\mathsf{m}})=\sum_{\mathsf{n}\in\mathcal F}\phi_{\mathsf{n},\mathsf{m}}x_{\mathsf{n}}$ and set $u_\Phi=\sum_{\mathsf{m},\mathsf{n}\in\mathcal F}\phi_{\mathsf{n},\mathsf{m}}E_{\mathsf{n},\mathsf{m}}$.
Thus $u_\Phi|_{C_{\mathcal F}}=\Phi$ and $u_\Phi|_{D_{\mathcal G}}=0$.
\end{proof}

\begin{theorem}
\label{thm:symmetric-density-charge-separation}
Assume that $A$ acts densely on a left $A$-module $M$ with fixed $K$-basis $\Omega$. Let $r\geq1$ with $r!\neq0$ in $K$, let $s\geq0$, and assume $r-s\neq0$ in $K$. Let
$\mathcal F\subseteq\MConf_r(\Omega)$ and $\mathcal G\subseteq\MConf_s(\Omega)$ be
finite. Put
$$
C_{\mathcal F}=\operatorname{span}_K\{x_{\mathsf{m}}:\mathsf{m}\in\mathcal F\}
\quad\text{and}\quad
C_{\mathcal G}=\operatorname{span}_K\{x_{\mathsf{n}}:\mathsf{n}\in\mathcal G\}.
$$
For every $K$-linear map $\Phi:C_{\mathcal F}\to C_{\mathcal F}$, there exists
$u_\Phi\in U(A^-)$ such that
$$
u_\Phi z=\Phi(z)
\quad\text{and}\quad
u_\Phi y=0,
$$
where $z\in C_{\mathcal F}$ and $y\in C_{\mathcal G}$.
\end{theorem}

\begin{proof}
Write $F=\supp(\mathcal F)\cup\supp(\mathcal G)=\{v_1,\ldots,v_n\}$. Since $A$ acts densely on $M$, choose $h_i\in A$ satisfying $h_iv_k=\delta_{ik}v_i$ for $1\leq i,k\leq n$, and put $H_F=\sum_{i=1}^n h_i$. Since $H_F$ acts as
$rI$ on $C_{\mathcal F}$ and as $sI$ on $C_{\mathcal G}$,
$Q=(r-s)^{-1}(H_F-s1_{U(A^-)})$
acts identically on $C_{\mathcal F}$ and as zero on $C_{\mathcal G}$.

Put $W_F=\Sym^rM_F$ and extend $\Phi$ to an endomorphism
$T\in\End_K(W_F)$. By Theorem~\ref{thm:symmetric-finite-density}, choose
$v\in\operatorname{Stab}_{U(A^-)}(W_F)$ such that $v|_{W_F}=T$. Set $u_\Phi=vQ$. For $z\in C_{\mathcal F}$, we have $u_\Phi z=vQz=vz=Tz=\Phi(z)$, while for $y\in C_{\mathcal G}$, we have $u_\Phi y=vQy=0$.
\end{proof}

\section{Simplicity and \texorpdfstring{$\Hom_{A^-}(\Sym^rM,\Sym^sN)$}{Hom over A- between S\string^r M and S\string^s N}}

Using the dense actions and finite separation from Section~3, we prove that $\Sym^rM$ is a simple $A^-$-module with $\End_{A^-}(\Sym^rM)=K\cdot\operatorname{id}$ for each Chen module $M=V_{[p]}$ or $M=\mathbf N_w$ and every $r\geq1$ with $r!\neq0$ in $K$. We also determine $\Hom_{A^-}(\Sym^rM,\Sym^sN)$ for $M,N$ in these two families and $r,s\geq0$ with $r!\neq0$ and $s!\neq0$ in $K$, thereby classifying these symmetric powers of positive degree up to isomorphism.

\subsection{Simplicity and endomorphisms}

Let $A=L_K(E)$, and assume that $A$ acts densely on a left $A$-module $M$ with fixed $K$-basis $\Omega$.
For $r\geq1$, the symmetric $A^-$-action on $\Sym^rM$ defined in Theorem~\ref{thm:symmetric-powers-lie-modules} extends uniquely, by the universal property of $U(A^-)$, to a unital algebra homomorphism $\rho_r:U(A^-)\longrightarrow\End_K(\Sym^rM)$. We continue to write $\rho_r$ for this extension.

\begin{theorem}
\label{thm:symmetric-cyclicity-simplicity}
Assume $\Omega\neq\varnothing$, and let $r\geq1$ with $r!\neq0$ in $K$. Then the following assertions hold.
\begin{enumerate}
\item The algebra $U(A^-)$ acts densely on $\Sym^rM$. Equivalently, if $x_1,\ldots,x_m\in\Sym^rM$ are linearly independent and $y_1,\ldots,y_m\in\Sym^rM$ are arbitrary, then there is $u\in U(A^-)$ such that $ux_i=y_i$ for $1\leq i\leq m$.

\item For every $0\neq x\in\Sym^rM$, one has $U(A^-)x=\Sym^rM$. Hence $\Sym^rM$ is a simple $A^-$-module.

\item
$\End_{A^-}(\Sym^rM)=K\cdot\operatorname{id}_{\Sym^rM}$.

\item If $\Omega$ is finite, say $|\Omega|=n$, then $\rho_r$ is onto and
$$
U(A^-)/\Ann_{U(A^-)}(\Sym^rM)\cong
\End_K(\Sym^rM)\cong M_{\binom{n+r-1}{r}}(K).
$$
\end{enumerate}
\end{theorem}

\begin{proof}
Let $X\subseteq\Sym^rM$ be finite-dimensional and let $T:X\to\Sym^rM$ be $K$-linear. By Corollary~\ref{cor:symmetric-finite-interpolation}, there is $u\in U(A^-)$ whose action agrees with $T$ on a basis of $X$, and hence on $X$. Thus $\rho_r(U(A^-))$ is dense in the finite topology.

For (2), take $m=1$ in (1). For every $0\neq x\in\Sym^rM$ and every $y\in\Sym^rM$, there is $u\in U(A^-)$ with $ux=y$, so $U(A^-)x=\Sym^rM$. If $0\neq W\subseteq\Sym^rM$ is an $A^-$-submodule, then $W$ is stable under $U(A^-)$. Choosing $0\neq x\in W$ gives $\Sym^rM=U(A^-)x\subseteq W$, and hence $W=\Sym^rM$.

For (3), let $\Phi\in\End_{A^-}(\Sym^rM)$, so $\Phi$ commutes with $U(A^-)$. We first show that every nonzero vector is an eigenvector of $\Phi$. If $0\neq x\in\Sym^rM$ and $x,\Phi(x)$ were linearly independent, part (1) would give $u\in U(A^-)$ such that
$ux=0$ and $u\Phi(x)=x$.
Then
$x=u\Phi(x)=\Phi(ux)=0$,
a contradiction. Hence $\Phi(x)\in Kx$ for every $0\neq x$.

Write $\Phi(x)=\lambda_xx$ for $x\neq0$. If $\dim_K\Sym^rM=1$, any nonzero $x$ spans $\Sym^rM$, so $\Phi=\lambda_x\operatorname{id}_{\Sym^rM}$. Otherwise, choose linearly independent $x,y$. Then
$\lambda_{x+y}(x+y)=\Phi(x+y)=\lambda_xx+\lambda_yy$,
so $\lambda_x=\lambda_y=\lambda_{x+y}$. If $0\neq x,y$ are dependent, choose $z$ independent of $x$; then $\lambda_x=\lambda_z=\lambda_y$. Thus $\lambda_x$ is independent of $x$, and $\Phi$ is scalar.

Finally, suppose that $\Omega$ is finite, with $|\Omega|=n$. Then $\Sym^rM$ has a basis indexed by $\MConf_r(\Omega)$, and hence
$\dim_K\Sym^rM=|\MConf_r(\Omega)|=\binom{n+r-1}{r}$.
Enumerate this finite monomial basis as $b_1,\ldots,b_d$, where $d=\binom{n+r-1}{r}$. For every $T\in\End_K(\Sym^rM)$, part (1) supplies $u\in U(A^-)$ such that $ub_i=T(b_i)$ for $1\leq i\leq d$. Hence $\rho_r(u)=T$, so $\rho_r$ is surjective. Since $\ker\rho_r=\Ann_{U(A^-)}(\Sym^rM)$, it follows that
$$
U(A^-)/\Ann_{U(A^-)}(\Sym^rM)\cong\End_K(\Sym^rM).
$$
\end{proof}

For $M=V_{[p]}$ or $M=\mathbf N_w$, take $\Omega=[p]$ or $\Omega=\Omega_w$, respectively. Then $\Omega\neq\varnothing$, and Proposition~\ref{prop:chen-local-matrix} shows that $A$ acts densely on $M$. Thus, for every $r\geq1$ with $r!\neq0$ in $K$, Theorem~\ref{thm:symmetric-cyclicity-simplicity} implies that $\Sym^rM$ is simple and
$$
\End_{A^-}(\Sym^rM)=K\cdot\operatorname{id}_{\Sym^rM}.
$$

For every $r\geq1$ with $r!\neq0$ in $K$ and every field extension $L/K$, the module $\Sym_L^r(L\otimes_K M)$ is simple over $(L\otimes_K A)^-$ and $\End_{(L\otimes_K A)^-}(\Sym_L^r(L\otimes_K M))=L\cdot\operatorname{id}$.

\begin{corollary}
\label{cor:symmetric-absolute-schur}
Let $M$ be a nonzero left $A$-module with fixed $K$-basis $\Omega$, and assume that $A$ acts densely on $M$. Let $L/K$ be a field extension. Put $A_L=L\otimes_K A$ and $M_L=L\otimes_K M$. If $r\geq1$ and $r!\neq0$ in $K$, then $r!\neq0$ in $L$, and $\Sym_L^r(M_L)$ is a simple $(A_L)^-$-module with endomorphism algebra $\End_{(A_L)^-}(\Sym_L^r(M_L))=L\cdot\operatorname{id}$.
\end{corollary}

\begin{proof}
Since $K$ and $L$ have the same characteristic, $r!\neq0$ in $K$ if and only if $r!\neq0$ in $L$. By Definition~\ref{def:lpa}, the assignments $\lambda\otimes g\mapsto\lambda g$ and $g\mapsto1\otimes g$ extend to $L$-algebra homomorphisms $A_L\to L_L(E)$ and $L_L(E)\to A_L$, respectively, where $\lambda\in L$ and $g\in E^0\cup E^1\cup(E^1)^*$. Their composites fix the generators of the respective algebras, so these homomorphisms identify $A_L$ with $L_L(E)$. The set $\{1\otimes\omega:\omega\in\Omega\}$ is an $L$-basis of $M_L$; we identify $1\otimes\omega$ with $\omega$. For a finite set $F=\{v_1,\ldots,v_n\}\subseteq\Omega$, density of the action of $A$ on $M$ implies that, for every $1\leq i,j\leq n$, there is $a_{ij}\in A$ satisfying $a_{ij}v_k=\delta_{jk}v_i$ for $1\leq k\leq n$. Hence $(1\otimes a_{ij})(1\otimes v_k)=\delta_{jk}(1\otimes v_i)$ for $1\leq i,j,k\leq n$, so $A_L$ acts densely on $M_L$. By Theorem~\ref{thm:symmetric-cyclicity-simplicity} over $L$, we conclude that $\Sym_L^r(M_L)$ is simple and $\End_{(A_L)^-}(\Sym_L^r(M_L))=L\cdot\operatorname{id}$.
\end{proof}

For a left $A^-$-module $V$, recall that $V^{A^-}=\{v\in V:av=0\text{ for every }a\in A^-\}$ is its subspace of invariant vectors. We next determine $\Hom_{A^-}(K,\Sym^rM)$ and $\Hom_{A^-}(\Sym^rM,K)$, where $K$ is the trivial $A^-$-module.

\begin{proposition}
\label{prop:symmetric-no-invariants}
Let $M$ be a left $A^-$-module with nonempty basis $\Omega$, and assume that the image of $A^-$ is a dense set of $K$-linear transformations of $M$. Let $r\geq1$ with $r\neq0$ in $K$. Then
$(\Sym^rM)^{A^-}=0$.
Consequently,
$$
\Hom_{A^-}(K,\Sym^rM)=0
\qquad\text{and}\qquad
\Hom_{A^-}(\Sym^rM,K)=0,
$$
where $K$ is the trivial $A^-$-module.
\end{proposition}

\begin{proof}
Let $y\in(\Sym^rM)^{A^-}$, and choose a finite set $F=\{v_1,\ldots,v_n\}\subseteq\Omega$ such that $y\in\Sym^r(\operatorname{span}_K(F))$. Choose $h_i\in A^-$ satisfying $h_iv_k=\delta_{ik}v_i$ for $1\leq i,k\leq n$, and put $H_F=\sum_{i=1}^n h_i$. Since $H_Fv_k=v_k$ for $1\leq k\leq n$, Theorem~\ref{thm:symmetric-powers-lie-modules} implies $H_Fx_{\mathsf{m}}=rx_{\mathsf{m}}$ for every $\mathsf{m}\in\MConf_r(F)$, and hence $H_Fy=ry$. Since $y$ is invariant, $0=H_Fy=ry$. The hypothesis $r\neq0$ in $K$ therefore implies $y=0$.

Let $\Phi:K\to\Sym^rM$ be an $A^-$-homomorphism. Since $\Phi$ is $K$-linear, $\Phi(c)=c\Phi(1)$ for every $c\in K$. Since $A^-$ acts trivially on $K$, we have $a\cdot1=0$ and hence $a\Phi(1)=\Phi(a\cdot1)=0$ for every $a\in A^-$. Thus $\Phi(1)\in(\Sym^rM)^{A^-}=\{0\}$, so $\Phi(c)=0$ for every $c\in K$. Hence $\Phi=0$ and $\Hom_{A^-}(K,\Sym^rM)=0$.

Let $\psi:\Sym^rM\to K$ be an $A^-$-homomorphism. For $\mathsf{m}\in\MConf_r(\Omega)$, write $F=\supp(\mathsf{m})=\{v_1,\ldots,v_n\}$. Choose $h_i\in A^-$ satisfying $h_iv_k=\delta_{ik}v_i$ for $1\leq i,k\leq n$, and put $H_F=\sum_{i=1}^n h_i$. Then $H_Fx_{\mathsf{m}}=rx_{\mathsf{m}}$, while $H_F$ acts as zero on the trivial module $K$. Hence
$0=H_F\psi(x_{\mathsf{m}})=\psi(H_Fx_{\mathsf{m}})=r\psi(x_{\mathsf{m}})$.
Since $r\neq0$ in $K$, $\psi(x_{\mathsf{m}})=0$. The vectors $x_{\mathsf{m}}$ form a basis, so $\psi=0$.
\end{proof}

The same conclusions hold when $M=0$, since $\Sym^rM=0$ for $r\geq1$.

\subsection{\texorpdfstring{$\Hom_{A^-}(\Sym^rM,\Sym^sN)$}{Hom over A- between S\string^r M and S\string^s N}}

For a left $A^-$-module $M$ with basis $\Omega$ on which the image of $A^-$ is dense, every finite $F\subseteq\Omega$ admits elements $h_\omega\in A^-$ satisfying $h_\omega\eta=\delta_{\omega,\eta}\omega$ for $\omega,\eta\in F$. The element $H_F=\sum_{\omega\in F}h_\omega$ acts on $\Sym^d(\operatorname{span}_K(F))$ as multiplication by $d$. If $r,s\geq0$ and either $\operatorname{char}K=0$ or $\operatorname{char}K=\ell>\max\{r,s\}$, then $r!$ and $s!$ are nonzero in $K$, and $r-s\neq0$ in $K$ whenever $r\neq s$. For left $A$-modules $M,N$ with respective bases $\Omega,\Psi$, the vanishing result for $\Hom_{A^-}(\Sym^rM,\Sym^sN)$ below uses density on $M$ and finite separation of $(M,\Omega)$ from $(N,\Psi)$.

\begin{theorem}
\label{thm:symmetric-separated-hom}
Let $M$ and $N$ be left $A$-modules with fixed $K$-bases $\Omega$ and $\Psi$, respectively. Assume that
$A$ acts densely on $M$ and $(M,\Omega)$ finitely separates from
$(N,\Psi)$. Let $r\geq1$ with $r!\neq0$ in $K$, and let $s\geq0$. Then
$\Hom_{A^-}(\Sym^rM,\Sym^sN)=0$.
\end{theorem}

\begin{proof}
Let $\Phi:\Sym^rM\to\Sym^sN$ be an $A^-$-homomorphism. Fix $\mathsf{m}\in\MConf_r(\Omega)$, and write
$\Phi(x_{\mathsf{m}})=\sum_{\mathsf{n}\in\mathcal G}c_{\mathsf{n}}y_{\mathsf{n}}$,
where $\mathcal G\subseteq\MConf_s(\Psi)$ is finite and $y_{\mathsf{n}}$ is the corresponding basis vector of $\Sym^sN$. By Theorem~\ref{thm:symmetric-density-with-separation}, applied to the identity map on $Kx_{\mathsf{m}}$, there is $u\in U(A^-)$ such that
$ux_{\mathsf{m}}=x_{\mathsf{m}}$ and $u y_{\mathsf{n}}=0$, where $\mathsf{n}\in\mathcal G$.
Since $\Phi$ is $U(A^-)$-linear,
$\Phi(x_{\mathsf{m}})=\Phi(ux_{\mathsf{m}})=u\Phi(x_{\mathsf{m}})=0$.
Since $\Phi$ vanishes on the monomial basis of $\Sym^rM$, it is zero.
\end{proof}

\begin{theorem}
\label{thm:symmetric-different-degrees-hom}
Let $M$ be a left $A^-$-module with basis $\Omega$, and assume that the image of $A^-$ is a dense set of $K$-linear transformations of $M$. Let $r,s\geq1$ and assume
$r-s\neq0$ in $K$. Then
$\Hom_{A^-}(\Sym^rM,\Sym^sM)=0$.
\end{theorem}

\begin{proof}
Let $\Phi:\Sym^rM\to\Sym^sM$ be an $A^-$-homomorphism. Fix
$\mathsf{m}\in\MConf_r(\Omega)$, and write
$$
\Phi(x_{\mathsf{m}})=\sum_{\mathsf{n}\in\mathcal G}c_{\mathsf{n}}x_{\mathsf{n}},
\quad\text{where }\mathcal G\subseteq\MConf_s(\Omega)\text{ is finite}.
$$
Write $F=\supp(\mathsf{m})\cup\supp(\mathcal G)=\{v_1,\ldots,v_n\}$. Choose $h_i\in A^-$ satisfying $h_iv_k=\delta_{ik}v_i$ for $1\leq i,k\leq n$, and set $H_F=\sum_{i=1}^n h_i$. Then
$$
H_Fx_{\mathsf{m}}=rx_{\mathsf{m}}
\quad\text{and}\quad
H_Fx_{\mathsf{n}}=sx_{\mathsf{n}},
$$
where $\mathsf{n}\in\mathcal G$.
Hence
$$
s\Phi(x_{\mathsf{m}})=H_F\Phi(x_{\mathsf{m}})
=\Phi(H_Fx_{\mathsf{m}})=r\Phi(x_{\mathsf{m}}).
$$
Since $r-s\neq0$ in $K$, $\Phi(x_{\mathsf{m}})=0$. This holds for every $\mathsf{m}\in\MConf_r(\Omega)$, so $\Phi=0$.
\end{proof}

Combining the preceding vanishing results with $\End_{A^-}(\Sym^rM)=K\cdot\operatorname{id}$, we obtain the following description of $\Hom_{A^-}(\Sym^rM,\Sym^sN)$ for Chen modules $M,N$.

\begin{theorem}
\label{thm:symmetric-hom-classification}
Let $M$ and $N$ be Chen modules of the form $V_{[p]}$ or $\mathbf N_w$. Let $r,s\geq0$, and assume $\operatorname{char}K=0$ or $\operatorname{char}K=\ell>\max\{r,s\}$.
Then
$$
\Hom_{A^-}(\Sym^rM,\Sym^sN)
\cong
\begin{cases}
K, & \text{if }r=s=0,\\
K, & \text{if }r=s\geq1\text{ and }M\cong N,\\
0, & \text{otherwise.}
\end{cases}
$$
In the second case, choose an $A$-module isomorphism $f:M\to N$. Then $\Hom_{A^-}(\Sym^rM,\Sym^rN)=K\cdot\Sym^r(f)$, where $\Sym^r(f)$ is defined by $\Sym^r(f)(m_1\cdots m_r)=f(m_1)\cdots f(m_r)$ for $m_1,\ldots,m_r\in M$.
\end{theorem}

\begin{proof}
If $r=s=0$, both modules are the trivial module $K$, so $\Hom_{A^-}(K,K)=K\cdot\operatorname{id}_K$.

If exactly one of $r,s$ is zero, the positive degree is nonzero in $K$ because $\operatorname{char}K=0$ or $\operatorname{char}K=\ell>\max\{r,s\}$. Hence $\Hom_{A^-}(\Sym^rM,\Sym^sN)=0$ by Proposition~\ref{prop:symmetric-no-invariants}.

Suppose that $r,s\geq1$. First assume that $M\not\cong N$. By Theorem~\ref{thm:chen-path-type-modules} and Schur's lemma, $M\oplus N$ is semisimple and $\End_A(M\oplus N)\cong K\times K$. Every such endomorphism has the form $(m,n)\mapsto(\lambda m,\mu n)$, where $\lambda,\mu\in K$. Thus the projection $\pi:M\oplus N\to M\oplus N$, defined by $\pi(m,n)=(m,0)$, commutes with every $A$-module endomorphism of $M\oplus N$.

Let $\Phi:\Sym^rM\to\Sym^sN$ be an $A^-$-homomorphism, and fix $z\in\Sym^rM$. Choose finite subsets $F\subseteq M$ and $G\subseteq N$ such that $z\in\Sym^r(\operatorname{span}_K(F))$ and $\Phi(z)\in\Sym^s(\operatorname{span}_K(G))$. Applying \cite[Theorem~11.16, pp.~179--180]{Lam2001} to $M\oplus N$ and $\pi$, together with the unitization argument in Proposition~\ref{prop:chen-local-matrix}, we obtain $a\in A$ such that $av=v$ for every $v\in F$ and $au=0$ for every $u\in G$. The induced action satisfies $az=rz$ and $a\Phi(z)=0$. Hence $r\Phi(z)=\Phi(az)=a\Phi(z)=0$. Since $r\neq0$ in $K$, we have $\Phi(z)=0$. Thus $\Hom_{A^-}(\Sym^rM,\Sym^sN)=0$.

Now suppose that $M\cong N$, and choose an $A$-module isomorphism $f:M\to N$. The map $f$ extends to a graded algebra homomorphism $T(M)\to T(N)$ sending $m\otimes n-n\otimes m$ to $f(m)\otimes f(n)-f(n)\otimes f(m)$ for $m,n\in M$. It therefore induces, in each degree $j\geq1$, a map $\Sym^j(f):\Sym^jM\to\Sym^jN$, defined by $\Sym^j(f)(m_1\cdots m_j)=f(m_1)\cdots f(m_j)$ for $m_1,\ldots,m_j\in M$. Since $f(am)=af(m)$ for $a\in A$ and $m\in M$, Theorem~\ref{thm:symmetric-powers-lie-modules} implies $\Sym^j(f)(az)=a\Sym^j(f)(z)$ for $a\in A^-$ and $z\in\Sym^jM$. Its inverse is $\Sym^j(f^{-1})$, so $\Sym^j(f)$ is an $A^-$-module isomorphism.

Let $\Phi:\Sym^rM\to\Sym^sN$ be an $A^-$-homomorphism. Then $(\Sym^s(f))^{-1}\circ\Phi\in\Hom_{A^-}(\Sym^rM,\Sym^sM)$. If $r\neq s$, then $r-s\neq0$ in $K$, since $\operatorname{char}K=0$ or $\operatorname{char}K=\ell>\max\{r,s\}$. By Theorem~\ref{thm:symmetric-different-degrees-hom}, $(\Sym^s(f))^{-1}\circ\Phi=0$, so $\Phi=0$. If $r=s$, Theorem~\ref{thm:symmetric-cyclicity-simplicity} implies $(\Sym^r(f))^{-1}\circ\Phi=\lambda\operatorname{id}_{\Sym^rM}$ for some $\lambda\in K$. Thus $\Phi=\lambda\Sym^r(f)$, and every such scalar multiple is an $A^-$-homomorphism. Therefore $\Hom_{A^-}(\Sym^rM,\Sym^rN)=K\cdot\Sym^r(f)$.
\end{proof}

For the underlying Chen modules, $M\cong N$ means an isomorphism of left $A$-modules.

Let $r,s\geq1$, and let $M,N$ belong to these two families. If $\operatorname{char}K=0$ or $\operatorname{char}K=\ell>\max\{r,s\}$, then
$$
\Sym^rM\cong\Sym^sN
\quad\Longleftrightarrow\quad
r=s\text{ and }M\cong N.
$$
Indeed, any $A^-$-module isomorphism $\Phi:\Sym^rM\to\Sym^sN$ is nonzero, so $r=s$ and $M\cong N$ by Theorem~\ref{thm:symmetric-hom-classification}. Conversely, if $r=s$ and $f:M\to N$ is an $A$-module isomorphism, then $\Sym^r(f):\Sym^rM\to\Sym^rN$ is an $A^-$-module isomorphism.

Let $t\geq1$, and let $M_1,\ldots,M_t$ be Chen modules of the form $V_{[p]}$ or $\mathbf N_w$. For $1\leq i\leq t$, let $r_i,m_i\geq1$. Assume that $r_i\neq r_j$ or $M_i\not\cong M_j$ whenever $i\neq j$, and that $\operatorname{char}K=0$ or $\operatorname{char}K=\ell>\max_{1\leq i\leq t}r_i$. Put
$$
X=\bigoplus_{i=1}^t(\Sym^{r_i}M_i)^{\oplus m_i}.
$$
By Theorem~\ref{thm:symmetric-hom-classification}, $\Hom_{A^-}(\Sym^{r_i}M_i,\Sym^{r_j}M_j)=0$ for $i\neq j$, and $\End_{A^-}(\Sym^{r_i}M_i)=K\cdot\operatorname{id}$ for every $i$. Relative to the displayed direct-sum decomposition, every $A^-$-endomorphism of $X$ is block diagonal with its $i$th block in $M_{m_i}(K)$, and every such block diagonal matrix defines an endomorphism. Hence
$$
\End_{A^-}(X)\cong\compactprod_{i=1}^t M_{m_i}(K).
$$

\begin{remark}
For the elements $H_F$ in the proof of Theorem~\ref{thm:symmetric-different-degrees-hom}, one has $H_Fz=dz$ for $z\in\Sym^d(\operatorname{span}_K(F))$. In characteristic $\ell>0$, the scalars $r$ and $s$ are equal in $K$ when $r\equiv s\pmod{\ell}$. For $r\geq1$, Theorem~\ref{thm:symmetric-finite-density} assumes $r!\neq0$ in $K$, equivalently $r<\ell$. If $M\neq0$, $r\geq0$, $q\geq1$, and $0\neq f\in\Fr_q(M)$, the map $\mu_f:\Sym^rM\to\Sym^{r+q\ell}M$, defined by $\mu_f(z)=fz$, is a nonzero $A^-$-homomorphism by Corollary~\ref{cor:frobenius-degree-shifting}. Here $\Fr_q(M)$ is defined in Section~5.
\end{remark}

\section{Frobenius structure in prime characteristic}

Throughout this section, let $A=L_K(E)$ and assume $\operatorname{char}K=\ell>0$. For $M=V_{[p]}$ or $M=\mathbf N_w$, Section~4 proves simplicity of $\Sym^rM$ for $1\leq r<\ell$. We determine $(\Sym M)^{A^-}$, construct injective $A^-$-homomorphisms $\Sym^rM\to\Sym^{r+q\ell}M$ for $r\geq0$ and $q\geq1$, and describe the successive quotients of the Frobenius filtration. These constructions use the identity $D(z^\ell)=\ell z^{\ell-1}D(z)=0$ for every derivation $D$ of the commutative algebra $\Sym M$ and every $z\in\Sym M$. Hence every induced Lie action annihilates the $\ell$th powers, and multiplication by them commutes with that action. If $\dim_KM=\infty$ and $r\geq\ell$, Corollary~\ref{cor:frobenius-not-simple} implies $0\neq\mathcal W_1^r(M)\subsetneq\Sym^rM$. Thus, for these infinite-dimensional Chen modules and $r\geq1$, $\Sym^rM$ is simple exactly when $r<\ell$.

\subsection{Frobenius invariants and homomorphisms between symmetric powers}

Let $M$ be a $K$-vector space. For $q\geq0$, put
$$
\Fr_q(M)=\operatorname{span}_K\{z^\ell:z\in\Sym^qM\}\subseteq \Sym^{q\ell}M
\quad\text{and}\quad
\Fr(M)=\bigoplus_{q\geq0}\Fr_q(M).
$$
Thus $\Fr_0(M)=K$.

\begin{theorem}
\label{thm:frobenius-subalgebra}
Let $M$ have basis $\Omega$. Then the following assertions hold.
\begin{enumerate}
\item For every $q\geq0$,
$\Fr_q(M)=\operatorname{span}_K\{x_{\ell\mathsf{m}}:\mathsf{m}\in\MConf_q(\Omega)\}$.

\item $\Fr(M)$ is the graded subalgebra of $\Sym M$ generated by the elements
$\omega^\ell$, $\omega\in\Omega$.

\item If a Lie algebra $\mathfrak g$ acts on $M$, then its induced action on $\Sym M$ satisfies $xf=0$ for every $x\in\mathfrak g$ and $f\in\Fr(M)$.

\item The algebra $\Sym M$ is a free $\Fr(M)$-module with basis
$\{x_{\mathsf{a}}:\mathsf{a}\in\mathcal R^{(\ell)}(\Omega)\}$.
Equivalently,
$\Sym M=\bigoplus_{\mathsf{a}\in\mathcal R^{(\ell)}(\Omega)}\Fr(M)x_{\mathsf{a}}$.
\end{enumerate}
\end{theorem}

\begin{proof}
By Theorem~\ref{thm:frobenius-decomposition-multiconfigurations}(3), the definition of $\Fr_q(M)$ by $\ell$th powers agrees with its description in (1), and $\Fr(M)$ is generated by the elements $\omega^\ell$ with $\omega\in\Omega$. Thus (1) and (2) hold. Assertion (4) is Theorem~\ref{thm:frobenius-decomposition-multiconfigurations}(4).

For (3), fix $x\in\mathfrak g$ and let $D_x$ be its induced derivation on $\Sym M$. For every $z\in\Sym M$, the Leibniz rule yields
$$
D_x(z^\ell)=\sum_{j=0}^{\ell-1}z^jD_x(z)z^{\ell-1-j}
=\ell z^{\ell-1}D_x(z)=0,
$$
since $\Sym M$ is commutative and $\ell=0$ in $K$. Every $f\in\Fr(M)$ is a finite $K$-linear combination of $\ell$th powers of homogeneous elements of $\Sym M$. By $K$-linearity, $D_x(f)=0$. Since $x$ and $f$ were arbitrary, $\mathfrak g$ annihilates $\Fr(M)$.
\end{proof}

\begin{theorem}
\label{thm:frobenius-invariants}
Let $M$ be a left $A^-$-module with basis $\Omega$, and assume that the image of $A^-$ is a dense set of $K$-linear transformations of $M$. Then $(\Sym M)^{A^-}=\Fr(M)$.
Equivalently, for every $r\geq0$,
$$
(\Sym^rM)^{A^-}=
\begin{cases}
\Fr_q(M), & \text{if }r=q\ell,\\
0, & \text{if }\ell\nmid r.
\end{cases}
$$
\end{theorem}

\begin{proof}
By Theorem~\ref{thm:frobenius-subalgebra}(3), every element of $\Fr(M)$ is invariant. Hence $\Fr(M)\subseteq(\Sym M)^{A^-}$.

For the reverse inclusion, let $y\in(\Sym M)^{A^-}$ and write $y=\sum_{r\in D}y_r$, where $D\subseteq\mathbb Z_{\geq0}$ is finite and $y_r\in\Sym^rM$. For every $a\in A^-$, the action preserves degree, so
$$
0=ay=\sum_{r\in D}ay_r,
\quad\text{with }ay_r\in\Sym^rM.
$$
Since the homogeneous decomposition is a direct sum, $ay_r=0$ for every $r\in D$. Thus it suffices to determine the invariants in each degree. In degree $0$, the action on $\Sym^0M=K$ is zero, so $(\Sym^0M)^{A^-}=K=\Fr_0(M)$.

Let $r\geq1$ and suppose that $0\neq y\in(\Sym^rM)^{A^-}$. Using its monomial expansion, write $y=\sum_{\mathsf{m}\in\mathcal F}c_{\mathsf{m}}x_{\mathsf{m}}$, where $\mathcal F\subseteq\MConf_r(\Omega)$ is finite and every $c_{\mathsf{m}}$ is nonzero. Put $F=\supp(\mathcal F)=\{v_1,\ldots,v_n\}$. Since $r\geq1$ and $y\neq0$, the set $F$ is nonempty. By density of the image of $A^-$, for each $1\leq i\leq n$ there is $h_i\in A^-$ such that $h_iv_k=\delta_{ik}v_i$ for $1\leq k\leq n$. For $\mathsf{m}\in\mathcal F$, Theorem~\ref{thm:symmetric-powers-lie-modules} implies
$$
h_ix_{\mathsf{m}}=\sum_{k=1}^n\mathsf{m}(v_k)\delta_{ik}x_{\mathsf{m}}
=\mathsf{m}(v_i)x_{\mathsf{m}}.
$$
Since $y$ is invariant, we obtain $0=h_iy=\sum_{\mathsf{m}\in\mathcal F}c_{\mathsf{m}}\mathsf{m}(v_i)x_{\mathsf{m}}$,
where $1\leq i\leq n$. The monomials in this sum are linearly independent, so $c_{\mathsf{m}}\mathsf{m}(v_i)=0$ for every $\mathsf{m}\in\mathcal F$ and every $i$. Since $c_{\mathsf{m}}\neq0$ and $\operatorname{char}K=\ell$, we have $\ell\mid\mathsf{m}(v_i)$. Outside $F$, all multiplicities are zero. Hence every $\mathsf{m}\in\mathcal F$ has the form $\mathsf{m}=\ell\mathsf{q}$ for a finite multiset $\mathsf{q}$, and $r=|\mathsf{m}|=\ell|\mathsf{q}|$.

If $\ell\nmid r$, this contradicts the existence of $y\neq0$, so $(\Sym^rM)^{A^-}=0$. If $r=q\ell$, then every monomial in $y$ belongs to $\Fr_q(M)$ by Theorem~\ref{thm:frobenius-subalgebra}(1), and hence $y\in\Fr_q(M)$. Together with the first inclusion, this proves $(\Sym^{q\ell}M)^{A^-}=\Fr_q(M)$. Summing the homogeneous invariant spaces we obtain that $(\Sym M)^{A^-}=\Fr(M)$.
\end{proof}

\begin{theorem}
\label{thm:frobenius-multiplication-maps}
Let $M$ be a left $A^-$-module with basis $\Omega$. Then multiplication induces an
injective algebra homomorphism
$$
\Fr(M)\longrightarrow \End_{A^-}(\Sym M),
\quad\text{defined by}\quad
f\longmapsto\mu_f,
$$
where $\mu_f(z)=fz$. If $f\in\Fr_q(M)$, then
$\mu_f:\Sym^rM\longrightarrow\Sym^{r+q\ell}M$
for every $r\geq0$. If $f\neq0$, then each map
$\mu_f:\Sym^rM\to\Sym^{r+q\ell}M$ is injective.
\end{theorem}

\begin{proof}
Let $f\in\Fr(M)$. Multiplication by $f$ is $K$-linear. For every $a\in A^-$ and $z\in\Sym M$, Theorem~\ref{thm:frobenius-subalgebra}(3) implies $af=0$, and the derivation rule gives
$$
a\mu_f(z)=a(fz)=(af)z+f(az)=f(az)=\mu_f(az).
$$
Thus $\mu_f\in\End_{A^-}(\Sym M)$. For $f,g\in\Fr(M)$ and $c\in K$, multiplication satisfies $\mu_{cf+g}=c\mu_f+\mu_g$, $\mu_f\mu_g=\mu_{fg}$, and $\mu_1=\operatorname{id}_{\Sym M}$. Hence $f\mapsto\mu_f$ is a $K$-algebra homomorphism. If $\mu_f=0$, then $f=\mu_f(1)=0$, so this homomorphism is injective.

For $f\in\Fr_q(M)$ and $r\geq0$, multiplication by $f$ restricts to the map $\mu_f|_{\Sym^rM}:\Sym^rM\to\Sym^{r+q\ell}M$, defined by $z\mapsto fz$.

To prove that $\ker(\mu_f|_{\Sym^rM})=0$ when $f\neq0$, let $0\neq z\in\Sym^rM$ and put $S=\supp_\Omega(f)\cup\supp_\Omega(z)$. By Theorem~\ref{thm:multiconfiguration-basis}, the algebra $\Sym(\operatorname{span}_K(S))$ embeds in $\Sym M$ and is a polynomial algebra over $K$. Both $f$ and $z$ belong to this algebra and are nonzero in it. Since a polynomial algebra over a field is a domain, $fz\neq0$. Thus the restriction of $\mu_f$ has zero kernel.
\end{proof}

\begin{corollary}
\label{cor:frobenius-degree-shifting}
Let $M$ be a left $A^-$-module with basis $\Omega$, and let $q,r\geq0$ such that $\Sym^rM\neq0$. Multiplication induces an injection
$$
\Fr_q(M)\hookrightarrow
\Hom_{A^-}(\Sym^rM,\Sym^{r+q\ell}M).
$$
If $M\neq0$ and $q\geq1$, then $\Hom_{A^-}(\Sym^rM,\Sym^{r+q\ell}M)\neq0$.
\end{corollary}

\begin{proof}
For $f\in\Fr_q(M)$, Theorem~\ref{thm:frobenius-multiplication-maps} implies that $\mu_f|_{\Sym^rM}$ belongs to $\Hom_{A^-}(\Sym^rM,\Sym^{r+q\ell}M)$. Thus the map in the statement is defined by $f\mapsto\mu_f|_{\Sym^rM}$. For $f,g\in\Fr_q(M)$ and $c\in K$, its value at $cf+g$ is $c\mu_f|_{\Sym^rM}+\mu_g|_{\Sym^rM}$, so it is $K$-linear.

Choose $0\neq z\in\Sym^rM$. If $f$ lies in the kernel, then $fz=0$. Were $f\neq0$, Theorem~\ref{thm:frobenius-multiplication-maps} would imply $fz\neq0$. Therefore $f=0$, and the map is injective.

If $M\neq0$ and $q\geq1$, choose $\omega\in\Omega$. Then $\omega^{q\ell}=(\omega^q)^\ell$ is a nonzero element of $\Fr_q(M)$. Multiplication by it sends $\omega^r$ to $\omega^{r+q\ell}\neq0$, where $\omega^0=1$. Hence $\Hom_{A^-}(\Sym^rM,\Sym^{r+q\ell}M)\neq0$.
\end{proof}

\begin{proposition}
\label{prop:invariant-multipliers}
Let $M$ be a left $A^-$-module with basis $\Omega$. Let $d,r\geq0$ and assume
$\Sym^rM\neq0$. For $f\in\Sym^dM$, multiplication by $f$ defines an
$A^-$-homomorphism
$\Sym^rM\longrightarrow\Sym^{r+d}M$
if and only if $f\in(\Sym^dM)^{A^-}$. If, in addition, the image of $A^-$ is a dense set of $K$-linear transformations of $M$, then, for $d>0$, multiplication by $f$ is a nonzero $A^-$-homomorphism precisely when $d=q\ell$ for some $q\geq1$ and $0\neq f\in\Fr_q(M)$.
\end{proposition}

\begin{proof}
Suppose first that $f\in(\Sym^dM)^{A^-}$. Multiplication by $f$ is a $K$-linear map from $\Sym^rM$ to $\Sym^{r+d}M$. For every $a\in A^-$ and $z\in\Sym^rM$, we have $af=0$ and
$$
a(fz)=(af)z+f(az)=f(az).
$$
Thus multiplication by $f$ is $A^-$-linear.

Conversely, suppose that multiplication by $f$ is $A^-$-linear. Choose $0\neq z\in\Sym^rM$. For every $a\in A^-$, $A^-$-linearity and the Leibniz rule imply
$$
0=a(fz)-f(az)=(af)z.
$$
Fix $a\in A^-$ and put $S=\supp_\Omega(af)\cup\supp_\Omega(z)$. This set is finite. By Theorem~\ref{thm:multiconfiguration-basis}, both $af$ and $z$ lie in the polynomial subalgebra $\Sym(\operatorname{span}_K(S))$ of $\Sym M$. Since that algebra is a domain and $z\neq0$, the equality $(af)z=0$ implies $af=0$. As $a$ was arbitrary, $f\in(\Sym^dM)^{A^-}$. This proves the equivalence.

Now assume that the image of $A^-$ is dense and that $d>0$. If multiplication by $f$ is a nonzero $A^-$-homomorphism, then $f\neq0$ and the equivalence just proved shows that $f$ is invariant. By Theorem~\ref{thm:frobenius-invariants}, this is possible only when $d=q\ell$ for some $q\geq1$, in which case $f\in\Fr_q(M)$. Conversely, if $d=q\ell$ and $0\neq f\in\Fr_q(M)$, then Theorem~\ref{thm:frobenius-multiplication-maps} shows that multiplication by $f$ is an injective $A^-$-homomorphism on $\Sym^rM$. Since $\Sym^rM\neq0$, the injective map $\mu_f:\Sym^rM\to\Sym^{r+q\ell}M$ is nonzero.
\end{proof}

\begin{theorem}
\label{thm:residue-obstruction-hom}
Let $M$ be a left $A^-$-module with basis $\Omega$, and assume that the image of $A^-$ is a dense set of $K$-linear transformations of $M$. Let $r,s\geq0$. If
$r-s\neq0$ in $K$, equivalently $r\not\equiv s\pmod{\ell}$, then
$\Hom_{A^-}(\Sym^rM,\Sym^sM)=0$.
If $M\neq0$ and $q\geq1$, then Corollary~\ref{cor:frobenius-degree-shifting} implies
$$
\Hom_{A^-}(\Sym^rM,\Sym^{r+q\ell}M)\neq0
\quad\text{for every }r\geq0.
$$
\end{theorem}

\begin{proof}
Since $r-s\neq0$ in $K$, the case $r=s=0$ is excluded. If $M=0$, then $\Sym^dM=0$ for every $d>0$. At least one of $\Sym^rM$ and $\Sym^sM$ is therefore zero, so $\Hom_{A^-}(\Sym^rM,\Sym^sM)=0$.

Assume that $M\neq0$. If $r,s\geq1$, then the image of $A^-$ in $\End_K(M)$ is dense and $r-s\neq0$ in $K$, so $\Hom_{A^-}(\Sym^rM,\Sym^sM)=0$ by Theorem~\ref{thm:symmetric-different-degrees-hom}. If $r=0$, then $s\neq0$ in $K$, and Proposition~\ref{prop:symmetric-no-invariants} implies $\Hom_{A^-}(K,\Sym^sM)=0$. If $s=0$, then $r\neq0$ in $K$, and the same proposition implies $\Hom_{A^-}(\Sym^rM,K)=0$. Since $\Sym^0M=K$ with trivial $A^-$-action, these cases prove the required vanishing for all $r,s\geq0$.

For the final assertion, let $M\neq0$ and $q\geq1$, and choose $\omega\in\Omega$. The monomial $\omega^{q\ell}=(\omega^q)^\ell$ is a nonzero element of $\Fr_q(M)$. By Corollary~\ref{cor:frobenius-degree-shifting}, multiplication by $\omega^{q\ell}$ is a nonzero $A^-$-homomorphism $\Sym^rM\to\Sym^{r+q\ell}M$. Thus $\Hom_{A^-}(\Sym^rM,\Sym^{r+q\ell}M)\neq0$.
\end{proof}

For $0\leq a<\ell$, put $\SymFock^{(a)}(M)=\bigoplus_{q\geq0}\Sym^{a+q\ell}M$, the direct sum of the homogeneous components whose degrees are congruent to $a$ modulo $\ell$.

\begin{corollary}
\label{cor:residue-decomposition}
Let $M$ be a left $A^-$-module with basis $\Omega$. The decomposition
$$
\Sym M=\bigoplus_{a=0}^{\ell-1}\SymFock^{(a)}(M)
$$
is a decomposition by $A^-$-submodules. Each $\SymFock^{(a)}(M)$ is a module over the
Frobenius subalgebra $\Fr(M)$ by multiplication. If, in addition, the image of $A^-$ is a dense set of $K$-linear transformations of $M$ and $a\neq b$, then
$\Hom_{A^-}\big(\SymFock^{(a)}(M),\SymFock^{(b)}(M)\big)=0$.
\end{corollary}

\begin{proof}
Every integer $r\geq0$ has a unique expression $r=a+k\ell$, with $0\leq a<\ell$ and $k\geq0$. Grouping the homogeneous components of $\Sym M$ by this expression yields the stated direct sum. For $x\in A^-$ and $z\in\Sym^rM$, the symmetric action satisfies $xz\in\Sym^rM$. Hence $\SymFock^{(a)}(M)$ is an $A^-$-submodule for $0\leq a<\ell$.

Let $0\leq a<\ell$, $f\in\Fr_q(M)$, and $z\in\Sym^{a+k\ell}M$, where $q,k\geq0$. Since $f$ has degree $q\ell$, we have $fz\in\Sym^{a+(k+q)\ell}M\subseteq\SymFock^{(a)}(M)$. Every element of $\Fr(M)$ and every element of $\SymFock^{(a)}(M)$ is a finite sum of homogeneous elements. Thus multiplication preserves $\SymFock^{(a)}(M)$ and makes it an $\Fr(M)$-module. By Theorem~\ref{thm:frobenius-multiplication-maps}, this multiplication commutes with the $A^-$-action.

Now assume that the image of $A^-$ is a dense set of $K$-linear transformations of $M$, and let $\Phi:\SymFock^{(a)}(M)\to\SymFock^{(b)}(M)$ be an $A^-$-homomorphism with $a\neq b$. For $s\geq0$ with $s\equiv b\pmod{\ell}$, let $\pi_s:\SymFock^{(b)}(M)\to\Sym^sM$ be the projection onto the degree-$s$ component. Since the action preserves degree, $\pi_s$ is $A^-$-linear. If $r\geq0$ and $r\equiv a\pmod{\ell}$, then $r-s\equiv a-b\not\equiv0\pmod{\ell}$, so Theorem~\ref{thm:residue-obstruction-hom} implies $\pi_s\circ\Phi|_{\Sym^rM}=0$. For $z\in\Sym^rM$, all homogeneous components of $\Phi(z)$ therefore vanish. Indeed,
$$
\Phi(z)=\sum_{k\geq0}\pi_{b+k\ell}\bigl(\Phi(z)\bigr)=0,
$$
where only finitely many summands are nonzero. Since every vector in $\SymFock^{(a)}(M)$ is a finite sum of homogeneous vectors, $\Phi=0$. Hence $\Hom_{A^-}\big(\SymFock^{(a)}(M),\SymFock^{(b)}(M)\big)=0$.
\end{proof}

\subsection{Frobenius filtration}

For $r,t\geq0$, define
$$
\mathcal W_t^r(M)=
\operatorname{span}_K\{x_{\mathsf{m}}:\mathsf{m}\in\MConf_r(\Omega),\ b_\ell(\mathsf{m})\geq t\}.
$$
We put $\mathcal W_t^r(M)=0$ for $t>\lfloor r/\ell\rfloor$, so $\mathcal W_0^r(M)=\Sym^rM$. Also put
$$
\overline{\Sym}_{\ell}^{\,d}(M)=\Sym^dM/\mathcal W_1^d(M).
$$

\begin{theorem}
\label{thm:frobenius-filtration}
Let $M$ be a vector space with basis $\Omega$. Then, for every $r\geq0$, the spaces
$\mathcal W_t^r(M)$ form a finite decreasing filtration
$$
\Sym^rM=\mathcal W_0^r(M)\supseteq \mathcal W_1^r(M)\supseteq\cdots\supseteq
\mathcal W_{\lfloor r/\ell\rfloor}^r(M)\supseteq0.
$$
For $0\leq t\leq\lfloor r/\ell\rfloor$,
$\mathcal W_t^r(M)=\Fr_t(M)\Sym^{r-t\ell}M$.
Consequently, the filtration does not depend on the chosen basis. It is multiplicative:
$\mathcal W_t^r(M)\mathcal W_u^s(M)\subseteq \mathcal W_{t+u}^{r+s}(M)$.
If a Lie algebra $\mathfrak g$ acts on $M$, then every $\mathcal W_t^r(M)$ is a
$\mathfrak g$-submodule of $\Sym^rM$.
\end{theorem}

\begin{proof}
For every $\mathsf{m}\in\MConf_r(\Omega)$, the definition of $b_\ell$ implies
$$
0\leq\ell b_\ell(\mathsf{m})
=\sum_{\omega\in\Omega}\ell\left\lfloor\frac{\mathsf{m}(\omega)}{\ell}\right\rfloor
\leq\sum_{\omega\in\Omega}\mathsf{m}(\omega)=r.
$$
Thus $b_\ell(\mathsf{m})\leq\lfloor r/\ell\rfloor$. The monomials with $b_\ell(\mathsf{m})\geq t+1$ form a subset of those with $b_\ell(\mathsf{m})\geq t$. Hence $\mathcal W_{t+1}^r(M)\subseteq\mathcal W_t^r(M)$, while $\mathcal W_0^r(M)=\Sym^rM$ and $\mathcal W_t^r(M)=0$ for $t>\lfloor r/\ell\rfloor$.

Fix $0\leq t\leq\lfloor r/\ell\rfloor$. By Theorem~\ref{thm:frobenius-subalgebra}(1), $\Fr_t(M)\Sym^{r-t\ell}M$ is spanned by the products $x_{\ell\mathsf{q}}x_{\mathsf{a}}$ with $|\mathsf{q}|=t$ and $|\mathsf{a}|=r-t\ell$. For such a product,
$$
x_{\ell\mathsf{q}}x_{\mathsf{a}}=x_{\ell\mathsf{q}+\mathsf{a}}
\quad\text{and}\quad
b_\ell(\ell\mathsf{q}+\mathsf{a})=|\mathsf{q}|+b_\ell(\mathsf{a})\geq t.
$$
Each spanning product therefore belongs to $\mathcal W_t^r(M)$, so $\Fr_t(M)\Sym^{r-t\ell}M\subseteq\mathcal W_t^r(M)$.

For the reverse inclusion, let $x_{\mathsf{m}}$ be a basis vector of $\mathcal W_t^r(M)$ and put $\mathsf{b}=\lfloor\mathsf{m}/\ell\rfloor$. Then $|\mathsf{b}|=b_\ell(\mathsf{m})\geq t$. Write $B=|\mathsf{b}|$ and choose $\omega_1,\ldots,\omega_B\in\Omega$ such that $\mathsf{b}=\sum_{j=1}^B\delta_{\omega_j}$. Put $\mathsf{q}=\sum_{j=1}^t\delta_{\omega_j}$. Since $t\leq B$, we have $\mathsf{q}\leq\mathsf{b}$ and $|\mathsf{q}|=t$. Since $\ell\mathsf{q}\leq\mathsf{m}$, the multiset $\mathsf{a}=\mathsf{m}-\ell\mathsf{q}$ is defined and satisfies $|\mathsf{a}|=r-t\ell$. Consequently,
$$
x_{\mathsf{m}}=x_{\ell\mathsf{q}}x_{\mathsf{a}}
\in\Fr_t(M)\Sym^{r-t\ell}M.
$$
Thus $\mathcal W_t^r(M)=\Fr_t(M)\Sym^{r-t\ell}M$. The description $\Fr_t(M)=\operatorname{span}_K\{z^\ell:z\in\Sym^tM\}$ in Theorem~\ref{thm:frobenius-decomposition-multiconfigurations}(3) is independent of $\Omega$, as is $\Sym^{r-t\ell}M$. Hence $\mathcal W_t^r(M)$ is independent of $\Omega$ for $0\leq t\leq\lfloor r/\ell\rfloor$; for larger $t$, it is the zero subspace by definition.

For multiplicativity, let $x_{\mathsf{m}}\in\mathcal W_t^r(M)$ and $x_{\mathsf{n}}\in\mathcal W_u^s(M)$ be monomial basis vectors. For each $\omega\in\Omega$,
$$
\left\lfloor\frac{\mathsf{m}(\omega)+\mathsf{n}(\omega)}{\ell}\right\rfloor
\geq\left\lfloor\frac{\mathsf{m}(\omega)}{\ell}\right\rfloor
+\left\lfloor\frac{\mathsf{n}(\omega)}{\ell}\right\rfloor.
$$
Summing over $\omega$ shows that $b_\ell(\mathsf{m}+\mathsf{n})\geq b_\ell(\mathsf{m})+b_\ell(\mathsf{n})\geq t+u$. Hence $x_{\mathsf{m}}x_{\mathsf{n}}=x_{\mathsf{m}+\mathsf{n}}\in\mathcal W_{t+u}^{r+s}(M)$. By bilinearity of multiplication, $\mathcal W_t^r(M)\mathcal W_u^s(M)\subseteq\mathcal W_{t+u}^{r+s}(M)$; this inclusion also holds when either factor is zero.

Finally, suppose that $\mathfrak g$ acts on $M$. The zero terms are $\mathfrak g$-submodules. For $0\leq t\leq\lfloor r/\ell\rfloor$, every element of $\mathcal W_t^r(M)=\Fr_t(M)\Sym^{r-t\ell}M$ is a finite sum of products $fz$. For $x\in\mathfrak g$, Theorem~\ref{thm:frobenius-subalgebra}(3) implies $xf=0$, and the action preserves degree. Therefore
$$
x(fz)=(xf)z+f(xz)=f(xz)
\in\Fr_t(M)\Sym^{r-t\ell}M=\mathcal W_t^r(M).
$$
The action preserves every such finite sum, so $\mathcal W_t^r(M)$ is a $\mathfrak g$-submodule.
\end{proof}

\begin{theorem}
\label{thm:frobenius-filtration-graded}
Let $0\leq t\leq\lfloor r/\ell\rfloor$ and put $d=r-t\ell$. Multiplication induces an
isomorphism
$$
\Fr_t(M)\otimes_K\overline{\Sym}_{\ell}^{\,d}(M)
\longrightarrow
\mathcal W_t^r(M)/\mathcal W_{t+1}^r(M),
\quad\text{defined by}\quad
f\otimes\overline z\longmapsto fz+\mathcal W_{t+1}^r(M).
$$
If a Lie algebra acts on $M$, this is an isomorphism of Lie modules, where the Lie algebra
acts trivially on $\Fr_t(M)$.
\end{theorem}

\begin{proof}
By Theorem~\ref{thm:frobenius-filtration}, $\Fr_t(M)=\mathcal W_t^{t\ell}(M)$ and
$$
\Fr_t(M)\mathcal W_1^d(M)
\subseteq\mathcal W_{t+1}^{t\ell+d}(M)=\mathcal W_{t+1}^r(M).
$$
If $z,z'\in\Sym^dM$ represent the same class in $\overline{\Sym}_{\ell}^{\,d}(M)$, then $z'-z\in\mathcal W_1^d(M)$. Hence $fz'-fz\in\mathcal W_{t+1}^r(M)$ for every $f\in\Fr_t(M)$. Thus the assignment $(f,\overline z)\mapsto fz+\mathcal W_{t+1}^r(M)$ is well-defined and $K$-bilinear. It therefore induces the $K$-linear map $\mu:\Fr_t(M)\otimes_K\overline{\Sym}_{\ell}^{\,d}(M)\to\mathcal W_t^r(M)/\mathcal W_{t+1}^r(M)$, defined by $\mu(f\otimes\overline z)=fz+\mathcal W_{t+1}^r(M)$.

The space $\mathcal W_t^r(M)$ is spanned by the monomials with $b_\ell\geq t$, while $\mathcal W_{t+1}^r(M)$ is spanned by those with $b_\ell\geq t+1$. Therefore the classes of the monomials with $b_\ell=t$ span the quotient.

To prove linear independence, let $\mathcal F\subseteq\MConf_r(\Omega)$ be finite, with $b_\ell(\mathsf{m})=t$ for every $\mathsf{m}\in\mathcal F$, and suppose that $\sum_{\mathsf{m}\in\mathcal F}c_{\mathsf{m}}\bigl(x_{\mathsf{m}}+\mathcal W_{t+1}^r(M)\bigr)=0$, where $c_{\mathsf{m}}\in K$. Then $\sum_{\mathsf{m}\in\mathcal F}c_{\mathsf{m}}x_{\mathsf{m}}\in\mathcal W_{t+1}^r(M)$, so
$$
\sum_{\mathsf{m}\in\mathcal F}c_{\mathsf{m}}x_{\mathsf{m}}
=\sum_{\mathsf{n}\in\mathcal G}d_{\mathsf{n}}x_{\mathsf{n}},
$$
where $\mathcal G\subseteq\MConf_r(\Omega)$ is finite, $d_{\mathsf{n}}\in K$, and $b_\ell(\mathsf{n})\geq t+1$ for every $\mathsf{n}\in\mathcal G$. Since $b_\ell(\mathsf{m})=t$ for $\mathsf{m}\in\mathcal F$, we have $\mathcal F\cap\mathcal G=\varnothing$. The monomials indexed by $\mathcal F\cup\mathcal G$ are distinct elements of the monomial basis of $\Sym^rM$. Comparing coefficients therefore we obtain that $c_{\mathsf{m}}=0$ for every $\mathsf{m}\in\mathcal F$. Hence the classes of the monomials with $b_\ell=t$ are linearly independent.

By Theorem~\ref{thm:frobenius-decomposition-multiconfigurations}(1)--(2), each multiset indexing one of these classes has a unique expression $\mathsf{m}=\ell\mathsf{q}+\mathsf{a}$ with $|\mathsf{q}|=t$ and $\mathsf{a}\in\mathcal R_d^{(\ell)}(\Omega)$. Indeed, $b_\ell(\mathsf{m})=|\mathsf{q}|$ and $|\mathsf{a}|=r-t\ell=d$. Hence a basis of the quotient consists of
$$
x_{\ell\mathsf{q}+\mathsf{a}}+\mathcal W_{t+1}^r(M),
\quad\text{where }\mathsf{q}\in\MConf_t(\Omega)
\text{ and }\mathsf{a}\in\mathcal R_d^{(\ell)}(\Omega).
$$

The space $\Fr_t(M)$ has basis $\{x_{\ell\mathsf{q}}:\mathsf{q}\in\MConf_t(\Omega)\}$. Also, $\mathcal W_1^d(M)$ is spanned by the degree-$d$ monomials having some multiplicity at least $\ell$. Thus $\overline{\Sym}_{\ell}^{\,d}(M)$ has basis $\{\overline{x}_{\mathsf{a}}:\mathsf{a}\in\mathcal R_d^{(\ell)}(\Omega)\}$. The corresponding tensor product basis is sent by $\mu$ to the quotient basis above, since
$$
\mu\bigl(x_{\ell\mathsf{q}}\otimes\overline{x}_{\mathsf{a}}\bigr)
=x_{\ell\mathsf{q}+\mathsf{a}}+\mathcal W_{t+1}^r(M).
$$
The uniqueness of $\mathsf{m}=\ell\mathsf{q}+\mathsf{a}$ shows that this correspondence is bijective. Hence $\mu$ is both injective and surjective.

Suppose that $\mathfrak g$ acts on $M$. By Theorem~\ref{thm:frobenius-filtration}, the quotients $\overline{\Sym}_{\ell}^{\,d}(M)$ and $\mathcal W_t^r(M)/\mathcal W_{t+1}^r(M)$ inherit $\mathfrak g$-actions. For $x\in\mathfrak g$ and $f\in\Fr_t(M)$, we have $xf=0$ by Theorem~\ref{thm:frobenius-subalgebra}(3). Consequently, $x(f\otimes\overline z)=f\otimes\overline{xz}$ and $x(fz)=f(xz)$. It follows that
$$
\mu\bigl(x(f\otimes\overline z)\bigr)
=f(xz)+\mathcal W_{t+1}^r(M)
=x\mu(f\otimes\overline z).
$$
Since the tensors $f\otimes\overline z$ span $\Fr_t(M)\otimes_K\overline{\Sym}_{\ell}^{\,d}(M)$, the equality above proves that $\mu$ is $\mathfrak g$-linear. Hence $\mu$ is a $\mathfrak g$-module isomorphism, where $\mathfrak g$ acts trivially on $\Fr_t(M)$.
\end{proof}

We next determine which successive quotients in the filtration are nonzero. For the rest of this subsection, assume that $\Omega\neq\varnothing$. If $|\Omega|=n<\infty$, set
$$
b_{\min}(r,\Omega)=
\max\left\{0,\left\lceil\frac{r-n(\ell-1)}{\ell}\right\rceil\right\};
$$
if $\Omega$ is infinite, set $b_{\min}(r,\Omega)=0$. In all cases put
$b_{\max}(r)=\left\lfloor\frac r\ell\right\rfloor$.

\begin{theorem}
\label{thm:frobenius-filtration-support}
Let $\Omega\neq\varnothing$. Then:
\begin{enumerate}
\item $\mathcal W_t^r(M)=\Sym^rM$ for $0\leq t\leq b_{\min}(r,\Omega)$;
\item $\mathcal W_t^r(M)=0$ for $t>b_{\max}(r)$;
\item if $b_{\min}(r,\Omega)\leq t\leq b_{\max}(r)$, then
$\mathcal W_t^r(M)/\mathcal W_{t+1}^r(M)\neq0$.
\end{enumerate}
Consequently, if $b_{\min}(r,\Omega)<b_{\max}(r)$, then
$$
\Sym^rM=\mathcal W_{b_{\min}(r,\Omega)}^r(M)
\supsetneq
\mathcal W_{b_{\min}(r,\Omega)+1}^r(M)
\supsetneq\cdots\supsetneq
\mathcal W_{b_{\max}(r)}^r(M)
\supsetneq0.
$$
\end{theorem}

\begin{proof}
By Theorem~\ref{thm:frobenius-decomposition-multiconfigurations}(1)--(2), every $\mathsf{m}\in\MConf_r(\Omega)$ has a unique decomposition $\mathsf{m}=\ell\mathsf{q}+\mathsf{a}$ with $\mathsf{a}\in\mathcal R^{(\ell)}(\Omega)$. Put $t=b_\ell(\mathsf{m})=|\mathsf{q}|$. Since $r=\ell t+|\mathsf{a}|$ and $|\mathsf{a}|\geq0$, we have $t\leq\lfloor r/\ell\rfloor=b_{\max}(r)$. If $|\Omega|=n<\infty$, then each $\mathsf{a}(\omega)$ is at most $\ell-1$, so $|\mathsf{a}|\leq n(\ell-1)$. Therefore $\ell t=r-|\mathsf{a}|\geq r-n(\ell-1)$ and
$$
t\geq\max\left\{0,\left\lceil\frac{r-n(\ell-1)}{\ell}\right\rceil\right\}
=b_{\min}(r,\Omega).
$$
If $\Omega$ is infinite, then $t\geq0=b_{\min}(r,\Omega)$. Thus
$$
b_{\min}(r,\Omega)\leq b_\ell(\mathsf{m})\leq b_{\max}(r)
\quad\text{for every }\mathsf{m}\in\MConf_r(\Omega).
$$
To show that every integer in this interval occurs as $b_\ell(\mathsf{m})$, fix $t$ with $b_{\min}(r,\Omega)\leq t\leq b_{\max}(r)$ and put $d=r-\ell t$. Choose $\omega_0\in\Omega$ and set $\mathsf{q}=t\delta_{\omega_0}$. It remains to construct $\mathsf{a}\in\mathcal R_d^{(\ell)}(\Omega)$. If $\Omega$ is infinite, choose a subset $I\subseteq\Omega$ of cardinality $d$ and put $\mathsf{a}=\chi_I$. Every multiplicity of $\mathsf{a}$ is $0$ or $1$, hence is less than $\ell$, and $|\mathsf{a}|=d$; when $d=0$, take $I=\varnothing$.

If $|\Omega|=n<\infty$, the bounds on $t$ imply $0\leq d\leq n(\ell-1)$. Enumerate $\Omega=\{\omega_1,\ldots,\omega_n\}$ and define
$$
\mathsf{a}(\omega_i)=\min\{d,i(\ell-1)\}-\min\{d,(i-1)(\ell-1)\},
$$
where $1\leq i\leq n$. The sequence $\min\{d,i(\ell-1)\}$ is nondecreasing, and each increase is at most $\ell-1$. Thus $0\leq\mathsf{a}(\omega_i)\leq\ell-1$. Moreover, the sum telescopes:
$$
|\mathsf{a}|=\sum_{i=1}^n\mathsf{a}(\omega_i)
=\min\{d,n(\ell-1)\}-\min\{d,0\}=d.
$$
Hence $\mathsf{a}\in\mathcal R_d^{(\ell)}(\Omega)$ also in the finite case. In either case, put $\mathsf{m}=\ell\mathsf{q}+\mathsf{a}$. Then $|\mathsf{m}|=\ell t+d=r$, and the inequalities $0\leq\mathsf{a}(\omega)<\ell$ imply $\lfloor\mathsf{m}/\ell\rfloor=\mathsf{q}$. Consequently, $b_\ell(\mathsf{m})=t$.

We have proved that the values of $b_\ell$ are exactly the integers from $b_{\min}(r,\Omega)$ to $b_{\max}(r)$. If $0\leq t\leq b_{\min}(r,\Omega)$, every degree-$r$ monomial belongs to $\mathcal W_t^r(M)$, so $\mathcal W_t^r(M)=\Sym^rM$. If $t>b_{\max}(r)$, no degree-$r$ monomial satisfies $b_\ell\geq t$, so $\mathcal W_t^r(M)=0$. For each $t$ in the interval, the multiset just constructed satisfies $b_\ell(\mathsf{m})=t$. Thus $x_{\mathsf{m}}\in\mathcal W_t^r(M)$ and $x_{\mathsf{m}}\notin\mathcal W_{t+1}^r(M)$, since the latter space is spanned by distinct monomials with $b_\ell\geq t+1$. Its class is therefore a nonzero vector in $\mathcal W_t^r(M)/\mathcal W_{t+1}^r(M)$. Each stated successive inclusion is strict, including $\mathcal W_{b_{\max}(r)}^r(M)\supsetneq0$.
\end{proof}

\begin{corollary}
\label{cor:frobenius-not-simple}
Assume that $A$ acts densely on a left $A$-module $M$ with fixed $K$-basis $\Omega$. If $|\Omega|\geq r\geq\ell$,
then
$0\neq\mathcal W_1^r(M)\subsetneq\Sym^rM$
is an $A^-$-submodule. Hence $\Sym^rM$ is not simple.
\end{corollary}

\begin{proof}
Since $|\Omega|\geq r$, choose distinct $\omega_1,\ldots,\omega_r\in\Omega$. Put $\mathsf{m}=r\delta_{\omega_1}$ and $\mathsf{a}=\sum_{i=1}^r\delta_{\omega_i}$. The corresponding degree-$r$ monomials are $x_{\mathsf{m}}=\omega_1^r$ and $x_{\mathsf{a}}=\omega_1\cdots\omega_r$. Since $r\geq\ell$,
$$
b_\ell(\mathsf{m})=\left\lfloor\frac r\ell\right\rfloor\geq1
\quad\text{and}\quad
b_\ell(\mathsf{a})=\sum_{i=1}^r\left\lfloor\frac1\ell\right\rfloor=0.
$$
Hence $0\neq x_{\mathsf{m}}\in\mathcal W_1^r(M)$. On the other hand, $\mathcal W_1^r(M)$ is spanned by monomials with $b_\ell\geq1$. Linear independence of the monomial basis therefore implies $x_{\mathsf{a}}\notin\mathcal W_1^r(M)$. Thus $\mathcal W_1^r(M)$ is nonzero and proper. By Theorem~\ref{thm:frobenius-filtration}, it is stable under the induced $A^-$-action, so $\Sym^rM$ is not simple.
\end{proof}

For the following corollary only, we allow $K$ to have arbitrary characteristic.

\begin{corollary}
\label{cor:symmetric-infinite-chen-bases}
Let $M$ be either $V_{[p]}$ or $\mathbf N_w$, with infinite basis $\Omega$. Then, for $r\geq1$,
$$
\Sym^rM\text{ is simple}
\quad\Longleftrightarrow\quad
\operatorname{char}K=0\text{ or }\operatorname{char}K=\ell>r.
$$
\end{corollary}

\begin{proof}
By Proposition~\ref{prop:chen-local-matrix}, $A$ acts densely on $M$. The basis $\Omega$ is nonempty because it is infinite. If $\operatorname{char}K=0$ or $\operatorname{char}K=\ell>r$, then $r!\neq0$ in $K$. Therefore $\Sym^rM$ is simple by Theorem~\ref{thm:symmetric-cyclicity-simplicity}.

Conversely, suppose that $\operatorname{char}K=\ell>0$ with $\ell\leq r$. Since $r$ is finite and $\Omega$ is infinite, $|\Omega|\geq r\geq\ell$. By Corollary~\ref{cor:frobenius-not-simple}, $\mathcal W_1^r(M)$ is a nonzero proper $A^-$-submodule of $\Sym^rM$. Hence $\Sym^rM$ is not simple.
\end{proof}

\section{Restriction from associative modules and restricted structure}

Throughout this section, $A=L_K(E)$. Using orthogonal idempotents, we prove that for $M=V_{[p]}$ or $M=\mathbf N_w$ with $\dim_KM\geq2$, the $A^-$-action on $\Sym^rM$ is not obtained by restriction from any associative $A$-module structure whenever $r\geq2$ and $r!\neq0$ in $K$. In characteristic $\ell>0$, we also prove that $\Sym^rM$ is restricted for every $r\geq0$ and that the Frobenius filtration of Section~5 consists of restricted submodules.

\subsection{Modules not arising by restriction from associative modules}

Recall that $A^-$ is the Lie algebra with underlying $K$-vector space $A$ and bracket $[a,b]=ab-ba$. The unitization $A^+$ is the $K$-vector space $A\oplus K$ with multiplication
$$
(a,\lambda)(b,\mu)=(ab+\lambda b+\mu a,\lambda\mu),
$$
where $a,b\in A$ and $\lambda,\mu\in K$. Its identity is $1_{A^+}=(0,1)$. We identify $A$ with the ideal $A\oplus\{0\}$ of $A^+$ and write $(a,\lambda)=a+\lambda1_{A^+}$. The inclusion $A^-\to(A^+)^-$ induces the unital algebra homomorphism
$\pi_A:U(A^-)\longrightarrow A^+$
that sends each $a\in A^-$ to the same element $a\in A^+$.

An $A^-$-module $S$ is \emph{obtained by restriction from an associative $A$-module structure} if the same $K$-vector space $S$ carries a unitary left $A$-module structure inducing the given $A^-$-action.

\begin{lemma}
\label{lem:factorization-obstruction}
If the $A^-$-module structure on $S$ is obtained by restriction from an associative $A$-module structure,
then the induced $U(A^-)$-action on $S$ annihilates $\ker\pi_A$.
\end{lemma}

\begin{proof}
Let $\rho:A\to\End_K(S)$ be the associative representation. Its extension $\rho^+:A^+\to\End_K(S)$ is defined by $\rho^+(a+\lambda1_{A^+})=\rho(a)+\lambda I_S$, where $a\in A$ and $\lambda\in K$. The induced representation $\widetilde\rho:U(A^-)\to\End_K(S)$ satisfies $\widetilde\rho=\rho^+\circ\pi_A$. Hence $\ker\pi_A\subseteq\ker\widetilde\rho$, so $\ker\pi_A$ annihilates $S$.
\end{proof}

Let $M$ be a left $A$-module with fixed $K$-basis $\Omega$, and let $F=\{v_1,\ldots,v_n\}\subseteq\Omega$ be finite. The set $F$ \emph{admits orthogonal coordinate projections} if there are idempotents $P_1,\ldots,P_n\in A$ such that $P_iv_k=\delta_{ik}v_i$ for $1\leq i,k\leq n$ and $P_iP_j=0=P_jP_i$ for $1\leq i,j\leq n$ with $i\neq j$.

For $\mathsf{m}\in\MConf_r(\Omega)$, put
$$
\supp_K(\mathsf{m})=\{\omega\in\supp(\mathsf{m}):\mathsf{m}(\omega)\neq0\text{ in }K\}.
$$
Thus $\supp_K(\mathsf m)=\supp(\mathsf m)$ in characteristic zero. If $\operatorname{char}K=\ell>0$, then $\supp_K(\mathsf m)=\{\omega\in\supp(\mathsf m):\ell\nmid\mathsf m(\omega)\}$.

\begin{theorem}
\label{thm:symmetric-finite-support-obstruction}
Let $M$ be a left $A$-module with fixed $K$-basis $\Omega$, and let $r\geq2$. Suppose that there is
$\mathsf{m}\in\MConf_r(\Omega)$ such that $\supp(\mathsf{m})$ admits orthogonal coordinate
projections and $|\supp_K(\mathsf{m})|\geq2$. Then $\Sym^rM$ is not obtained by restriction from any
associative $A$-module structure. More precisely, write $\supp(\mathsf{m})=\{v_1,\ldots,v_n\}$, and choose orthogonal idempotents $P_1,\ldots,P_n\in A$ with $P_iv_k=\delta_{ik}v_i$ for $1\leq i,k\leq n$. Recall that $i_{A^-}:A^-\to U(A^-)$ is the canonical map. If $i\neq j$ and $v_i,v_j\in\supp_K(\mathsf{m})$, put $z_{ij}=i_{A^-}(P_i)i_{A^-}(P_j)\in U(A^-)$. Then
$$
z_{ij}\in\ker\pi_A
\quad\text{and}\quad
z_{ij}x_{\mathsf{m}}
=
\mathsf{m}(v_j)\mathsf{m}(v_i)x_{\mathsf{m}}\neq0.
$$
If, in addition, $A$ acts densely on $M$ and $r!\neq0$ in $K$, then for every $0\neq x\in\Sym^rM$ there exists
$z_x\in\ker\pi_A$ such that $z_xx\neq0$.
\end{theorem}

\begin{proof}
Choose $i\neq j$ such that $v_i,v_j\in\supp_K(\mathsf{m})$. Since the projections are orthogonal, $P_iP_j=0$ in $A$. For $z_{ij}=i_{A^-}(P_i)i_{A^-}(P_j)\in U(A^-)$, we have
$\pi_A(z_{ij})=P_iP_j=0$,
and hence $z_{ij}\in\ker\pi_A$. The induced actions of $P_j$ and $P_i$ on $\Sym^rM$ satisfy
$$
P_jx_{\mathsf{m}}=\mathsf{m}(v_j)x_{\mathsf{m}}
\quad\text{and}\quad
P_ix_{\mathsf{m}}=\mathsf{m}(v_i)x_{\mathsf{m}}.
$$
Hence
$$
z_{ij}x_{\mathsf{m}}
=
P_i(P_jx_{\mathsf{m}})
=
\mathsf{m}(v_j)\mathsf{m}(v_i)x_{\mathsf{m}}.
$$
Both $\mathsf m(v_i)$ and $\mathsf m(v_j)$ are nonzero in $K$. Hence $z_{ij}x_{\mathsf m}\neq0$ with $z_{ij}\in\ker\pi_A$. By Lemma~\ref{lem:factorization-obstruction}, the $A^-$-action on $\Sym^rM$ is not obtained by restriction from an associative $A$-module structure.

For the final assertion, assume that $A$ acts densely on $M$ and that $r!\neq0$ in $K$. For $0\neq x\in\Sym^rM$, apply Corollary~\ref{cor:symmetric-finite-interpolation} with $x_1=x$ and $y_1=x_{\mathsf{m}}$ to obtain $u\in U(A^-)$ such that $ux=x_{\mathsf{m}}$. Set
$z_x=z_{ij}u$.
Since $\ker\pi_A$ is a two-sided ideal of $U(A^-)$, we have $z_x\in\ker\pi_A$. Moreover,
$z_xx=z_{ij}x_{\mathsf{m}}=\mathsf{m}(v_j)\mathsf{m}(v_i)x_{\mathsf{m}}\neq0$.
\end{proof}

Let $M$ be a left $A$-module with fixed $K$-basis $\Omega$ and let $r\geq2$. Suppose that an $r$-element subset $I\subseteq\Omega$ admits orthogonal coordinate projections. For $\mathsf{m}=\sum_{\omega\in I}\delta_\omega$, every nonzero multiplicity is $1$, so $|\supp_K(\mathsf{m})|=r\geq2$. Theorem~\ref{thm:symmetric-finite-support-obstruction} therefore implies that $\Sym^rM$ is not obtained by restriction from any associative $A$-module structure.

Suppose instead that two distinct elements $v_1,v_2\in\Omega$ admit orthogonal coordinate projections. If positive integers $a,b$ satisfy $a+b=r$ and $a,b\neq0$ in $K$, take $\mathsf{m}=a\delta_{v_1}+b\delta_{v_2}$. Then $\supp_K(\mathsf{m})=\{v_1,v_2\}$, and the same theorem implies that $\Sym^rM$ is not obtained by restriction from any associative $A$-module structure. In particular, this applies when $r-1\neq0$ in $K$, by taking $a=r-1$ and $b=1$.

Let $M=V_{[p]}$ or $M=\mathbf N_w$, with basis $\Omega$, and let $F=\{v_1,\ldots,v_n\}\subseteq\Omega$ be finite. By Proposition~\ref{prop:chen-local-matrix}, choose pairwise orthogonal idempotents $P_1,\ldots,P_n\in A$ satisfying $P_iv_k=\delta_{ik}v_i$ for $1\leq i,k\leq n$. Hence Theorem~\ref{thm:symmetric-finite-support-obstruction} applies for $r\geq2$ whenever $\mathsf{m}\in\MConf_r(\Omega)$ satisfies $|\supp_K(\mathsf{m})|\geq2$.

\begin{theorem}
\label{thm:symmetric-chen-nonassociative}
Let $M$ be either $V_{[p]}$ or $\mathbf N_w$, with basis $\Omega$, and let $r\geq2$.
\begin{enumerate}
\item If $|\Omega|\geq r$, then $\Sym^rM$ is not obtained by restriction from any associative
$A$-module structure.

\item If $|\Omega|\geq2$ and there are positive integers $a,b$ with $a+b=r$ and
$a,b\neq0$ in $K$, then $\Sym^rM$ is not obtained by restriction from any associative $A$-module
structure. In particular, this holds when $|\Omega|\geq2$ and $r-1\neq0$ in $K$.

\item If $|\Omega|\geq2$ and $r!\neq0$ in $K$, then, for every $0\neq x\in\Sym^rM$, there exists $z_x\in\ker\pi_A$ such that $z_xx\neq0$.
\end{enumerate}
\end{theorem}

\begin{proof}
By Proposition~\ref{prop:chen-local-matrix}, every finite subset of $\Omega$ admits orthogonal coordinate projections.

For (1), choose $I\subseteq\Omega$ with $|I|=r$ and put $\mathsf{m}=\sum_{\omega\in I}\delta_\omega$. Then $\supp_K(\mathsf{m})=I$ and $|\supp_K(\mathsf{m})|=r\geq2$, so $\Sym^rM$ is not obtained by restriction from an associative $A$-module structure, by Theorem~\ref{thm:symmetric-finite-support-obstruction}.

For (2), choose distinct $p_1,p_2\in\Omega$ and put $\mathsf{m}=a\delta_{p_1}+b\delta_{p_2}$. Since $a,b\neq0$ in $K$, we have $\supp_K(\mathsf{m})=\{p_1,p_2\}$. By Theorem~\ref{thm:symmetric-finite-support-obstruction}, $\Sym^rM$ is not obtained by restriction from an associative $A$-module structure.

For (3), choose distinct $p_1,p_2\in\Omega$ and put $\mathsf{m}=(r-1)\delta_{p_1}+\delta_{p_2}$. Since $r!\neq0$ in $K$, both multiplicities are nonzero in $K$. By Proposition~\ref{prop:chen-local-matrix}, $A$ acts densely on $M$. Thus Theorem~\ref{thm:symmetric-finite-support-obstruction} implies that, for every $0\neq x\in\Sym^rM$, there is $z_x\in\ker\pi_A$ with $z_xx\neq0$.
\end{proof}

\begin{corollary}
\label{cor:symmetric-simple-nonassociative}
Let $M$ be either $V_{[p]}$ or $\mathbf N_w$, with basis $\Omega$. If $|\Omega|\geq2$ and
$r\geq2$ and $r!\neq0$ in $K$, then $\Sym^rM$ is a simple $A^-$-module which is not
obtained by restriction from any associative $A$-module structure. Moreover, for every
$0\neq x\in\Sym^rM$ there is $z_x\in\ker\pi_A$ such that $z_xx\neq0$.
\end{corollary}

\begin{proof}
By Proposition~\ref{prop:chen-local-matrix}, $A$ acts densely on $M$. Since $r!\neq0$ in $K$, Theorem~\ref{thm:symmetric-cyclicity-simplicity} implies that $\Sym^rM$ is simple. For every $0\neq x\in\Sym^rM$, Theorem~\ref{thm:symmetric-chen-nonassociative}(3) provides $z_x\in\ker\pi_A$ with $z_xx\neq0$. Thus $\ker\pi_A$ does not annihilate $\Sym^rM$, and Lemma~\ref{lem:factorization-obstruction} excludes restriction from an associative $A$-module structure.
\end{proof}

\subsection{Restricted structure}

Recall that $i_{A^-}:A^-\to U(A^-)$ is the canonical map from the Lie algebra $A^-$ to its universal enveloping algebra. Throughout this subsection, assume that $\operatorname{char}K=\ell>0$. Then $A^-$ is a restricted Lie algebra with
$a^{[\ell]}=a^\ell$,
where $a\in A$ and the power on the right is computed in the associative algebra $A$. Let $J$ be the
two-sided ideal of $U(A^-)$ generated by the elements
$i_{A^-}(a)^\ell-i_{A^-}(a^{[\ell]})$, with $a\in A$,
and put $u(A^-)=U(A^-)/J$. This is the restricted enveloping algebra. In the displayed
generator, the first power is computed in $U(A^-)$, while $a^{[\ell]}$ is the
restricted power in $A^-$ and is then carried into $U(A^-)$ by $i_{A^-}$.

Recall that an $A^-$-module $V$, with representation $\rho:A^-\to\End_K(V)$, is \emph{restricted} if $\rho(a^{[\ell]})=\rho(a)^\ell$ for every $a\in A$, where $\rho(a)^\ell$ denotes the $\ell$-fold composition of $\rho(a)$. Equivalently, the induced $U(A^-)$-action on $V$ factors through $u(A^-)$.

\begin{theorem}
\label{thm:restricted-symmetric}
Let $M$ be an associative left $A$-module. For every $n\geq1$, the tensor power $M^{\otimes n}$ with the diagonal $A^-$-action is restricted. Consequently, every $A^-$-stable quotient of $M^{\otimes n}$ is restricted. In particular, $\Sym^rM$ is a restricted $A^-$-module for every $r\geq0$.
\end{theorem}

\begin{proof}
Let $\rho:A\to\End_K(M)$ be the associative representation. For $a\in A$ and $1\leq i\leq n$, let $\rho_i(a)$ act on $M^{\otimes n}$ as $\rho(a)$ on the $i$th tensor factor and as the identity on all other factors. The diagonal action of $a\in A^-$ is $D_a=\rho_1(a)+\cdots+\rho_n(a)$. For fixed $a$, the operators $\rho_i(a)$ commute. Therefore, in characteristic $\ell$,
$$
D_a^\ell=\rho_1(a)^\ell+\cdots+\rho_n(a)^\ell
=\rho_1(a^\ell)+\cdots+\rho_n(a^\ell)=D_{a^\ell}=D_{a^{[\ell]}}.
$$
Thus $M^{\otimes n}$ is restricted.

If $N\subseteq M^{\otimes n}$ is an $A^-$-submodule, let $\overline D_a$ be the induced operator on $Q=M^{\otimes n}/N$. The identity just proved implies $\overline D_a^{\,\ell}=\overline D_{a^{[\ell]}}$, so $Q$ is restricted.

For $r\geq1$, let $N_r\subseteq M^{\otimes r}$ be the subspace spanned by $t-\sigma t$, where $t\in M^{\otimes r}$ and $\sigma\in\mathfrak S_r$. The diagonal action commutes with permutations of the tensor factors, so
$$
D_a(\sigma t)=\sigma D_a(t),\quad\text{hence}\quad
D_a(t-\sigma t)=D_a(t)-\sigma D_a(t)\in N_r.
$$
Hence $N_r$ is an $A^-$-submodule, and $\Sym^rM\cong M^{\otimes r}/N_r$ is restricted. For $r=0$, the module $\Sym^0M=K$ has trivial action and is restricted.
\end{proof}

For an associative left $A$-module $M$, let $D_a$ be the derivation of $\Sym M$ induced by $a\in A^-$. By Theorem~\ref{thm:restricted-symmetric}, $D_a^\ell z=D_{a^{[\ell]}}z$ for every $z\in\Sym^rM$ and every $r\geq0$. Since $\Sym M=\bigoplus_{r\geq0}\Sym^rM$, the identity $D_a^\ell=D_{a^{[\ell]}}$ holds on $\Sym M$. Thus $\Sym M$ is a graded restricted $A^-$-module algebra. Equivalently, for every $r\geq0$, the representation
$$
U(A^-)\longrightarrow\End_K(\Sym^rM)
$$
factors through $u(A^-)$, by the universal property of the restricted enveloping algebra.

For an associative left $A$-module $M$, Theorem~\ref{thm:restricted-symmetric} implies that the representations of $U(A^-)$ on $\Sym^rM$ factor through $u(A^-)$. Their images therefore agree with the images of $u(A^-)$. If $A$ acts densely on $M$, Corollary~\ref{cor:symmetric-finite-interpolation} implies density of the $u(A^-)$-action whenever $1\leq r<\ell$.

\begin{theorem}
\label{thm:restricted-density-small-degree}
Assume that $A$ acts densely on a left $A$-module $M$ with fixed $K$-basis $\Omega$, and let $1\leq r<\ell$.
Then $u(A^-)$ acts densely on $\Sym^rM$. If
$\Sym^rM$ is finite-dimensional, then
$u(A^-)/\Ann_{u(A^-)}(\Sym^rM)\cong \End_K(\Sym^rM)$.
\end{theorem}

\begin{proof}
Let $\rho_r:U(A^-)\to\End_K(\Sym^rM)$ be the induced representation. Since $1\leq r<\ell$, we have $r!\neq0$ in $K$, and Corollary~\ref{cor:symmetric-finite-interpolation} implies that $\rho_r(U(A^-))$ is dense in the finite topology.

Let $q:U(A^-)\twoheadrightarrow u(A^-)$ be the quotient map. Theorem~\ref{thm:restricted-symmetric} applies to the associative $A$-module $M$, so $\rho_r=\overline\rho_r\circ q$ for a representation $\overline\rho_r:u(A^-)\to\End_K(\Sym^rM)$. Since $q$ is surjective,
$$
\rho_r(U(A^-))=\overline\rho_r(u(A^-)).
$$
Thus the image of $u(A^-)$ is dense in the finite topology.

If $\Sym^rM$ is finite-dimensional, the finite topology on $\End_K(\Sym^rM)$ is discrete. Since $\overline\rho_r(u(A^-))$ is dense in $\End_K(\Sym^rM)$, $\overline\rho_r$ is surjective. Since $\ker\overline\rho_r=\Ann_{u(A^-)}(\Sym^rM)$, the first isomorphism theorem implies
$$
u(A^-)/\Ann_{u(A^-)}(\Sym^rM)\cong\End_K(\Sym^rM).
$$
\end{proof}

\begin{corollary}
\label{cor:simple-restricted-symmetric-chen}
Let $M$ be either $V_{[p]}$ or $\mathbf N_w$, with basis $\Omega$.
If $1\leq r<\ell$, then $\Sym^rM$ is a simple restricted $A^-$-module and
$\End_{A^-}(\Sym^rM)=K\cdot\operatorname{id}_{\Sym^rM}$.
\end{corollary}

\begin{proof}
By Proposition~\ref{prop:chen-local-matrix}, $A$ acts densely on $M$. Since $r<\ell$, Theorem~\ref{thm:symmetric-cyclicity-simplicity} implies that $\Sym^rM$ is simple and that its endomorphism algebra is $K\cdot\operatorname{id}$. Theorem~\ref{thm:restricted-symmetric} shows that $\Sym^rM$ is restricted, since $M$ is an associative left $A$-module.
\end{proof}

We compare the condition of being a restricted $A^-$-module with the condition that the action is obtained by restriction from an associative $A$-module. Recall that the canonical map $\pi_A:U(A^-)\to A^+$ satisfies
$\pi_A\big(i_{A^-}(a)^\ell-i_{A^-}(a^{[\ell]})\big)=a^\ell-a^\ell=0$.
It therefore factors through a homomorphism
$\overline{\pi}_A:u(A^-)\longrightarrow A^+$.

\begin{theorem}
\label{thm:restricted-symmetric-nonfactorization}
Assume that $A$ acts densely on a left $A$-module $M$ with fixed $K$-basis $\Omega$, and let $2\leq r<\ell$.
Suppose that two distinct elements $v_1,v_2\in\Omega$ admit orthogonal coordinate
projections. Then the $u(A^-)$-action on $\Sym^rM$ does not factor through
$\overline{\pi}_A:u(A^-)\to A^+$. More precisely, for every $0\neq x\in\Sym^rM$, there exists
$\overline z_x\in\ker\overline{\pi}_A$ such that $\overline z_xx\neq0$.
\end{theorem}

\begin{proof}
Put $\mathsf{m}=(r-1)\delta_{v_1}+\delta_{v_2}$. Since $2\leq r<\ell$, we have $\supp_K(\mathsf{m})=\{v_1,v_2\}$ and $r!\neq0$ in $K$. By Theorem~\ref{thm:symmetric-finite-support-obstruction}, for every $0\neq x\in\Sym^rM$ there is $z_x\in\ker\pi_A$ with $z_xx\neq0$. Let $\overline z_x$ be its image in $u(A^-)$. Since the action factors through $u(A^-)$ by Theorem~\ref{thm:restricted-symmetric}, we have
$$
\overline z_xx=z_xx\neq0
\quad\text{and}\quad
\overline{\pi}_A(\overline z_x)=\pi_A(z_x)=0.
$$
Thus $\overline z_x\in\ker\overline{\pi}_A$, and the action cannot factor through $\overline{\pi}_A$.
\end{proof}

\begin{corollary}
\label{cor:restricted-symmetric-chen-nonfactorization}
Let $M$ be either $V_{[p]}$ or $\mathbf N_w$, with basis $\Omega$, and assume $|\Omega|\geq2$. If $2\leq r<\ell$, then $\Sym^rM$ is a simple restricted $A^-$-module, $\End_{A^-}(\Sym^rM)=K\cdot\operatorname{id}_{\Sym^rM}$, and its $u(A^-)$-action does not factor through $\overline{\pi}_A:u(A^-)\to A^+$. Moreover, for every $0\neq x\in\Sym^rM$, there is $\overline z_x\in\ker\overline{\pi}_A$ such that $\overline z_xx\neq0$.
\end{corollary}

\begin{proof}
By Corollary~\ref{cor:simple-restricted-symmetric-chen}, $\Sym^rM$ is simple and restricted, with endomorphism algebra $K$. Choose distinct $p_1,p_2\in\Omega$. By Proposition~\ref{prop:chen-local-matrix}, $\{p_1,p_2\}$ admits orthogonal coordinate projections. Thus Theorem~\ref{thm:restricted-symmetric-nonfactorization} implies that, for every $0\neq x\in\Sym^rM$, there is $\overline z_x\in\ker\overline{\pi}_A$ with $\overline z_xx\neq0$. Consequently, the $u(A^-)$-action does not factor through $\overline{\pi}_A$.
\end{proof}

For an associative left $A$-module $M$, each $\mathcal W_t^r(M)$ is stable under the action of $a\in A^-$, and the identity $D_a^\ell=D_{a^{[\ell]}}$ restricts to $\mathcal W_t^r(M)$. Hence the terms and successive quotients of the Frobenius filtration are restricted $A^-$-modules.

\begin{theorem}
\label{thm:restricted-frobenius-layers}
Let $M$ be an associative left $A$-module, and let $r,t\geq0$. Then
$\mathcal W_t^r(M)$ is a restricted $A^-$-submodule of $\Sym^rM$. Hence every quotient
$\mathcal W_t^r(M)/\mathcal W_{t+1}^r(M)$
is a restricted $A^-$-module. If $0\leq t\leq\lfloor r/\ell\rfloor$, then multiplication induces an isomorphism of restricted $A^-$-modules
$$
\mu:\Fr_t(M)\otimes_K\overline{\Sym}_{\ell}^{\,r-t\ell}(M)
\longrightarrow\mathcal W_t^r(M)/\mathcal W_{t+1}^r(M),
$$
defined by $\mu(f\otimes\overline z)=fz+\mathcal W_{t+1}^r(M)$, where $A^-$ acts trivially on $\Fr_t(M)$ and by $a(f\otimes\overline z)=f\otimes\overline{az}$ on the tensor product, with $a\in A^-$, $f\in\Fr_t(M)$, and $z\in\Sym^{r-t\ell}M$.
\end{theorem}

\begin{proof}
By Theorem~\ref{thm:frobenius-filtration}, $\mathcal W_t^r(M)$ and $\mathcal W_{t+1}^r(M)$ are $A^-$-submodules of $\Sym^rM$. For $a\in A^-$, let $D_a$ denote its action on $\Sym^rM$. By Theorem~\ref{thm:restricted-symmetric}, $D_a^\ell=D_{a^{[\ell]}}$ on $\Sym^rM$. Restricting this identity to $\mathcal W_t^r(M)$ proves that $\mathcal W_t^r(M)$ is restricted. If $\overline D_a$ denotes the induced operator on $\mathcal W_t^r(M)/\mathcal W_{t+1}^r(M)$, then $\overline D_a^{\,\ell}=\overline D_{a^{[\ell]}}$, so this quotient is restricted.

For $0\leq t\leq\lfloor r/\ell\rfloor$, the multiplication isomorphism of Theorem~\ref{thm:frobenius-filtration-graded} is $A^-$-linear. $\Fr_t(M)$ has trivial action, and $\overline{\Sym}_{\ell}^{\,r-t\ell}(M)$ is a quotient of the restricted module $\Sym^{r-t\ell}M$. Both factors are therefore restricted, and the same isomorphism identifies their tensor product with $\mathcal W_t^r(M)/\mathcal W_{t+1}^r(M)$ as restricted modules.
\end{proof}

\begin{corollary}
\label{cor:restricted-symmetric-dichotomy}
Let $M$ be either $V_{[p]}$ or $\mathbf N_w$, with infinite basis $\Omega$. Then, for $r\geq1$:
\begin{enumerate}
\item if $r<\ell$, then $\Sym^rM$ is a simple restricted $A^-$-module and $\End_{A^-}(\Sym^rM)=K\cdot\operatorname{id}_{\Sym^rM}$;
\item if $r\geq\ell$, then $0\neq\mathcal W_1^r(M)\subsetneq\Sym^rM$ is a restricted $A^-$-submodule.
\end{enumerate}
\end{corollary}

\begin{proof}
For $r<\ell$, $\Sym^rM$ is simple and restricted, with endomorphism algebra $K$, by Corollary~\ref{cor:simple-restricted-symmetric-chen}. If $r\geq\ell$, then the infinite basis satisfies $|\Omega|\geq r$. By Corollary~\ref{cor:frobenius-not-simple}, $\mathcal W_1^r(M)$ is a nonzero proper $A^-$-submodule; it is restricted by Theorem~\ref{thm:restricted-frobenius-layers}.
\end{proof}

\section{Representation kernels and primitive ideals}

Throughout this section, $A=L_K(E)$. We compute the representation kernels $\Ann_{A^-}(\Sym^rM)$ for nonzero associative left $A$-modules $M$ and $r\geq1$; these kernels equal $\Ann_A(M)$ whenever $r\neq0$ in $K$. For the five families of Chen modules listed in Subsection~\ref{subsec:lpa-chen-modules}, we use the annihilators $\Ann_A(M)$ determined in \cite[Section~3]{AraRangaswamy2014}. By \cite[Theorem~3.9]{AraRangaswamy2014}, every primitive ideal of $A$ is one of these annihilators, so it equals $\Ann_{A^-}(\Sym^rM)$ for a suitable $M$ and every $r\geq1$ with $r\neq0$ in $K$.

\subsection{Scalar actions and representation kernels}

Let $M$ be a nonzero associative left $A$-module, with corresponding representation
$\rho_M:A\to\End_K(M)$. Put
$$
\Scal_A(M)=\{a\in A:\rho_M(a)=\lambda I_M\text{ for some }\lambda\in K\}.
$$
For $a\in\Scal_A(M)$, the scalar $\lambda$ is unique. Define $\lambda_M:\Scal_A(M)\to K$ by $\rho_M(a)=\lambda_M(a)I_M$.

\begin{lemma}
\label{lem:scalar-algebra}
The following assertions hold:
\begin{enumerate}
\item $\Scal_A(M)$ is a $K$-subalgebra of $A$.
\item $\lambda_M:\Scal_A(M)\to K$ is a $K$-algebra homomorphism.
\item $\ker\lambda_M=\Ann_A(M)$.
\item $[A,\Scal_A(M)]\subseteq\Ann_A(M)$. Hence $\Scal_A(M)$ is a Lie ideal of
$A^-$.
\item The image of $\Scal_A(M)/\Ann_A(M)$ in $A/\Ann_A(M)$ lies in the center of $A/\Ann_A(M)$.
\item If $A$ is unital, then $\Scal_A(M)=\Ann_A(M)+K1$.
\end{enumerate}
\end{lemma}

\begin{proof}
Because $\Scal_A(M)=\rho_M^{-1}(KI_M)$, it is a $K$-subalgebra of $A$. Moreover,
$\lambda_M$ is the composite
$$
\Scal_A(M)\xrightarrow{\rho_M}KI_M\longrightarrow K,
$$
where the second arrow is the $K$-algebra isomorphism defined by $\lambda I_M\longmapsto\lambda$. Hence $\lambda_M$ is a $K$-algebra homomorphism. Its kernel consists precisely of the elements
that act as $0$ on $M$, so it is $\Ann_A(M)$.

Let $a\in\Scal_A(M)$, say $\rho_M(a)=\lambda I_M$, and let $b\in A$. Then, for
$m\in M$,
$$
[b,a]m=b(\lambda m)-a(bm)=\lambda bm-\lambda bm=0.
$$
Thus $[b,a]\in\Ann_A(M)$, and so $[A,\Scal_A(M)]\subseteq\Ann_A(M)$. Since
$\Ann_A(M)\subseteq\Scal_A(M)$, it follows that $\Scal_A(M)$ is a Lie ideal of $A^-$.
For $a\in\Scal_A(M)$ and $b\in A$, the inclusion also implies
$$
[b+\Ann_A(M),a+\Ann_A(M)]=[b,a]+\Ann_A(M)=0
$$
in $A/\Ann_A(M)$. Thus the image of $\Scal_A(M)$ lies in the center of this quotient algebra.

Finally, suppose that $A$ is unital. If $a\in\Scal_A(M)$ and
$\lambda=\lambda_M(a)$, then
$a-\lambda1$ annihilates $M$. Hence $a\in\Ann_A(M)+K1$. Conversely, if $b\in\Ann_A(M)$ and $\lambda\in K$, then $\rho_M(b+\lambda1)=\lambda I_M$, so $b+\lambda1\in\Scal_A(M)$.
\end{proof}

For a $K$-vector space $V$ and $T\in\End_K(V)$, let $D_r(T)$ be the restriction to $\Sym^rV$ of the derivation of $\Sym V$ extending $T$:
$$
D_r(T)(v_1\cdots v_r)=\sum_{i=1}^r v_1\cdots T(v_i)\cdots v_r.
$$

\begin{theorem}
\label{thm:symmetric-linear-scalar-criterion}
Let $V$ be a nonzero $K$-vector space, let $r\geq1$, and let
$T\in\End_K(V)$. Then $D_r(T)$ is a scalar operator on $\Sym^rV$ if and only if
$T=\lambda I_V$ for some $\lambda\in K$. In that case
$D_r(T)=r\lambda I_{\Sym^rV}$.
\end{theorem}

\begin{proof}
If $T=\lambda I_V$, then $D_r(T)(v_1\cdots v_r)=\sum_{i=1}^r\lambda v_1\cdots v_r=r\lambda v_1\cdots v_r$ for $v_1,\ldots,v_r\in V$. Since these products span $\Sym^rV$, $D_r(T)=r\lambda I_{\Sym^rV}$.

Conversely, assume $D_r(T)=cI_{\Sym^rV}$. If $r=1$, then $T=D_1(T)=cI_V$. Suppose that $r\geq2$, and fix a basis $\Omega$ of $V$. For distinct $\alpha,\beta\in\Omega$, write $T\beta=\sum_{\gamma\in\Omega}t_{\gamma,\beta}\gamma$, with only finitely many nonzero coefficients. Then
$$
D_r(T)(\alpha^{r-1}\beta)
=(r-1)\alpha^{r-2}(T\alpha)\beta+\alpha^{r-1}T\beta.
$$
Every monomial in the first summand contains $\beta$, so the coefficient of $\alpha^r$ in this expression is $t_{\alpha,\beta}$. Since $D_r(T)(\alpha^{r-1}\beta)=c\alpha^{r-1}\beta$, this coefficient is zero. Thus $t_{\alpha,\beta}=0$ for all distinct $\alpha,\beta\in\Omega$, and $T$ is diagonal.

Write $T\omega=\lambda_\omega\omega$. If $\Omega$ has one element, then $T$ is already scalar. Otherwise, for distinct $\alpha,\beta\in\Omega$, evaluation on $\alpha^r$ and $\alpha^{r-1}\beta$ gives
$$
r\lambda_\alpha=c
\quad\text{and}\quad
(r-1)\lambda_\alpha+\lambda_\beta=c.
$$
Subtracting these equalities implies $\lambda_\beta-\lambda_\alpha=0$. Hence $T=\lambda I_V$ for some $\lambda\in K$ in every case. By the forward implication already proved, $D_r(T)=r\lambda I_{\Sym^rV}$. Since $D_r(T)=cI_{\Sym^rV}$ and $\Sym^rV\neq0$, it follows that $c=r\lambda$.
\end{proof}

For a nonzero $K$-vector space $V$, an operator $T\in\End_K(V)$, and $r\geq1$, the scalar criterion implies
$$
D_r(T)=0
\quad\Longleftrightarrow\quad
T=\lambda I_V\text{ for some }\lambda\in K\text{ with }r\lambda=0.
$$
Consequently,
$$
\ker\big(\End_K(V)^-\longrightarrow\End_K(\Sym^rV)^-\big)
=\{\lambda I_V:r\lambda=0\}.
$$
This representation is faithful if $r\neq0$ in $K$, and its kernel is $KI_V$ if $r=0$ in $K$.

We now apply this calculation to elements of $A$.

Let $M$ be a nonzero associative left $A$-module and let $r\geq1$. An element $a\in A$ acts on $\Sym^rM$ as $D_r(\rho_M(a))$. Hence
$$
\Ann_{A^-}(\Sym^rM)
=\rho_M^{-1}\{T\in\End_K(M):D_r(T)=0\}.
$$
In particular, $\Ann_A(M)\subseteq\Ann_{A^-}(\Sym^rM)$, since $\rho_M(a)=0$ implies $D_r(\rho_M(a))=0$.

\begin{theorem}
\label{thm:symmetric-lie-kernel-formula}
Let $M$ be a nonzero associative left $A$-module and let $r\geq1$. Then
$$
\Ann_{A^-}(\Sym^rM)=
\{a\in\Scal_A(M):r\lambda_M(a)=0\}.
$$
Consequently,
$$
\Ann_{A^-}(\Sym^rM)=
\begin{cases}
\Ann_A(M), & \text{if }r\neq0\text{ in }K,\\
\Scal_A(M), & \text{if }r=0\text{ in }K.
\end{cases}
$$
\end{theorem}

\begin{proof}
By Theorem~\ref{thm:symmetric-linear-scalar-criterion}, $a\in A$ annihilates $\Sym^rM$ if and only if $\rho_M(a)=\lambda I_M$ for some $\lambda\in K$ with $r\lambda=0$. This is equivalent to $a\in\Scal_A(M)$ and $r\lambda_M(a)=0$.

If $r\neq0$ in $K$, then $r\lambda_M(a)=0$ implies $\lambda_M(a)=0$, and the kernel is $\ker\lambda_M=\Ann_A(M)$. If $r=0$ in $K$, every scalar action satisfies $r\lambda_M(a)=0$, and the kernel is $\Scal_A(M)$.
\end{proof}

For a nonzero associative left $A$-module $M$ and $r\geq1$, Theorem~\ref{thm:symmetric-lie-kernel-formula} and Lemma~\ref{lem:scalar-algebra} identify the kernel of $\lambda_M|_{\Ann_{A^-}(\Sym^rM)}$ as $\Ann_A(M)$ and its image as $\{\lambda\in\lambda_M(\Scal_A(M)):r\lambda=0\}$. The restriction of $\lambda_M$ therefore induces the exact sequence
$$
0\longrightarrow\Ann_A(M)\longrightarrow
\Ann_{A^-}(\Sym^rM)
\xrightarrow{\ \lambda_M\ }
\{\lambda\in\lambda_M(\Scal_A(M)):r\lambda=0\}
\longrightarrow0.
$$
If $A$ is unital, then $\lambda_M(\Scal_A(M))=K$, since $\lambda_M(1)=1$. Therefore
$$
\Ann_{A^-}(\Sym^rM)/\Ann_A(M)
\cong
\begin{cases}
0, & \text{if }r\neq0\text{ in }K,\\
K, & \text{if }r=0\text{ in }K.
\end{cases}
$$

\begin{corollary}
\label{cor:symmetric-unital-kernel-form}
Assume $A$ is unital. Then
$$
\Ann_{A^-}(\Sym^rM)=
\begin{cases}
\Ann_A(M), & \text{if }r\neq0\text{ in }K,\\
\Ann_A(M)+K1, & \text{if }r=0\text{ in }K.
\end{cases}
$$
\end{corollary}

\begin{proof}
If $r\neq0$ in $K$, then $\Ann_{A^-}(\Sym^rM)=\Ann_A(M)$ by Theorem~\ref{thm:symmetric-lie-kernel-formula}. If $r=0$ in $K$, that theorem and Lemma~\ref{lem:scalar-algebra} imply
$$
\Ann_{A^-}(\Sym^rM)=\Scal_A(M)=\Ann_A(M)+K1.
$$
\end{proof}

\begin{remark}
By Theorem~\ref{thm:symmetric-lie-kernel-formula}, the representation kernel can strictly contain $\Ann_A(M)$ only when $r=0$ in $K$; in that case it is $\Scal_A(M)$.
\end{remark}

\subsection{Annihilators of Chen modules}

Continue to write $A=L_K(E)$. Recall the notation of Subsection~\ref{subsec:lpa-chen-modules}. For a sink $w$, put
$$
M(w)=\{u\in E^0:u\geq w\}
\quad\text{and}\quad
H(w)=E^0\setminus M(w),
$$
and, for an infinite path $p$, put
$$
M(p)=\{u\in E^0:u\geq v\text{ for some }v\in p^0\}
\quad\text{and}\quad
H(p)=E^0\setminus M(p),
$$
where $p^0$ is the set of vertices occurring on $p$ and $u\geq v$ means that there is a finite path from $u$ to $v$. These notations are used in \cite[Section~3]{AraRangaswamy2014}; both $H(w)$ and $H(p)$ are hereditary and saturated.

For a hereditary saturated set $H\subseteq E^0$, recall that $B_H$ consists of the infinite emitters $v\in E^0\setminus H$ satisfying $0<|s^{-1}(v)\cap r^{-1}(E^0\setminus H)|<\infty$. For $v\in B_H$, put
$$
v^H=v-\sum_{\substack{e\in E^1\\s(e)=v,\ r(e)\notin H}}ee^*.
$$
If $S\subseteq B_H$, then $(H,S)$ is an admissible pair, and $I(H,S)$ denotes the two-sided ideal of $A$ generated by $H\cup\{v^H:v\in S\}$, as in \cite[Section~2]{AraRangaswamy2014}. In particular, $I(H(w),B_{H(w)})$ is generated by $H(w)\cup\{v^{H(w)}:v\in B_{H(w)}\}$.

The Chen modules considered in this subsection are $\mathbf N_w$, $\mathbf N_v^{B_{H(v)}}$, $\mathbf N_v^{H(v)}$, $V_{[p]}$, and $V_{[q]}^f$, with the parameters specified in Subsection~\ref{subsec:lpa-chen-modules}. For any such module $M$, put
$P_M=\Ann_A(M)$.
Theorem~\ref{thm:symmetric-lie-kernel-formula} determines these representation kernels from $P_M$ and $\Scal_A(M)$.

\begin{theorem}
\label{thm:symmetric-transfer-chen-annihilators}
Let $M$ be a nonzero Chen module over $A=L_K(E)$ from one of the five families listed in Subsection~\ref{subsec:lpa-chen-modules}, and let $r\geq1$. Then
$$
\Ann_{A^-}(\Sym^rM)=
\begin{cases}
P_M, & \text{if }r\neq0\text{ in }K,\\
\Scal_A(M), & \text{if }r=0\text{ in }K.
\end{cases}
$$
If $A$ is unital, the second case is $\Ann_{A^-}(\Sym^rM)=P_M+K1$. Moreover,
$\Ann_{A^-}(\Sym M)=P_M$.
If $\operatorname{char}K=\ell>0$ and
$\SymFock^{(a)}(M)=\bigoplus_{q\geq0}\Sym^{a+q\ell}M$, with $0\leq a<\ell$,
then
$$
\Ann_{A^-}(\SymFock^{(a)}(M))=
\begin{cases}
\Scal_A(M), & \text{if }a=0,\\
P_M, & \text{if }1\leq a<\ell.
\end{cases}
$$
In the unital case, the first line is $P_M+K1$.
\end{theorem}

\begin{proof}
By Theorem~\ref{thm:symmetric-lie-kernel-formula}, $\Ann_{A^-}(\Sym^rM)=P_M$ when $r\neq0$ in $K$ and $\Ann_{A^-}(\Sym^rM)=\Scal_A(M)$ when $r=0$ in $K$. If $A$ is unital and $r=0$ in $K$, then $\Ann_{A^-}(\Sym^rM)=\Scal_A(M)=P_M+K1$ by Lemma~\ref{lem:scalar-algebra}. Since $\Sym^1M=M$ and $P_M$ annihilates every symmetric power,
$$
P_M\subseteq\Ann_{A^-}(\Sym M)\subseteq\Ann_{A^-}(M)=P_M.
$$
Thus $\Ann_{A^-}(\Sym M)=P_M$.

Assume now that $\operatorname{char}K=\ell>0$. Since $A^-$ preserves each homogeneous summand,
$$
\Ann_{A^-}(\SymFock^{(a)}(M))
=\bigcap_{q\geq0}\Ann_{A^-}(\Sym^{a+q\ell}M).
$$
If $a=0$, the term with $q=0$ is $A^-$, since $\Sym^0M$ has trivial action, and every term with $q\geq1$ is $\Scal_A(M)$. Thus the intersection is $\Scal_A(M)$. If $1\leq a<\ell$, then $a+q\ell\neq0$ in $K$ for every $q\geq0$, so every term in the intersection is $P_M$.
\end{proof}

For $\mathbf N_w$ and $V_{[p]}$, the next two corollaries follow by substituting $\Ann_A(\mathbf N_w)$ and $\Ann_A(V_{[p]})$, as computed in \cite[Lemmas~3.1 and~3.2]{AraRangaswamy2014}, respectively, into Theorem~\ref{thm:symmetric-transfer-chen-annihilators}.

\begin{corollary}
\label{cor:symmetric-ar-sink}
Let $w$ be a sink. Then, for $r\geq1$,
$$
\Ann_{A^-}(\Sym^r\mathbf N_w)=
\begin{cases}
I(H(w),B_{H(w)}), & \text{if }r\neq0\text{ in }K,\\
\Scal_A(\mathbf N_w), & \text{if }r=0\text{ in }K.
\end{cases}
$$
If $A$ is unital, the second line is
$I(H(w),B_{H(w)})+K1$.
Moreover,
$$
\Ann_{A^-}(\Sym \mathbf N_w)=I(H(w),B_{H(w)}).
$$
If $\operatorname{char}K=\ell>0$, then
$$
\Ann_{A^-}(\SymFock^{(a)}(\mathbf N_w))=
\begin{cases}
\Scal_A(\mathbf N_w), & \text{if }a=0,\\
I(H(w),B_{H(w)}), & \text{if }1\leq a<\ell.
\end{cases}
$$
\end{corollary}

\begin{proof}
By \cite[Lemma~3.1]{AraRangaswamy2014}, $P_{\mathbf N_w}=\Ann_A(\mathbf N_w)=I(H(w),B_{H(w)})$. Theorem~\ref{thm:symmetric-transfer-chen-annihilators} therefore implies that $\Ann_{A^-}(\Sym\mathbf N_w)=I(H(w),B_{H(w)})$ and that the kernel in each positive degree is $I(H(w),B_{H(w)})$ when the degree is nonzero in $K$, and $\Scal_A(\mathbf N_w)$ otherwise. In characteristic $\ell>0$, the representation kernel on $\SymFock^{(a)}(\mathbf N_w)$ is $I(H(w),B_{H(w)})$ for $1\leq a<\ell$ and $\Scal_A(\mathbf N_w)$ for $a=0$; if $A$ is unital, $\Scal_A(\mathbf N_w)=I(H(w),B_{H(w)})+K1$.
\end{proof}

\begin{corollary}
\label{cor:symmetric-ar-infinite-path}
Let $p$ be an infinite path. Then, for $r\geq1$ with $r\neq0$ in $K$,
$$
\Ann_{A^-}(\Sym^rV_{[p]})=
\begin{cases}
I(H(p),B_{H(p)}),&
\text{if }p\text{ does not end in an exclusive cycle},\\[3mm]
I(H(p),B_{H(p)},c-v),&
\text{if }p\text{ ends in an exclusive cycle }c\text{ based at }v.
\end{cases}
$$
If $r=0$ in $K$, the corresponding kernel is $\Scal_A(V_{[p]})$; in the unital case, $\Scal_A(V_{[p]})=\Ann_A(V_{[p]})+K1$. Moreover, $\Ann_{A^-}(\Sym V_{[p]})=\Ann_A(V_{[p]})$. If $\operatorname{char}K=\ell>0$, then
$$
\Ann_{A^-}(\SymFock^{(a)}(V_{[p]}))=
\begin{cases}
\Scal_A(V_{[p]}),&\text{if }a=0,\\
\Ann_A(V_{[p]}),&\text{if }1\leq a<\ell.
\end{cases}
$$
\end{corollary}

\begin{proof}
By \cite[Lemma~3.2]{AraRangaswamy2014}, $P_{V_{[p]}}=\Ann_A(V_{[p]})$ equals $I(H(p),B_{H(p)})$ when $p$ does not end in an exclusive cycle, and it equals $I(H(p),B_{H(p)},c-v)$ when $p$ ends in an exclusive cycle $c$ based at $v$. By Theorem~\ref{thm:symmetric-transfer-chen-annihilators}, $\Ann_{A^-}(\Sym V_{[p]})=P_{V_{[p]}}$, while the kernel in positive degree $r$ is $P_{V_{[p]}}$ if $r\neq0$ in $K$ and $\Scal_A(V_{[p]})$ if $r=0$ in $K$. In characteristic $\ell>0$, the representation kernel on $\SymFock^{(a)}(V_{[p]})$ is $P_{V_{[p]}}$ for $1\leq a<\ell$ and $\Scal_A(V_{[p]})$ for $a=0$; if $A$ is unital, $\Scal_A(V_{[p]})=P_{V_{[p]}}+K1$.
\end{proof}

By \cite[Theorem~3.9]{AraRangaswamy2014}, every primitive ideal $P$ of $A$ has the form $P=\Ann_A(M)$ for a Chen module $M$ from one of the five families listed in Subsection~\ref{subsec:lpa-chen-modules}. Theorem~\ref{thm:symmetric-transfer-chen-annihilators} then implies $P=\Ann_{A^-}(\Sym^rM)$ for every $r\geq1$ with $r\neq0$ in $K$.

\begin{theorem}
\label{thm:symmetric-primitive-lie-kernels}
Let $P$ be a primitive ideal of $A=L_K(E)$. Choose a Chen module $M$ from one of the five families listed in Subsection~\ref{subsec:lpa-chen-modules} such that $P=\Ann_A(M)$. Then
$P=\Ann_{A^-}(\Sym M)$.
Moreover, for every $r\geq1$ with $r\neq0$ in $K$,
$P=\Ann_{A^-}(\Sym^rM)$.
If $\operatorname{char}K=\ell>0$, then for every $1\leq a<\ell$,
$P=\Ann_{A^-}(\SymFock^{(a)}(M))$.
\end{theorem}

\begin{proof}
The existence of such a Chen module follows from \cite[Theorem~3.9]{AraRangaswamy2014}. By Theorem~\ref{thm:symmetric-transfer-chen-annihilators} with $P_M=P$, we have $\Ann_{A^-}(\Sym M)=P$ and $\Ann_{A^-}(\Sym^rM)=P$ whenever $r\neq0$ in $K$. In characteristic $\ell$, the same theorem implies $\Ann_{A^-}(\SymFock^{(a)}(M))=P$ for $1\leq a<\ell$.
\end{proof}

For $A^-$-modules $S_1,\ldots,S_t$, one has
$$
\Ann_{A^-}\bigl(\bigoplus_{i=1}^tS_i\bigr)=\bigcap_{i=1}^t\Ann_{A^-}(S_i).
$$
We apply this identity to $S_i=\Sym^{r_i}M_i$.

\begin{theorem}
\label{thm:symmetric-finite-sums-intersections}
Let $M_1,\ldots,M_t$ be nonzero Chen modules, each belonging to one of the five families listed in Subsection~\ref{subsec:lpa-chen-modules}, and put $P_i=\Ann_A(M_i)$. Let
$r_1,\ldots,r_t\geq1$, and set
$S=\bigoplus_{i=1}^t\Sym^{r_i}M_i$.
Then
$\Ann_{A^-}(S)=\bigcap_{i=1}^t\Ann_{A^-}(\Sym^{r_i}M_i)$.
In particular, if every $r_i$ is nonzero in $K$, then
$\Ann_{A^-}(S)=\bigcap_{i=1}^t P_i$.
If $A$ is unital and every $r_i$ is zero in $K$, then
$$
\Ann_{A^-}(S)=\bigcap_{i=1}^t(P_i+K1).
$$
Also,
$\Ann_{A^-}\bigl(\bigoplus_{i=1}^t\Sym M_i\bigr)=\bigcap_{i=1}^tP_i$.
\end{theorem}

\begin{proof}
For $a\in A$ and $z_i\in\Sym^{r_i}M_i$, the direct-sum action satisfies $a(z_1,\ldots,z_t)=(az_1,\ldots,az_t)$. Hence $aS=0$ if and only if $a\Sym^{r_i}M_i=0$ for every $1\leq i\leq t$, so $\Ann_{A^-}(S)=\bigcap_{i=1}^t\Ann_{A^-}(\Sym^{r_i}M_i)$. If all $r_i$ are nonzero in $K$, then
$\Ann_{A^-}(\Sym^{r_i}M_i)=P_i$ for each $i$. If $A$ is unital and all $r_i$ are zero in
$K$, then
$\Ann_{A^-}(\Sym^{r_i}M_i)=P_i+K1$ by
Theorem~\ref{thm:symmetric-transfer-chen-annihilators}. Likewise, since $\Ann_{A^-}(\Sym M_i)=P_i$ for each $i$,
$$
\Ann_{A^-}\Bigl({\textstyle\bigoplus_{i=1}^t\Sym M_i}\Bigr)
=\bigcap_{i=1}^t\Ann_{A^-}(\Sym M_i)
=\bigcap_{i=1}^tP_i.
$$
\end{proof}

\begin{corollary}
\label{cor:symmetric-primitive-intersections}
Let $P_1,\ldots,P_t$ be primitive ideals of $A=L_K(E)$. Then there are Chen modules
$M_1,\ldots,M_t$ from the five families listed in Subsection~\ref{subsec:lpa-chen-modules} such that
$$
\bigcap_{i=1}^tP_i
=
\Ann_{A^-}\Bigl({\textstyle\bigoplus_{i=1}^t\Sym M_i}\Bigr).
$$
\end{corollary}

\begin{proof}
Choose such Chen modules $M_i$ with
$P_i=\Ann_A(M_i)$. By Theorem~\ref{thm:symmetric-primitive-lie-kernels},
$\Ann_{A^-}(\Sym M_i)=P_i$ for every $i$. Therefore
$$
\Ann_{A^-}\Bigl({\textstyle\bigoplus_{i=1}^t\Sym M_i}\Bigr)
=\bigcap_{i=1}^t\Ann_{A^-}(\Sym M_i)
=\bigcap_{i=1}^tP_i.
$$
\end{proof}

For infinite-dimensional Chen modules of the form $V_{[p]}$ or $\mathbf N_w$, simplicity and the representation kernel depend differently on the degree.

\begin{theorem}
\label{thm:symmetric-modular-thresholds}
Assume $\operatorname{char}K=\ell>0$. Let $M$ be either $V_{[p]}$ or $\mathbf N_w$, and assume that $M$ is infinite-dimensional. Put $P_M=\Ann_A(M)$. For $r\geq1$:
\begin{enumerate}
\item $\Sym^rM$ is simple if and only if $r<\ell$.
\item $\Ann_{A^-}(\Sym^rM)=P_M$ if $\ell\nmid r$.
\item $\Ann_{A^-}(\Sym^rM)=\Scal_A(M)$ if $\ell\mid r$.
\end{enumerate}
If $A$ is unital, the last kernel is $P_M+K1$.
\end{theorem}

\begin{proof}
Since $M$ is infinite-dimensional, Corollary~\ref{cor:symmetric-infinite-chen-bases} implies that $\Sym^rM$ is simple if and only if $r<\ell$. In characteristic $\ell$, Theorem~\ref{thm:symmetric-transfer-chen-annihilators} implies that $\Ann_{A^-}(\Sym^rM)=P_M$ when $\ell\nmid r$ and $\Ann_{A^-}(\Sym^rM)=\Scal_A(M)$ when $\ell\mid r$. If $A$ is unital, Lemma~\ref{lem:scalar-algebra} implies $\Scal_A(M)=P_M+K1$.
\end{proof}

\begin{remark}
In characteristic $\ell$, simplicity first fails at degree $\ell$. The representation kernel equals $P_M$ when $\ell\nmid r$ and equals $\Scal_A(M)$ when $\ell\mid r$. Thus, for $r>\ell$ with $\ell\nmid r$, the module $\Sym^rM$ is not simple and its representation kernel is $P_M$.
\end{remark}

\section{Examples}
\label{sec:examples}

We illustrate the results of Sections~3--7 on the Toeplitz graph and the rose graph with two loops. The first uses a sink module, while the second uses Chen modules defined by infinite paths. For these modules, density of the associative action follows from \cite[Theorem~11.16, pp.~179--180]{Lam2001}, as in Proposition~\ref{prop:chen-local-matrix}. For each such module $M$ over $A=L_K(E)$, the constructions of Section~3 establish density of the induced $U(A^-)$-action on $\Sym^rM$ whenever $r\geq1$ and $r!\neq0$ in $K$.

\subsection{The Toeplitz graph}
\label{subsec:toeplitz-graph}
\label{sec:toeplitz-graph}

Let $E_T$ be the graph
\begin{center}
\begin{tikzpicture}
\node at (0,0) (v) {$\bullet$};
\node at (0,-0.3) {$v$};
\node at (3,0) (w) {$\bullet$};
\node at (3,-0.3) {$w$};
\draw[->] (v) to[out=135,in=45,looseness=8] node[above] {$e$} (v);
\draw[->] (v) to node[above] {$f$} (w);
\end{tikzpicture}
\end{center}
and put $\mathscr{T}_K=L_K(E_T)$. Set $S=e+f$ and $T=e^*+f^*$. By (CK1) in Definition~\ref{def:lpa}, $TS=e^*e+e^*f+f^*e+f^*f=v+w=1$. Since $ef^*=e(vw)f^*=0$ and $fe^*=f(wv)e^*=0$, (CK2) at $v$ implies $ST=ee^*+ff^*=v=1-w$. The sink module $\mathbf N_w$ has basis $\{p_i:i\in\mathbb Z_{\geq-1}\}$, where $p_{-1}=w$ and $p_n=e^nf$ for $n\geq0$.

\begin{example}
\label{ex:toeplitz-polynomial-model}
\label{lem:toeplitz-matrix-units}
\label{thm:toeplitz-bosonic-realization}
For $i,j\in\mathbb Z_{\geq-1}$, put $F_{ij}=p_ip_j^*$. If $p_k=p_j\alpha$ for $\alpha\in\operatorname{Path}(E_T)$, then $s(\alpha)=w$, so $\alpha=w$ and $j=k$; the same conclusion holds if $p_j=p_k\alpha$. Hence $p_j^*p_k=\delta_{jk}w$, from which it follows that
$$
F_{ij}F_{kl}=\delta_{jk}F_{il}
\quad\text{and}\quad
F_{ij}p_k=\delta_{jk}p_i,
$$
where $i,j,k,l\in\mathbb Z_{\geq-1}$. Since $w$ is a sink, $\mathscr{T}_Kw$ is spanned by the $p_i$ and $w\mathscr{T}_K$ is spanned by the $p_j^*$. Thus $I(w)=\mathscr{T}_Kw\mathscr{T}_K$ is spanned by the $F_{ij}$. Applying a finite relation $\sum_{i,j}c_{ij}F_{ij}=0$ to $p_k$ shows that $c_{ik}=0$ for every $i,k$. Let $M_\infty(K)$ denote the algebra of matrices indexed by $\mathbb Z_{\geq-1}$ with finitely many nonzero entries, and let $E_{ij}$ be its standard matrix units. The $K$-linear map $\varphi:M_\infty(K)\to I(w)$ defined by $\varphi(E_{ij})=F_{ij}=p_ip_j^*$ is an algebra isomorphism.

Identify $p_i$ with $X_i$, so that $\Sym\mathbf N_w=K[X_i:i\in\mathbb Z_{\geq-1}]$ and $\Sym^r\mathbf N_w$ is its degree-$r$ component. Write $\partial_i=\partial/\partial X_i$. On the basis of $\mathbf N_w$, we have $Sp_i=p_{i+1}$ for $i\geq-1$, $Tp_{-1}=0$, and $Tp_i=p_{i-1}$ for $i\geq0$. The induced action on the polynomial algebra is therefore defined by
$$
F_{ij}\mapsto X_i\partial_j,\qquad
S\mapsto\sum_{i\geq-1}X_{i+1}\partial_i
\quad\text{and}\quad
T\mapsto\sum_{i\geq0}X_{i-1}\partial_i.
$$
Each sum has only finitely many nonzero terms on a fixed polynomial, and these derivations agree with the given action on every $X_i$. For example,
$$
S(X_{-1}X_0)=X_0^2+X_{-1}X_1
\quad\text{and}\quad
T(X_{-1}X_0)=X_{-1}^2.
$$
\end{example}

Put $\mathfrak f_w=I(w)^-$ and $\mathfrak s=\operatorname{Lie}_K\langle S,T\rangle$. For a finite subset $J\subseteq\mathbb Z_{\geq-1}$, write $V_J=\operatorname{span}_K\{p_j:j\in J\}$ and $\mathfrak f_J=(\operatorname{span}_K\{F_{ij}:i,j\in J\})^-$. The next proposition proves that $\mathfrak f_w\subseteq\mathfrak s$ and that, whenever $r\geq1$ and $r!\neq0$ in $K$, $U(\mathfrak s)$ acts densely on $\Sym^r\mathbf N_w$ and this module is simple over $\mathfrak s$.

\begin{proposition}
\label{thm:toeplitz-shifts-generate-finitary}
\label{thm:toeplitz-finite-polynomial-density}
\label{cor:toeplitz-finitary-density}
\label{cor:toeplitz-density-from-shifts}
The following assertions hold.
\begin{enumerate}
\item $\mathfrak f_w\subseteq\mathfrak s$.
\item Suppose that $r\geq1$ and $r!\neq0$ in $K$. For every finite $J\subseteq\mathbb Z_{\geq-1}$, the image of $U(\mathfrak f_J)$ in $\End_K(\Sym^rV_J)$ is the full endomorphism algebra. For each $\mathfrak h\in\{\mathfrak f_w,\mathfrak s,\mathscr{T}_K^-\}$, the algebra $U(\mathfrak h)$ acts densely on $\Sym^r\mathbf N_w$. This module is simple over $\mathfrak h$, and $\End_{\mathfrak h}(\Sym^r\mathbf N_w)=K\cdot\operatorname{id}$.
\end{enumerate}
\end{proposition}

\begin{proof}
Since $[T,S]=w=F_{-1,-1}$, we have $F_{-1,-1}\in\mathfrak s$. It follows that
$$
[S,F_{i,-1}]=F_{i+1,-1}
\quad\text{and}\quad
[F_{ij},T]=F_{i,j+1}-F_{i-1,j},
$$
where $i,j\in\mathbb Z_{\geq-1}$ and $F_{-2,j}=0$. The first identity and induction on $i$ imply $F_{i,-1}\in\mathfrak s$ for every $i\geq-1$. Fix $j\geq-1$ and assume that $F_{ij}\in\mathfrak s$ for every $i\geq-1$. Since $T\in\mathfrak s$, we have
$$
F_{i,j+1}=[F_{ij},T]+F_{i-1,j}\in\mathfrak s,
$$
where $i\geq-1$ and $F_{-2,j}=0$. Hence induction on $j$ proves $F_{ij}\in\mathfrak s$ for all $i,j\geq-1$. Since $\mathfrak f_w=\operatorname{span}_K\{F_{ij}:i,j\geq-1\}$, it follows that $\mathfrak f_w\subseteq\mathfrak s$.

For (2), if $J=\varnothing$, then $\Sym^rV_J=0$. Otherwise, take $h_i=F_{ii}$ and $a_{ij}=F_{ij}$ for $i,j\in J$ in the constructions of Theorems~\ref{thm:local-lagrange-projections} and~\ref{thm:transport-multiconfigurations}. By Example~\ref{ex:toeplitz-polynomial-model}, $F_{ij}p_k=\delta_{jk}p_i$ for $i,j,k\in J$. The projections $P_{\mathsf{m}}$ satisfy $P_{\mathsf{m}}x_{\mathsf{n}}=\delta_{\mathsf{m},\mathsf{n}}x_{\mathsf{m}}$ on the monomial basis of $\Sym^rV_J$ and are polynomials in the $F_{ii}$. For $\mathsf{m},\mathsf{n}\in\MConf_r(\{p_j:j\in J\})$, put $d=d(\mathsf{m},\mathsf{n})$ and choose $\Pi=((j_1,i_1),\ldots,(j_d,i_d))\in(J\times J)^d$ as in Lemma~\ref{lem:transport-plan-admissible}. Set $U_\Pi=F_{i_dj_d}\cdots F_{i_1j_1}$ if $d>0$ and $U_\Pi=1_{U(\mathfrak f_J)}$ if $d=0$, with the product taken in the enveloping algebra. Since $F_{ij}\in\mathfrak f_J$ for $i,j\in J$, we have $P_{\mathsf{m}},U_\Pi\in U(\mathfrak f_J)$. By Theorem~\ref{thm:transport-multiconfigurations}, $U_\Pi x_{\mathsf{m}}=c_{\mathsf{m},\mathsf{n}}x_{\mathsf{n}}$. Since $r!\neq0$ in $K$, we have $c_{\mathsf{m},\mathsf{n}}\in K^\times$. Since $P_{\mathsf{m}}x_{\mathsf{q}}=\delta_{\mathsf{m},\mathsf{q}}x_{\mathsf{m}}$ and $P_{\mathsf{n}}x_{\mathsf{n}}=x_{\mathsf{n}}$, we have
$$
\bigl(c_{\mathsf{m},\mathsf{n}}^{-1}P_{\mathsf{n}}U_\Pi P_{\mathsf{m}}\bigr)x_{\mathsf{q}}=\delta_{\mathsf{m},\mathsf{q}}x_{\mathsf{n}},
$$
where $\mathsf{q}\in\MConf_r(\{p_j:j\in J\})$. These elements belong to $U(\mathfrak f_J)$, and their restrictions are the matrix units relative to the monomial basis of $\Sym^rV_J$. Since these restrictions span $\End_K(\Sym^rV_J)$, the image of $U(\mathfrak f_J)$ is $\End_K(\Sym^rV_J)$.

Let $C\subseteq\Sym^r\mathbf N_w$ be finite-dimensional and let $\Phi\in\End_K(\Sym^r\mathbf N_w)$. By Lemma~\ref{lem:finite-support-reduction}, some finite $J\subseteq\mathbb Z_{\geq-1}$ satisfies $C+\Phi(C)\subseteq\Sym^rV_J$. Extend $\Phi|_C$ to $\widetilde\Phi\in\End_K(\Sym^rV_J)$. Since the restriction homomorphism
$$
U(\mathfrak f_J)\longrightarrow\End_K(\Sym^rV_J),
\quad\text{defined by}\quad u\longmapsto u|_{\Sym^rV_J},
$$
is surjective, there is $u\in U(\mathfrak f_J)$ with $u|_{\Sym^rV_J}=\widetilde\Phi$. Hence $uz=\Phi(z)$ for every $z\in C$. Thus $U(\mathfrak f_w)$ acts densely, as do $U(\mathfrak s)$ and $U(\mathscr{T}_K^-)$ because $\mathfrak f_w\subseteq\mathfrak s\subseteq\mathscr{T}_K^-$. In each case, density implies $U(\mathfrak h)z=\Sym^r\mathbf N_w$ for every $z\neq0$, so the module is simple. Every $\mathfrak h$-endomorphism commutes with this dense action and is scalar by the argument in the proof of Theorem~\ref{thm:symmetric-cyclicity-simplicity}(3).
\end{proof}

Every vertex of $E_T$ reaches $w$, so $H(w)=\varnothing$; also $B_{H(w)}=\varnothing$ because $E_T$ has no infinite emitters. By Theorem~\ref{thm:ar-chen-annihilator-formulas}(1), $\Ann_{\mathscr{T}_K}(\mathbf N_w)=0$. Lemma~\ref{lem:scalar-algebra} then implies $\Scal_{\mathscr{T}_K}(\mathbf N_w)=K1$. According to Theorem~\ref{thm:symmetric-lie-kernel-formula}, for every $r\geq1$,
$$
\Ann_{\mathscr{T}_K^-}(\Sym^r\mathbf N_w)=
\begin{cases}
0, & \text{if }r\neq0\text{ in }K,\\
K1, & \text{if }r=0\text{ in }K.
\end{cases}
$$
The ideal $I(w)$ acts on the infinite basis $\{p_i:i\in\mathbb Z_{\geq-1}\}$ by matrices with finitely many nonzero entries, so $I(w)\cap K1=0$. Intersecting the displayed kernel with $I(w)$ proves $\Ann_{\mathfrak f_w}(\Sym^r\mathbf N_w)=0$ in every positive degree.

\begin{example}
\label{ex:toeplitz-degree-two}
Assume that $\operatorname{char}K\neq2$, and put $x=X_{-1}$ and $y=X_0$. Proposition~\ref{thm:toeplitz-shifts-generate-finitary}(2) implies that $\Sym^2\mathbf N_w$ is simple over $\mathfrak s$, $\mathfrak f_w$, and $\mathscr{T}_K^-$, with endomorphism algebra $K$ in each case. On monomials of degree $2$, we have
$$
\begin{aligned}
F_{0,-1}(x^2)&=2xy
\quad\text{and}\quad F_{0,-1}(xy)=y^2,\\
F_{-1,0}(xy)&=x^2
\quad\text{and}\quad F_{-1,0}(y^2)=2xy.
\end{aligned}
$$
Let $P=F_{-1,-1}$ and $Q=F_{00}$. The induced operators are $x\partial_x$ and $y\partial_y$, so
$$
P\cdot(Q\cdot z)=
\begin{cases}
xy, & \text{if }z=xy,\\
0, & \text{otherwise,}
\end{cases}
$$
where $z$ ranges over the monomial basis of $\Sym^2\mathbf N_w$. Thus this composition is the projection onto $Kxy$. However, $PQ=0$ in $\mathscr{T}_K$, so an associative $\mathscr{T}_K$-action would require $P\cdot(Q\cdot(xy))=0$. Hence the given Lie action is not obtained by restriction from an associative module structure.

For any $r\geq2$ with $r!\neq0$ in $K$, the same calculation on $z=X_{-1}^{r-1}X_0$ reads $P\cdot(Q\cdot z)=(r-1)z\neq0$. This verifies the obstruction of Theorem~\ref{thm:symmetric-finite-support-obstruction} in every such degree.
\end{example}

\begin{example}
\label{ex:toeplitz-characteristic-two}
Assume that $\operatorname{char}K=2$. By Proposition~\ref{prop:chen-local-matrix}, $\mathscr{T}_K$ acts densely on $\mathbf N_w$. Thus Theorem~\ref{thm:frobenius-invariants} implies that, in degree two,
$$
\mathcal W_1^2(\mathbf N_w)
=\Fr_1(\mathbf N_w)
=\operatorname{span}_K\{X_i^2:i\in\mathbb Z_{\geq-1}\}
=(\Sym^2\mathbf N_w)^{\mathscr{T}_K^-}.
$$
Indeed, $D(X_i^2)=2X_iD(X_i)=0$ for every derivation $D$ of the polynomial algebra. Since $X_{-1}^2\in\mathcal W_1^2(\mathbf N_w)$ and $X_{-1}X_0\notin\mathcal W_1^2(\mathbf N_w)$, this is a nonzero proper submodule. The representation kernel on $\Sym^2\mathbf N_w$ is $K1$, while its restriction to $\mathfrak f_w$ is faithful.

In degree three,
$$
\mathcal W_1^3(\mathbf N_w)=\operatorname{span}_K\{X_i^2X_j:i,j\in\mathbb Z_{\geq-1}\}
\quad\text{and}\quad
\mathcal W_2^3(\mathbf N_w)=0.
$$
The subspace $\mathcal W_1^3(\mathbf N_w)$ contains $X_{-1}^2X_0$ and does not contain $X_{-1}X_0X_1$, so it is nonzero and proper. Multiplication defines a map $\mu:\Fr_1(\mathbf N_w)\otimes_K\mathbf N_w\to\mathcal W_1^3(\mathbf N_w)$ by
$$
X_i^2\otimes X_j\longmapsto X_i^2X_j,\quad\text{where }i,j\in\mathbb Z_{\geq-1}.
$$
The tensors $X_i^2\otimes X_j$ form a basis of $\Fr_1(\mathbf N_w)\otimes_K\mathbf N_w$. Suppose that $X_i^2X_j=X_k^2X_l$. If $i=j$, then $X_k^2X_l=X_i^3$, so $k=l=i$. If $i\neq j$, comparison of the exponents $2$ and $1$ forces $k=i$ and $l=j$. Thus $(i,j)=(k,l)$, and the monomials $X_i^2X_j$ are pairwise distinct.

Let $u=\sum_{i,j\geq-1}c_{ij}X_i^2\otimes X_j$, where $c_{ij}\in K$ and only finitely many coefficients are nonzero. If $\mu(u)=0$, then
$$
\sum_{i,j\geq-1}c_{ij}X_i^2X_j=0.
$$
Linear independence of the distinct monomials $X_i^2X_j$ implies $c_{ij}=0$ for every $i,j$, so $u=0$. Hence $\mu$ is injective. Since these monomials span $\mathcal W_1^3(\mathbf N_w)$, the map is also surjective. It is $\mathscr{T}_K^-$-linear because every $X_i^2$ is invariant, so
$$
\mathcal W_1^3(\mathbf N_w)\cong\Fr_1(\mathbf N_w)\otimes_K\mathbf N_w,
$$
with trivial action on the first factor. In particular, each $X_i^2\mathbf N_w$ is a submodule isomorphic to $\mathbf N_w$. Nevertheless, $\Ann_{\mathscr{T}_K^-}(\Sym^3\mathbf N_w)=0$: the module is not simple although its representation is faithful.
\end{example}

For arbitrary prime characteristic $\ell$, the Frobenius filtration shows nonsimplicity in every degree $r\geq\ell$. Indeed, $\mathcal W_1^r(\mathbf N_w)$ contains $X_{-1}^{\ell}X_0^{r-\ell}$ but not the square-free monomial $\compactprod_{i=-1}^{r-2}X_i$. More generally, for $r\geq0$ and $0\leq t\leq\lfloor r/\ell\rfloor$, Theorem~\ref{thm:frobenius-filtration-graded} implies
$$
\mathcal W_t^r(\mathbf N_w)/\mathcal W_{t+1}^r(\mathbf N_w)
\cong\Fr_t(\mathbf N_w)\otimes_K\overline{\Sym}_{\ell}^{\,r-t\ell}(\mathbf N_w),
$$
with trivial action on the first factor.

\subsection{The rose graph}
\label{subsec:rose-graph}

Let $R_n$ be the rose with $n$ petals, consisting of one vertex $v$ and $n$ loops. For $n\geq2$, its Leavitt path algebra is isomorphic to the classical Leavitt algebra $L_K(1,n)$; see \cite[Notation~1.3.1 and Proposition~1.3.2]{AbramsAraSiles2017}. We take $n=2$, write $a,b$ for the loops, and put $B=L_K(R_2)$:
\begin{center}
\begin{tikzpicture}
\node at (0,0) (v) {$\bullet$};
\node at (0,-0.3) {$v$};
\draw[->] (v) to[out=135,in=225,looseness=8] node[left] {$a$} (v);
\draw[->] (v) to[out=45,in=-45,looseness=8] node[right] {$b$} (v);
\end{tikzpicture}
\end{center}
Thus $v=1_B$, and we have the following relations:
$$
a^*a=b^*b=v,\qquad a^*b=b^*a=0,
\quad\text{and}\quad aa^*+bb^*=v.
$$

\begin{example}
\label{ex:rose-path-matrix-units}
Put $p=a^\infty$ and $M=V_{[p]}$. Its basis is
$$
[p]=\{p\}\sqcup\{\alpha bp:\alpha\in\operatorname{Path}(R_2)\}.
$$
In particular, the paths $a^kbp$, with $k\geq0$, show that $M$ is infinite-dimensional.

Set $u_0=a$, $u_1=b$, and $e_{ij}=u_i u_j^*$ for $i,j\in\{0,1\}$. Since $u_j^*u_k=\delta_{jk}v$ and $v=1_B$, we have
$$
\begin{aligned}
e_{ij}e_{kl}&=u_i(u_j^*u_k)u_l^*=\delta_{jk}u_i u_l^*=\delta_{jk}e_{il}\\
\text{and}\qquad e_{00}+e_{11}&=aa^*+bb^*=v,
\end{aligned}
$$
where $i,j,k,l\in\{0,1\}$. Moreover,
$$
e_{ij}(u_kt)=\delta_{jk}u_it,
$$
where $i,j,k\in\{0,1\}$ and $t\in[p]$. Taking $t=p$, we have $u_0p=p$ and $u_1p=bp$. Thus, for $q=bp$, the subspace $W=Kp\oplus Kq$ is stable under the $e_{ij}$, and their restrictions are the standard matrix units on $W$. The $e_{ij}$ span a unital copy of $M_2(K)$ in $B$. The space $W$ is not a $B$-submodule, since $aq=abp\notin W$.

Identify $\Sym W$ with $K[x,y]$ by $p\mapsto x$ and $q\mapsto y$. The induced actions of the $e_{ij}$ on $\Sym W$ are defined by
$$
\begin{aligned}
e_{00}&\mapsto x\partial_x
\quad\text{and}\quad e_{01}\mapsto x\partial_y,\\
e_{10}&\mapsto y\partial_x
\quad\text{and}\quad e_{11}\mapsto y\partial_y.
\end{aligned}
$$
For example, $(ba^*)\cdot p^2=2pq$ and $(ab^*)\cdot(pq)=p^2$. These are computations in $\Sym^2M$, with the action induced from $M$.
\end{example}

\begin{example}
\label{ex:rose-dense-infinite-rank}
Retain $M=V_{[a^\infty]}$ and the $e_{ij}$ of Example~\ref{ex:rose-path-matrix-units}. By Proposition~\ref{prop:chen-local-matrix}, $B$ acts densely on $M$. Nevertheless, no nonzero element of $B$ acts on $M$ with finite rank.

To prove this, let $\rho:B\to\End_K(M)$ be the associative representation. The algebra $B$ is simple by \cite[Example~2.9.2]{AbramsAraSiles2017}. If $0\neq c\in B$ and $\rho(c)$ has finite rank, then $BcB=B$, so $v=\sum_{\nu=1}^m x_\nu c y_\nu$ for some $x_\nu,y_\nu\in B$. Applying $\rho$ yields
$$
I_M=\sum_{\nu=1}^m\rho(x_\nu)\rho(c)\rho(y_\nu).
$$
Each summand has rank at most $\operatorname{rank}\rho(c)$, so $I_M$ has finite rank, contrary to $\dim_KM=\infty$.

In particular, the $e_{ij}$ have infinite rank on $M$. More explicitly,
$$
e_{ij}M=\operatorname{span}_K\{u_it:t\in[a^\infty]\},
$$
and $u_it=u_it'$ implies $t=t'$. Thus each $e_{ij}\in B$ restricts to an operator of rank one on $W$ and acts with infinite rank on $M$. By contrast, each $F_{ij}=p_ip_j^*\in I(w)\subseteq\mathscr{T}_K$ from Subsection~\ref{subsec:toeplitz-graph} acts with rank one on $\mathbf N_w$.
\end{example}

\begin{example}
\label{ex:rose-same-kernel-distinct-modules}
For every infinite path $t$ in $R_2$, we have $H(t)=\varnothing$ and $B_{H(t)}=\varnothing$. The only cycles are $a$ and $b$, and neither is exclusive because the other shares its vertex. Therefore Theorem~\ref{thm:ar-chen-annihilator-formulas}(2) implies $\Ann_B(V_{[t]})=0$. Since $v=1_B$, Lemma~\ref{lem:scalar-algebra} and Theorem~\ref{thm:symmetric-lie-kernel-formula} imply, for every $r\geq1$,
$$
\Ann_{B^-}(\Sym^rV_{[t]})=
\begin{cases}
0, & \text{if }r\neq0\text{ in }K,\\
Kv, & \text{if }r=0\text{ in }K.
\end{cases}
$$

Now let $M=V_{[a^\infty]}$ and $N=V_{[b^\infty]}$. The paths $a^\infty$ and $b^\infty$ are not tail-equivalent, so $M\not\cong N$. If $r,s\geq1$ with $r!\neq0$ and $s!\neq0$ in $K$, Theorem~\ref{thm:symmetric-cyclicity-simplicity} implies that $\Sym^rM$ and $\Sym^sN$ are simple and have endomorphism algebra $K$. Since $r$ and $s$ are nonzero in $K$, we have $\Ann_{B^-}(\Sym^rM)=\Ann_{B^-}(\Sym^sN)=0$. Thus both representations are faithful. By Theorem~\ref{thm:symmetric-hom-classification}, we also have
$$
\Hom_{B^-}(\Sym^rM,\Sym^sN)=0.
$$
Thus even for $r=s$, these are nonisomorphic faithful simple modules over the same Lie algebra, with the same representation kernel.

On both $\Sym^rM$ and $\Sym^rN$, the vertex $v$ acts as $rI$. If $r\geq2$ and $r!\neq0$ in $K$, then $r-1\neq0$ in $K$, so this action differs from the identity action of $1_B$ required on a unitary associative $B$-module. Hence neither symmetric power is obtained by restriction from such a module structure.
\end{example}

\section{The graded symmetric algebra as a module}
\label{sec:symmetric-fock-modules}

Let $A=L_K(E)$, where $E$ is an arbitrary graph, and let $M$ be a left $A$-module with fixed $K$-basis $\Omega$. Put
$\SymFock(M)=\Sym M=\bigoplus_{r\geq0}\Sym^rM$.
The summand $\Sym^rM$ is the homogeneous component of degree $r$. The $A^-$-action preserves degree and
acts on $\Sym M$ by degree-zero derivations.

Using the results of Sections~3--5, we study $\Sym M$ as an $A^-$-module. When $M\neq0$ and $A$ acts densely on $M$, we determine the submodules and endomorphisms of $\Sym M$ in characteristic zero and of $\bigoplus_{0\leq r<\ell}\Sym^rM$ in characteristic $\ell>0$. In characteristic $\ell>0$, we also decompose $\Sym M$ by degree modulo $\ell$ and describe $\SymFock^{(a)}(M)$ as a free module over $\Fr(M)$ for $0\leq a<\ell$.

If $R\subseteq\mathbb Z_{\geq0}$, put
$\SymFock^{R}(M)=\bigoplus_{r\in R}\Sym^rM$.
Let $\mathcal X\subseteq\MConf(\Omega)$ be finite. Put
$$
C_{\mathcal X}=\operatorname{span}_K\{x_{\mathsf{m}}:\mathsf{m}\in\mathcal X\}
\quad\text{and}\quad
\deg(\mathcal X)=\{|\mathsf{m}|:\mathsf{m}\in\mathcal X\}.
$$

\begin{theorem}
\label{thm:symmetric-fock-block-density}
Assume that $A$ acts densely on a left $A$-module $M$ with fixed $K$-basis $\Omega$, and let $\mathcal X\subseteq\MConf(\Omega)$ be finite. If $\operatorname{char}K=\ell>0$, also assume $\deg(\mathcal X)\subseteq\{0,1,\ldots,\ell-1\}$. If $\Phi:C_{\mathcal X}\to C_{\mathcal X}$ is $K$-linear and preserves degree, then there exists
$u_\Phi\in U(A^-)$ such that $u_\Phi z=\Phi(z)$ for all $z\in C_{\mathcal X}$.
\end{theorem}

\begin{proof}
Write $F=\supp(\mathcal X)=\{v_1,\ldots,v_n\}$ and put $D=\deg(\mathcal X)$. Since $A$ acts densely on $M$, choose $h_i\in A$ satisfying $h_iv_k=\delta_{ik}v_i$ for $1\leq i,k\leq n$, and put $H_F=\sum_{i=1}^n h_i$. By Theorem~\ref{thm:multiplicity-calculus}, $H_Fx_{\mathsf{m}}=|\mathsf{m}|x_{\mathsf{m}}$, where $\mathsf{m}\in\mathcal X$.
Since $\operatorname{char}K=0$ or $\operatorname{char}K=\ell>0$ with $D\subseteq\{0,1,\ldots,\ell-1\}$, we have $d-e\neq0$ in $K$ for distinct $d,e\in D$. Thus, for each $d\in D$, we may put
$$
Q_d^D(X)=\compactprod_{\substack{e\in D\\e\neq d}}\frac{X-e}{d-e}
\quad\text{and}\quad
Q_d=Q_d^D(H_F).
$$
Then
$$
Q_dx_{\mathsf{m}}=\delta_{d,|\mathsf{m}|}x_{\mathsf{m}},
$$
where $d\in D$ and $\mathsf{m}\in\mathcal X$.

For $d\in D$, put $C_{\mathcal X,d}=C_{\mathcal X}\cap\Sym^dM$. Since $\Phi$ preserves degree, it restricts to an endomorphism of each $C_{\mathcal X,d}$. If $0\in D$, write $\Phi(x_{\mathsf{0}})=cx_{\mathsf{0}}$ and put $u_0=c1_{U(A^-)}$. For each positive $d\in D$, we have $\operatorname{char}K=0$ or $\operatorname{char}K=\ell>d$, so $d!\neq0$ in $K$. Corollary~\ref{cor:symmetric-finite-interpolation} therefore implies that there is $u_d\in U(A^-)$ whose action agrees with $\Phi$ on $C_{\mathcal X,d}$. Put $u_\Phi=\sum_{d\in D}u_dQ_d$. For every $\mathsf{m}\in\mathcal X$,
$$
u_\Phi x_{\mathsf{m}}
=u_{|\mathsf{m}|}x_{\mathsf{m}}
=\Phi(x_{\mathsf{m}}).
$$
Since the $x_{\mathsf{m}}$, $\mathsf{m}\in\mathcal X$, form a basis of $C_{\mathcal X}$, we have $u_\Phi z=\Phi(z)$ for every $z\in C_{\mathcal X}$.
\end{proof}

\begin{theorem}
\label{thm:symmetric-fock-complete-reducibility}
Let $M$ be a left $A$-module with fixed $K$-basis $\Omega$. Assume that $A$ acts densely on $M$ and $\Omega\neq\varnothing$.
Let $R\subseteq\mathbb Z_{\geq0}$. If $\operatorname{char}K=\ell>0$, assume $R\subseteq\{0,1,\ldots,\ell-1\}$. Then $\SymFock^{R}(M)$ is completely reducible. More precisely:
\begin{enumerate}
\item $\Sym^0M=K$ is the trivial simple module, and $\Sym^rM$ is simple for every
$r\in R$, $r\geq1$.

\item If $r,s\in R$ and $r\neq s$, then
$\Hom_{A^-}(\Sym^rM,\Sym^sM)=0$.

\item Every $A^-$-submodule $W$ of $\SymFock^{R}(M)$ has the form
$W=\bigoplus_{r\in\Sigma}\Sym^rM$
for a unique subset $\Sigma\subseteq R$.

\item $\End_{A^-}(\SymFock^{R}(M))\cong \compactprod_{r\in R}K
\quad\text{and}\quad
\Aut_{A^-}(\SymFock^{R}(M))\cong \compactprod_{r\in R}K^\times$.
\end{enumerate}
\end{theorem}

\begin{proof}
For (1), $\Sym^0M=K$ is the trivial simple module. If $r\in R$ and $r\geq1$, then $\operatorname{char}K=0$ or $\operatorname{char}K=\ell>r$, so $r!\neq0$ in $K$ and $\Sym^rM$ is simple by Theorem~\ref{thm:symmetric-cyclicity-simplicity}.

Let $r,s\in R$ with $r\neq s$. If both are positive, then $r-s\neq0$ in $K$, so $\Hom_{A^-}(\Sym^rM,\Sym^sM)=0$ by Theorem~\ref{thm:symmetric-different-degrees-hom}. If exactly one degree is zero, then $\Hom_{A^-}(\Sym^rM,\Sym^sM)=0$ by Proposition~\ref{prop:symmetric-no-invariants}.

Let $W\subseteq\SymFock^{R}(M)$ be an $A^-$-submodule, and put
$\Sigma=\{r\in R:W\cap\Sym^rM\neq0\}$.
If $r\in\Sigma$, simplicity gives $W\cap\Sym^rM=\Sym^rM$. Hence
$\bigoplus_{r\in\Sigma}\Sym^rM\subseteq W$.

Conversely, let $x\in W$ and write $x=\sum_{r\in D}x_r$, where $D\subseteq R$ is finite and $x_r\in\Sym^rM$. Let $\mathcal X$ be the finite set of multisets indexing the monomials appearing in the $x_r$. Since $\deg(\mathcal X)\subseteq D\subseteq R$, Theorem~\ref{thm:symmetric-fock-block-density} applies. For every $r_0\in D$, there is $u_{r_0}\in U(A^-)$ whose restriction to $C_{\mathcal X}$ is projection onto $C_{\mathcal X}\cap\Sym^{r_0}M$. Thus $x_{r_0}=u_{r_0}x\in W$, since $W$ is stable under $U(A^-)$. It follows that $x\in\bigoplus_{r\in\Sigma}\Sym^rM$. The uniqueness of $\Sigma$ follows from the direct sum decomposition by degree.

For (4), let $\Phi\in\End_{A^-}(\SymFock^{R}(M))$, and let $\pi_s$ denote the projection onto $\Sym^sM$. Since these projections are $A^-$-linear, each composite $\pi_s\Phi|_{\Sym^rM}$ is an $A^-$-homomorphism. By (2), it is zero when $s\neq r$, so $\Phi$ preserves each $\Sym^rM$. Its restriction is scalar, since $\End_K(K)=K$ for $r=0$ and Theorem~\ref{thm:symmetric-cyclicity-simplicity} applies for $r\geq1$.

Conversely, for every $(\lambda_r)_{r\in R}\in\compactprod_{r\in R}K$, define $\Phi_{\lambda}:\SymFock^R(M)\to\SymFock^R(M)$ by
$$
\Phi_{\lambda}\Bigl({\textstyle\sum_{r\in D}z_r}\Bigr)
=\sum_{r\in D}\lambda_rz_r,
\quad\text{where }D\subseteq R\text{ is finite and }z_r\in\Sym^rM.
$$
The uniqueness of the homogeneous decomposition makes $\Phi_{\lambda}$ well-defined. Each homogeneous component is an $A^-$-submodule, so $\Phi_{\lambda}$ is an $A^-$-endomorphism. Since $\Omega\neq\varnothing$, each $\Sym^rM$ is nonzero, so the family of scalars is uniquely determined by this endomorphism. The preceding paragraph shows that every endomorphism has this form. Hence $(\lambda_r)_{r\in R}\mapsto\Phi_{\lambda}$ is an algebra isomorphism from $\compactprod_{r\in R}K$ onto $\End_{A^-}(\SymFock^R(M))$. The endomorphism $\Phi_{\lambda}$ is invertible precisely when every $\lambda_r\neq0$, in which case its inverse is $\Phi_{(\lambda_r^{-1})_{r\in R}}$. 
\end{proof}

\begin{corollary}
\label{cor:symmetric-fock-char-zero-truncated}
Let $M$ be a left $A$-module with fixed $K$-basis $\Omega$. Assume that $A$ acts densely on $M$ and $\Omega\neq\varnothing$.
\begin{enumerate}
\item If $\operatorname{char}K=0$, then
$\SymFock(M)=\bigoplus_{r\geq0}\Sym^rM$
is completely reducible, its submodules are exactly the direct sums of homogeneous components,
and
$\End_{A^-}(\SymFock(M))\cong\compactprod_{r\geq0}K$.

\item If $\operatorname{char}K=\ell>0$, then
$\SymFock^{<\ell}(M):=\bigoplus_{0\leq r<\ell}\Sym^rM$
is completely reducible, its submodules are exactly the direct sums of its homogeneous
components, and
$$
\End_{A^-}(\SymFock^{<\ell}(M))\cong\compactprod_{r=0}^{\ell-1}K.
$$
\end{enumerate}
\end{corollary}

\begin{proof}
Apply Theorem~\ref{thm:symmetric-fock-complete-reducibility} with
$R=\mathbb Z_{\geq0}$ in characteristic zero and with $R=\{0,1,\ldots,\ell-1\}$ in
characteristic $\ell$.
\end{proof}

Assume now that $\operatorname{char}K=\ell>0$. For $0\leq a<\ell$, define
$\SymFock^{(a)}(M)=\bigoplus_{q\geq0}\Sym^{a+q\ell}M$.

\begin{theorem}
\label{thm:residue-decomposition}
Assume that $A$ acts densely on a left $A$-module $M$ with fixed $K$-basis $\Omega$. Then $\SymFock(M)=\bigoplus_{a=0}^{\ell-1}\SymFock^{(a)}(M)$ as an $A^-$-module. If $a\neq b$, then $\Hom_{A^-}\big(\SymFock^{(a)}(M),\SymFock^{(b)}(M)\big)=0$. Each $\SymFock^{(a)}(M)$ is a module over the Frobenius subalgebra $\Fr(M)$ by multiplication. If $M\neq0$, multiplication gives an injective algebra homomorphism $\Fr(M)\hookrightarrow \End_{A^-}(\SymFock^{(a)}(M))$ for every $a$.
\end{theorem}

\begin{proof}
Since the action preserves degree, and hence degree modulo $\ell$, the direct sum is a decomposition into $A^-$-submodules.

Let $\Phi:\SymFock^{(a)}(M)\to\SymFock^{(b)}(M)$ be an $A^-$-homomorphism with $a\neq b$. For $r,s\geq0$ with $r\equiv a\pmod{\ell}$ and $s\equiv b\pmod{\ell}$, let $\pi_s$ be the projection onto $\Sym^sM$. The composite $\pi_s\Phi|_{\Sym^rM}$ is an $A^-$-homomorphism. Since $r-s\neq0$ in $K$, this composite is zero by Theorem~\ref{thm:residue-obstruction-hom}. For $z\in\Sym^rM$, the vector $\Phi(z)$ has only finitely many nonzero homogeneous components, so
$$
\Phi(z)=\sum_{q\geq0}\pi_{b+q\ell}\Phi(z)=0.
$$
Since every vector in $\SymFock^{(a)}(M)$ is a finite sum of such homogeneous vectors, $\Phi=0$.

For $q,m\geq0$ and $f\in\Fr_q(M)$, multiplication by $f$ maps $\Sym^{a+m\ell}M$ into $\Sym^{a+(m+q)\ell}M$ and is $A^-$-linear by Theorem~\ref{thm:frobenius-multiplication-maps}. Since every element of $\Fr(M)$ is a finite sum of such homogeneous elements, multiplication makes $\SymFock^{(a)}(M)$ an $\Fr(M)$-module. The identities $\mu_{fg}=\mu_f\mu_g$ and $\mu_1=\operatorname{id}$ show that multiplication defines an algebra homomorphism from $\Fr(M)$ into $\End_{A^-}(\SymFock^{(a)}(M))$.

To prove injectivity, assume $M\neq0$ and let $f\in\Fr(M)$ satisfy $\mu_f|_{\SymFock^{(a)}(M)}=0$. Choose $0\neq z\in\Sym^aM$ if $a>0$, and put $z=1$ if $a=0$. Then $fz=0$. Put $S=\supp_\Omega(f)\cup\supp_\Omega(z)$ and $M_S=\operatorname{span}_K(S)$. By Theorem~\ref{thm:multiconfiguration-basis}(4),
$$
f,z\in\Sym M_S\subseteq\Sym M.
$$
The algebra $\Sym M_S$ is a polynomial algebra over $K$ and hence a domain. Since its inclusion in $\Sym M$ is injective, $fz=0$ also holds in $\Sym M_S$. As $z\neq0$, it follows that $f=0$.
\end{proof}

To describe $\SymFock^{(a)}(M)$ as a module over $\Fr(M)$, put
$$
\mathcal R^{(\ell)}_a(\Omega)=
\{\mathsf{b}\in\mathcal R^{(\ell)}(\Omega):|\mathsf{b}|\equiv a\pmod{\ell}\}.
$$

\begin{proposition}
\label{prop:fock-free-frobenius}
For $0\leq a<\ell$, $\SymFock^{(a)}(M)=
\bigoplus_{\mathsf{b}\in\mathcal R^{(\ell)}_a(\Omega)}\Fr(M)x_{\mathsf{b}}$.
Thus $\SymFock^{(a)}(M)$ is a free $\Fr(M)$-module with basis
$\{x_{\mathsf{b}}:\mathsf{b}\in\mathcal R^{(\ell)}_a(\Omega)\}$.
\end{proposition}

\begin{proof}
By Theorem~\ref{thm:frobenius-subalgebra}(4), $\Sym M=
\bigoplus_{\mathsf{b}\in\mathcal R^{(\ell)}(\Omega)}\Fr(M)x_{\mathsf{b}}$. For $\mathsf{q}\in\MConf(\Omega)$ and $\mathsf{b}\in\mathcal R^{(\ell)}(\Omega)$, we have
$$
x_{\ell\mathsf{q}}x_{\mathsf{b}}=x_{\ell\mathsf{q}+\mathsf{b}}
\quad\text{and}\quad
|\ell\mathsf{q}+\mathsf{b}|=\ell|\mathsf{q}|+|\mathsf{b}|.
$$
Thus $x_{\ell\mathsf{q}+\mathsf{b}}\in\SymFock^{(a)}(M)$ if and only if $|\mathsf{b}|\equiv a\pmod{\ell}$. Hence $\SymFock^{(a)}(M)
=\bigoplus_{\mathsf{b}\in\mathcal R^{(\ell)}_a(\Omega)}\Fr(M)x_{\mathsf{b}}$.
\end{proof}

For $M=V_{[p]}$ or $M=\mathbf N_w$, Proposition~\ref{prop:chen-local-matrix} shows that $A$ acts densely on $M$, so the preceding results apply.

\begin{corollary}
\label{cor:symmetric-chen-fock}
Let $M$ be either $V_{[p]}$ or $\mathbf N_w$, with basis $\Omega$.
\begin{enumerate}
\item If $\operatorname{char}K=0$, then $\SymFock(M)$ is completely reducible and
$\End_{A^-}(\SymFock(M))\cong\compactprod_{r\geq0}K$.
\item If $\operatorname{char}K=\ell>0$, then $\SymFock^{<\ell}(M)$ is completely
reducible and
$\End_{A^-}(\SymFock^{<\ell}(M))\cong\compactprod_{r=0}^{\ell-1}K$.
The full $\SymFock(M)$ decomposes as $\SymFock(M)=\bigoplus_{a=0}^{\ell-1}\SymFock^{(a)}(M)$. There are no nonzero $A^-$-homomorphisms between distinct summands. For $q\geq1$ and $0\neq f\in\Fr_q(M)$, multiplication by $f$ defines an injective $A^-$-homomorphism $\Sym^rM\to\Sym^{r+q\ell}M$ for every $r\geq0$.
\end{enumerate}
\end{corollary}

\begin{proof}
By Proposition~\ref{prop:chen-local-matrix}, $A$ acts densely on $M$, and $\Omega\neq\varnothing$. By Corollary~\ref{cor:symmetric-fock-char-zero-truncated}, $\SymFock(M)$ is completely reducible with endomorphism algebra $\compactprod_{r\geq0}K$ in characteristic $0$, and $\SymFock^{<\ell}(M)$ is completely reducible with endomorphism algebra $\compactprod_{r=0}^{\ell-1}K$ in characteristic $\ell>0$. In characteristic $\ell>0$, Theorem~\ref{thm:residue-decomposition} implies that $\SymFock(M)=\bigoplus_{a=0}^{\ell-1}\SymFock^{(a)}(M)$ and $\Hom_{A^-}(\SymFock^{(a)}(M),\SymFock^{(b)}(M))=0$ for $0\leq a,b<\ell$ with $a\neq b$. Finally, for $q\geq1$ and $0\neq f\in\Fr_q(M)$, Theorem~\ref{thm:frobenius-multiplication-maps} shows that multiplication by $f$ defines an injective $A^-$-homomorphism $\Sym^rM\to\Sym^{r+q\ell}M$ for every $r\geq0$.
\end{proof}

\end{document}